\documentclass[11pt,a4paper,reqno]{amsart}
\usepackage[T1]{fontenc}
\usepackage{lmodern,amsmath,amssymb,amsthm}
\usepackage[expansion=false]{microtype}
\usepackage[a4paper,textwidth=160mm,textheight=254.5mm,centering,headheight=14pt]{geometry}
\usepackage{xcolor,enumerate}
\usepackage{tikz}
\definecolor{navy}{RGB}{22,55,84}
\usepackage[colorlinks,linkcolor=navy,citecolor=navy,urlcolor=navy,
 pdfauthor={Kan Jiang and Lifeng Xi},pdftitle={Slices of Cantor dusts and projections in algebraic directions}]{hyperref}
\newtheorem{theorem}{Theorem}[section]
\newtheorem{lemma}[theorem]{Lemma}
\newtheorem{proposition}[theorem]{Proposition}
\newtheorem{corollary}[theorem]{Corollary}
\numberwithin{equation}{section}
\newcommand{\HH}{\dim_{\mathrm H}}
\newcommand{\BB}{\overline{\dim}_{\mathrm B}}
\newcommand{\AAss}{\dim_{\mathrm A}}
\newcommand{\Nt}{\mathbb{N}_{02}}
\newcommand{\DP}{\dim_{\mathrm P}}
\newcommand{\eps}{\varepsilon}
\newcommand{\intt}{\operatorname{int}}
\newcommand{\EE}{\mathbb E}
\newcommand{\PP}{\mathbb P}
\newcommand{\ind}{\mathbf 1}
\newcommand{\cD}{\mathcal D}
\newcommand{\R}{\mathbb R}
\newcommand{\Q}{\mathbb Q}
\newcommand{\Z}{\mathbb Z}
\allowdisplaybreaks[1]
\title[Slices of Cantor dusts and algebraic directions]{Slices of Cantor dusts\\and projections in algebraic directions}
\author{Kan Jiang}
\address{Department of Mathematics, Ningbo University, Ningbo 315211, People's Republic of China}
\email{jiangkan@nbu.edu.cn}
\author{Lifeng Xi}
\address{Department of Mathematics, Ningbo University, Ningbo 315211, People's Republic of China}
\email{xilifeng@nbu.edu.cn}
\thanks{This work is supported by the National Natural Science Foundation of China (Nos. 12671112, 12571096).}
\date{}

\begin{document}
\setlength{\abovedisplayskip}{7.5pt plus 2pt minus 2pt}
\setlength{\belowdisplayskip}{\abovedisplayskip}

\begin{abstract}
Let $C$ be the middle-third Cantor set and $D=2\dim_{\rm H}C-1$.
Fix an algebraic irrational $a>0$ and consider the intersections
$C\cap(aC+u)$ containing at least two points. We prove that they
all have Hausdorff dimension $D$ if and only if they are all uncountable.
In particular, $\dim_{\rm H}(C\cap\sqrt6\,C)=D$.
For almost every $a\in(13/11,33/13)$ the dimension formula holds
simultaneously for all such intersections, although the set of
exceptional slopes has Hausdorff dimension one. The Thue-Morse
sequence determines the endpoints of three maximal intervals on
which every irrational slope has the uncountability property.
At irrational slopes the Assouad dimension of a nonempty slice
is either $0$ or $D$. We give an arithmetic criterion for the
latter case when $u=0$.
For a noncollinear planar digit set in base $b$ with positive Bernoulli
weights $p_{ij}$, we prove that the projection $x+ay$ has an $L^2$
density at each algebraic irrational $a$ if and only if
$\sum p_{ij}^2<1/b$. This gives an $L^2$ density for the Bernoulli
convolution with contraction $3^{-1/2}$ and a continuous density at
$3^{-1/4}$. We construct a non-Liouville irrational direction in which
the natural measure on the middle-third dust has a singular projection
of full $L^q$ dimension for every finite $q>1$. For central Cantor
sets with $(\sqrt3-1)/2\le\lambda<1/2$, at most countably many
positive slopes admit a countable slice containing at least two points.
\end{abstract}
\maketitle

\section{Introduction}

Let $C$ be the middle-third Cantor set. For $a>0$ and $u\in\R$ write
\[
 E(a,u)=C\cap(aC+u),\qquad
 C=\left\{\sum_{j=1}^\infty x_j3^{-j}:x_j\in\{0,2\}\right\}.
\]
The map $x\mapsto (x,(x-u)/a)$ is bi-Lipschitz from $E(a,u)$ onto
the intersection of $C\times C$ with the line $x=ay+u$.
Since the Cantor dust has Hausdorff dimension $2\log_3 2$, the
expected dimension of a line section is
\[
 D=2s-1=\log_3(4/3),\qquad s=\HH C=\log_3 2.
\]
For every rational $a>0$, the Hausdorff dimension of
$E(a,0)$ can be computed by a graph-directed construction.
For related results on rational-slope slices of the
Sierpinski carpet, see Liu, Xi and Zhao~\cite{LXZ}.
For every irrational $a>0$, Shmerkin \cite[Corollary~6.4]{Sh} proved that
\begin{equation}\label{intro:upper}
 \HH E(a,u)\le\BB E(a,u)\le D\qquad(u\in\R).
\end{equation}
We study equality in \eqref{intro:upper} for a prescribed line.
Even for a fixed slope, a dimension formula valid for almost every
intercept need not apply to the line through the origin.

For $u=0$, Athreya, Reznick and Tyson \cite[Theorem~1.1(2)]{ART} proved that
\begin{equation}\label{bands}
 E(a,0)\ne\{0\}\quad\Longleftrightarrow\quad
 a\in\bigcup_{j\in\Z}3^j[2/3,3/2].
\end{equation}
For central Cantor sets see Zhang, Jiang and Li \cite[Theorem~1.1]{ZJL}.
Thus $C\cap aC$ contains a positive point whenever $1<a<3/2$.
Writing $H(a)=\HH E(a,0)$, we obtain
\[
 H(a)=D\qquad\text{for Lebesgue almost every }a\in(13/11,3/2).
\]
Indeed, Corollary~\ref{cor:origin} gives the assertion on $(2,33/13)$,
and for $1<a<3/2$ we have
\[
 E(3/a,0)=E(1/a,0)=a^{-1}E(a,0),
\]
since $(3/a)C=a^{-1}C\cup a^{-1}(2+C)$ and $2/a>1$.
The almost everywhere result leaves open the case of a specific
slope such as $\sqrt6\in(2,33/13)$. For $\alpha=3/\sqrt6=\sqrt{3/2}$
we prove
\begin{equation}\label{intro:six}
 \HH(C\cap\alpha C)=\HH(C\cap\sqrt6\,C)=D.
\end{equation}

Translates arise even in the study of $C\cap aC$. Let $1<a<3/2$
and $x=ay>0$ with $x,y\in C$. Delete the
common initial zeros in the ternary expansions of $x$ and $y$.
Both remaining expansions begin with a two, since otherwise the
larger number would be at least twice the smaller one. Writing
the two numbers as $(2+X)/3$ and $(2+Y)/3$ gives
$X-aY=2(a-1)$ with $X,Y\in C$. Thus
\[
 C\cap aC=\{0\}\cup\bigcup_{n\ge1}3^{-n}
           \bigl(2+E(a,2(a-1))\bigr).
\]
In particular, $H(a)=\HH E(a,2(a-1))$.

A slice can consist of a single point, as $E(a,1)=\{1\}$ shows.
When does a second point force equality in \eqref{intro:upper}?
Consider the set
\[
 \mathcal U=\{a>0:\text{every }E(a,u)\text{ containing at least two
 points is uncountable}\}.
\]
For $1<a<3$ we give a return condition on three intervals
which characterizes $\mathcal U$ (Lemma~\ref{witness}).

We use $\DP$ for packing dimension, $\dim_{\rm B}$ and $\BB$
for box and upper box dimensions, and $\AAss$ for Assouad dimension.
Write $A(a)=\AAss E(a,0)$.

\begin{theorem}\label{main:slices}
Let $a>0$ be an algebraic irrational. Then $a\in\mathcal U$ if and
only if, for every $u\in\R$ with $\#E(a,u)\ge2$,
\[
 \HH E(a,u)=\DP E(a,u)=\dim_{\rm B}E(a,u)=\AAss E(a,u)=D.
\]
The set $\mathcal U$ has the following properties.
\begin{enumerate}[{\rm (i)}]
\item It is open and invariant under $a\mapsto 3a$ and $a\mapsto1/a$.
Its complement in $(13/11,33/13)$ has Lebesgue measure zero and
Hausdorff dimension one.
\item It contains every irrational number in
\begin{equation}\label{intro:windows}
 (b_1,b_2),\qquad (b_3,b_4),\qquad (b_*,3/b_*),
\end{equation}
where the endpoints are given below. All six endpoints are irrational.
At each left endpoint $a$ we have $\#E(a,(1-2a)/3)=2$, and at
each right endpoint $a$ we have $\#E(a,-a/3)=2$.
\item For every $9/8<a<37/32$ there is a $u$ with $\#E(a,u)=2$.
\end{enumerate}
\end{theorem}

Let $\eta_j$ be the parity of the sum of the binary digits of $j$.
We read the Thue-Morse word $01101001\cdots$ in three bases,
replacing $1$ by the largest digit in each base. Write
\begin{equation}\label{intro:tm}
 \theta_q=\sum_{j=0}^{\infty}(q-1)\eta_jq^{-j-1}\quad(q=3,9,81),
 \qquad\theta=\theta_3.
\end{equation}
The endpoints in \eqref{intro:windows} are
\[
\begin{array}{ll}
 b_1=\dfrac{5-6\theta_9}{4-4\theta_9}=1.2191405\ldots,&
 b_2=\dfrac{9-6\theta_9}{8-12\theta_9}=1.2483350\ldots,\\[6pt]
 b_3=\dfrac{50-60\theta_{81}}{39-38\theta_{81}}=1.2784369\ldots,&
 b_4=\dfrac{90-60\theta_{81}}{71-102\theta_{81}}=1.2798706\ldots,\\[6pt]
 b_*=\dfrac{2-3\theta}{1-\theta}=1.5612804\ldots,&
 3/b_*=1.9214998\ldots .
\end{array}
\]
Since the endpoints are irrational and lie outside $\mathcal U$,
each interval is maximal for the property that \emph{every irrational}
in it belongs to $\mathcal U$. Maximality for algebraic irrationals
alone does not follow. Part~(iii) gives a two-point slice at
$2/\sqrt3$ but leaves $H(2/\sqrt3)$ undetermined.

For a line through the origin we must still check \eqref{bands}
before applying Theorem~\ref{main:slices}. For instance,
$\sqrt3\in\mathcal U$ but $E(\sqrt3,0)=\{0\}$.

To verify \eqref{intro:six}, note that $\theta_9>8/81$ since the
Thue-Morse word starts with $01$ and contains further ones.
As $\theta_9$ increases, $b_1$ decreases and $b_2$ increases.
Substituting $8/81$ gives
\[
 b_1<\frac{357}{292}<\alpha=\sqrt{3/2}<\frac{227}{184}<b_2 ,
\]
where the middle inequalities follow by squaring. Hence $\alpha\in\mathcal U$
and $\sqrt6=3/\alpha\in\mathcal U$. Both slopes satisfy
\eqref{bands}, so Theorem~\ref{main:slices} gives \eqref{intro:six}.

The same argument gives $H(a)=D$ for every algebraic irrational in
$(b_1,b_2)\cup(b_3,b_4)$, including $3^{1/5}$ and $\sqrt{18/11}$
(see \eqref{eq:examples}). In the larger interval $(13/11,3/2)$,
the equality $H(a)=D$ holds almost everywhere but fails for some
irrational slopes. In fact, the positive points of $C\cap aC$ can
form a single geometric progression.

Let $1<a<3/2$ and let $x$ be the largest point of $C\cap aC$.
Then $3^{-n}x\in C\cap aC$ for all $n\ge0$. By the decomposition
above, these are the only positive points if and only if
$E(a,2(a-1))$ is a singleton. To construct such a slope, we use two
ternary expansions whose tails differ by a shift of one place.
Let $h=(.d_1d_2\ldots)_3$ consist of the blocks $002$ and $022$,
beginning with $002$. Take
\[
 x=(.22d_2d_3\ldots)_3=\frac{8+3h}{9},\qquad
 y=(.20d_1d_2\ldots)_3=\frac{6+h}{9}.
\]
As we show at the \hyperref[sub:countable]{end of this section},
$a=x/y$ has a unique representation as a quotient of two points
of $C\cap[2/3,1]$.

The slope $a$ is irrational whenever the sequence of blocks is not
eventually periodic. Taking $022$ at block positions $j!+1$, $j\ge1$,
and $002$ elsewhere gives
\[
 h_0=\frac1{13}+6\sum_{j=1}^{\infty}27^{-(j!+1)},\qquad
 a_0=\frac{8+3h_0}{6+h_0}.
\]
Then $a_0$ is a Liouville number in $(13/11,3/2)$ and
\begin{equation}\label{intro:countable}
 C\cap a_0 C=\{0\}\cup
 \left\{\frac{8+3h_0}{3^{n+2}}:n=0,1,2,\ldots\right\}.
\end{equation}
Thus $H(a_0)=0$. The upper right first-level square contributes just
one point to the slice, and the lower left square contains a copy
of the entire slice at scale $1/3$.

\subsection*{Projections in a prescribed direction}
Magnifying a basic square met by $x=ay+u$ gives a parallel line
with a new intercept (Figure~\ref{fig:three}). Suppose that
$a\in\mathcal U$ and $1<a<3$. Whenever the line meets two
first-level squares, two disjoint parts of the slice return to
this configuration within a bounded number of steps
(Lemma~\ref{witness}). This already gives a positive lower bound
for the Hausdorff dimension.

To obtain $D$ we first count choices on typical lines by projecting
the natural measure on $C^2$. We then give extra weight to words
on lines with few choices. A second projection estimate controls
how often a path from a \emph{fixed} line visits these exceptional
lines (Proposition~\ref{prop:return}).

Let $X,Y$ be independent with the natural Cantor distribution and
let $\sigma_a$ be the law of $X-aY$. Since $1-Y$ has the same law as
$Y$, the law of $X+aY$ is a translate of $\sigma_a$. The proof
requires absolute continuity at the prescribed slope $a$.
We treat this problem for planar digit sets in any integer base.

Let $b\ge2$ be an integer, $\varnothing\ne\Omega\subset\{0,\ldots,b-1\}^2$
and $N=\#\Omega$. Define
\[
 K=\left\{\sum_{n\ge1} b^{-n}(i_n,j_n):(i_n,j_n)\in\Omega
                         \text{ for all }n\right\}.
\]
For $a\ne0$ let
\[
 U_a=\{x-ay:(x,y)\in K\},\qquad
 E_K(a,u)=\{x:(x,(x-u)/a)\in K\}.
\]
Choose the successive pairs independently with common
probabilities $p=(p_{ij})_{(i,j)\in\Omega}$, all positive. The
coordinates in a pair need not be independent. Let $\mu_{a,p}$ be
the distribution of $\sum_{n\ge1}b^{-n}(i_n+aj_n)$.

For homogeneous planar self-similar measures satisfying strong
separation and having similarity dimension greater than one,
Shmerkin and Solomyak \cite[Theorem~B(i)]{SS} obtained absolute
continuity outside a zero-dimensional set of directions. In our notation
the dimension condition is $-\sum p_{ij}\log p_{ij}>\log b$.
For $L^q$ densities, a more precise comparison follows from
Shmerkin's projection theorem. The planar similarities defining
$K$ satisfy the open set condition with the open unit square. Thus
\cite[Corollary~9.3]{Sh} gives a set $Z$ of slopes with $\HH Z=0$
such that, for $1<q<\infty$,
\[
 a\notin Z,\qquad \sum_{(i,j)\in\Omega}p_{ij}^q<b^{1-q}
 \quad\Longrightarrow\quad
 \mu_{a,p}\text{ has a density in }L^q(\R).
\]
Here the map from slope to angle is locally bi-Lipschitz, and changing
from the orthogonal projection to $x+ay$ only dilates the image.

For $q=2$ the condition on the weights is precisely \eqref{pcond}
below. Since the algebraic slopes form a countable set, the bound
$\HH Z=0$ does not exclude the possibility that $Z$ contains
all of them. See also the opening paragraph of \cite[Section~9]{Sh}.

\begin{theorem}\label{main:fourier}
Suppose that $\Omega$ is not contained in a line and $a$ is a real
algebraic irrational. Then $\mu_{a,p}$ has a density in $L^2(\R)$
if and only if
\begin{equation}\label{pcond}
             \sum_{(i,j)\in\Omega} p_{ij}^2<\frac1b .
\end{equation}
Under \eqref{pcond}, for every $A>0$,
\[
 \int_\R|\widehat\mu_{a,p}(\xi)|^2
                  \big(\log(2+|\xi|)\big)^A\,d\xi<\infty .
\]
\end{theorem}

Two estimates are available at a fixed algebraic irrational slope.
Write $D_q(\mu)$ for the $L^q$ dimension of a measure
(Section~\ref{sec:strip}). Algebraicity gives exponential separation,
so under \eqref{pcond} Shmerkin's dimension formula
\cite[Theorem~6.2]{Sh} gives $D_2(\mu_{a,p})=1$.
In Fourier terms this yields
\[
 \int_{|\xi|\ge1}|\widehat\mu_{a,p}(\xi)|^2
              |\xi|^{-\eps}\,d\xi<\infty\qquad(\eps>0).
\]
Indeed, for $0<\eps<1$ this follows from finiteness of the
$(1-\eps)$-energy by summing the correlation integrals at dyadic scales.
See also Yu \cite[Section~2.5]{Yu}. Theorem~\ref{main:fourier}
allows the decaying weight to be replaced by \emph{any positive power}
of $\log(2+|\xi|)$.

The other estimate concerns individual frequencies. In the proof of
\cite[Theorem~9.1]{Sh} the digits at every $k$th position are separated
from the remaining digits. The theorem assumes power Fourier decay
for the resulting sparse factor for infinitely many $k$. In the present
setting Varj\'u and Yu \cite[Corollary~1.8]{VY} give a bound of the form
$O((\log|\xi|)^{-c_k})$, $c_k>0$, for this factor. Indeed, choose
three noncollinear digits and subtract the first from the other two.
The ratio of the projections of the resulting vectors is algebraic
irrational, and the new contraction is $b^{-k}$. A power of the
logarithm does not suffice in the convolution criterion of
\cite[Theorem~4.4]{SS}.

For general irrational slopes, full $L^2$ dimension and logarithmic
Fourier decay together do not imply absolute continuity, even
under \eqref{pcond}. For the middle-third dust take
\[
 a_{\rm s}=\frac43+\sum_{j\ge1}3^{-1000^j}.
\]
Proposition~\ref{prop:singular} shows that $a_{\rm s}$ is irrational
and non-Liouville. The four maps are exponentially separated at
every level, and $\sigma_{a_{\rm s}}$ has full $L^q$ dimension for
every finite $q>1$. Its Fourier transform decays at least
logarithmically, yet $\sigma_{a_{\rm s}}$ is singular. Thus
finiteness of the irrationality exponent cannot replace algebraic
irrationality in Theorem~\ref{main:fourier}. In \eqref{intro:countable}
we counted the points on a single line at slope $a_0$. At slope
$a_{\rm s}$ the projected measure has full support on
$[-a_{\rm s},1]$ but gives full mass to a set of intercepts of
Lebesgue measure zero.

Separating the odd and even digits of a Bernoulli convolution
allows us to apply Theorem~\ref{main:fourier} with slope $\sqrt3$.
We obtain an $L^2$ density at contraction $1/\sqrt3$ and a continuous
density at $3^{-1/4}$. Corollary~\ref{cor:bernoulli} gives the exact
condition on the bias for the first assertion.

\subsection*{From a projection to a prescribed line}
For equal weights the condition is $N>b$. Since $U_a$ is the support
of $\mu_{-a,p}$, we apply Theorem~\ref{main:fourier} at $-a$.
For each algebraic irrational $a$ we then have $|U_a|>0$ and
\[
 \HH E_K(a,u)=\AAss E_K(a,u)=\log_b N-1
 \qquad\text{for Lebesgue almost every }u\in U_a
\]
by Corollary~\ref{critical}. For $\Omega=I\times J$ this applies to
$C_b(I)\cap(aC_b(J)+u)$, where $C_b(I)$ consists of the numbers
$\sum_{n\ge1}i_nb^{-n}$ with $i_n\in I$. For the Cantor dust we
use Theorem~\ref{main:fourier} with $b=3$ and $p_{ij}=1/4$.

Consider, for example, the two slopes
\[
 a_+=\sqrt{3/2},\qquad a_-=\frac{2}{\sqrt3}.
\]
Both $\sigma_{a_+}$ and $\sigma_{a_-}$ satisfy the logarithmically
weighted estimate of Theorem~\ref{main:fourier}. For each of these
slopes $\HH E(a,u)=D$ for almost every $u\in[-a,1]$.
Indeed, $C-aC=[-a,1]$ for $1<a<3$, as follows from the first-level
intervals in Section~\ref{sec:return}. At $a_+$ every slice with at least two
points has dimension $D$, whereas at $a_-$ some slice consists of
exactly two points by Theorem~\ref{main:slices}(iii). The return
condition in Lemma~\ref{witness} distinguishes the two slopes.

This distinction persists even for densities belonging to every
finite $L^q$, $q>1$. Corollary~\ref{cor:regularsmall} gives a set
of such slopes of Hausdorff dimension $\log_3 2$ for which the
positive points of $C\cap aC$ form a single geometric progression.

\subsection*{Assouad dimension and sums of powers}
For an arbitrary irrational slope the Assouad dimension takes
only two values. When $u=0$, deleting the first $n$ digits in
$x=3^{-n}(p+X)$, $y=3^{-n}(q+Y)$ changes $x=ay$ into
$X-aY=aq-p$. This suggests the notation
\[
 \Nt=\left\{\sum_{j=0}^{n-1}e_j3^j:n\ge1,\ e_j\in\{0,2\}\right\},
 \qquad \Delta(a)=\inf_{p,q\in\Nt,\ q>0}|aq-p|.
\]

\begin{samepage}
\begin{theorem}\label{main:assouad}
Let $a>0$ be irrational.
\begin{enumerate}[{\rm (i)}]
\item For every $u\in\R$ with $E(a,u)\ne\varnothing$, we have
\[
 \AAss E(a,u)\in\{0,D\}.
\]
\item For the line through the origin, we have
\begin{equation}\label{eq:criterion}
 A(a)=D\quad\Longleftrightarrow\quad \Delta(a)=0
 \quad\Longleftrightarrow\quad \overline{a\Nt-\Nt}=\R .
\end{equation}
\item We have $a\in\mathcal U$ if and only if every $E(a,u)$
containing at least two points has Assouad dimension $D$.
\end{enumerate}
\end{theorem}

\end{samepage}

The last equivalence in \eqref{eq:criterion} may be compared with
a theorem of Feng on sums of powers. For $\beta>1$ and a positive
integer $m$, let
\[
 Y_m(\beta)=\left\{\sum_{j=0}^{n-1}c_j\beta^j:
 n\ge1,\ c_j\in\{0,\pm1,\ldots,\pm m\}\right\}.
\]
Answering a question of Erd\H os, Jo\'o and Komornik,
Feng \cite[Theorem~1.2]{Feng} proved that $Y_m(\beta)$ is dense
in $\R$ if and only if $\beta<m+1$ and $\beta$ is not a Pisot
number. A key step in his proof is that, for $1<\beta\le m+1$,
the existence of \emph{any} finite accumulation point of $Y_m(\beta)$
implies that $0$ is an accumulation point
\cite[Theorem~1.6]{Feng}. By an argument of Drobot \cite{Drobot},
accumulation at $0$ is equivalent to density in $\R$
(see also \cite[p.~182]{Feng}).

In our case the base is fixed and the slope occurs in the digits.
Write
\[
 S_a=a\Nt-\Nt
 =2\left\{\sum_{j=0}^{n-1}c_j3^j:
 n\ge1,\ c_j\in\{0,-1,a,a-1\}\right\},
\]
and let $S_a'$ be the set of finite accumulation points of $S_a$.
For irrational $a>0$, accumulation at $0$ is again equivalent to
density by \eqref{eq:criterion}. The existence of a finite
accumulation point has a different geometric meaning.

\begin{corollary}\label{cor:spectrum}
For every irrational $a>0$,
\[
 \begin{aligned}
 S_a'\ne\varnothing &\quad\Longleftrightarrow\quad C\cap aC\ne\{0\},\\
 0\in S_a' &\quad\Longleftrightarrow\quad \overline{S_a}=\R
             \quad\Longleftrightarrow\quad A(a)=D .
 \end{aligned}
\]
For the Liouville number $a_0$ in \eqref{intro:countable},
\[
 \Delta(a_0)=\frac{3-a_0}{13}>0,\qquad
 \frac{3-a_0}{13}\in S_{a_0}' .
\]
Let $\mathcal T$ be the set of irrational $a>0$ for which
$S_a'\ne\varnothing$ but $0\notin S_a'$. Then
\[
 \HH(\mathcal T\cap J)=\DP(\mathcal T\cap J)=s
 \qquad\text{for }J=(0,\infty),\ (1,3/2)
 \text{ or }(2,2+\varepsilon),\quad \varepsilon>0.
\]
These equalities still hold if we also require $\HH S_a'>d$
for any fixed $0\le d<s$.
\end{corollary}

For every integer $N\ge2$ there are infinitely many rationals
$p/q$ with $|a_0-p/q|<q^{-N}$. Requiring both $p$ and $q$ to have
only the ternary digits $0$ and $2$ gives the sharp lower bound
\[
 \left|a_0-\frac pq\right|>\frac{3-a_0}{13q}
 \qquad(p,q\in\Nt,\ q>0).
\]
Indeed, equality would make $a_0$ rational, and points of $S_{a_0}$
approach $(3-a_0)/13$ from the right.

\begin{proof}
If $x=ay>0$ with $x,y\in C$, write $3^nx=p_n+X_n$ and
$3^ny=q_n+Y_n$ with $p_n,q_n\in\Nt$ and $X_n,Y_n\in C$. Then
\[
 aq_n-p_n=X_n-aY_n\in[-a,1].
\]
Since $q_n\to\infty$ and $a$ is irrational, these differences take
infinitely many distinct values. Conversely, take a bounded sequence
of distinct $aq_n-p_n$ in $S_a$. Let $k_n$ be the larger of the two
ternary lengths of $p_n,q_n$. Then $k_n\to\infty$ and, along a
subsequence, $3^{-k_n}(p_n,q_n)\to(x,y)\in C^2$. We have $x=ay$
and $\max(x,y)\ge2/3$, so $x>0$. The second line follows from \eqref{eq:criterion}, since $0\in S_a'$ if
and only if $\Delta(a)=0$.

We compute the gap for $a=a_0$. Since $1<a<3$, the four intervals
$(i-aj+[-a,1])/3$, $i,j\in\{0,2\}$, cover $[-a,1]$. Thus
$C-aC=[-a,1]$. Every $aq-p\in[-a,1]$ with $p,q\in\Nt$ therefore
comes from a prefix of a solution of $x=ay$ in $C^2$. Indeed, pad
$p,q$ with initial zeros to the same length and choose tails
$X,Y\in C$ with $X-aY=aq-p$.

By \eqref{intro:countable}, proved below, after deleting common
initial zeros we need only consider the pair
\[
 (x,y)=\left(\frac{8+3h_0}{9},\frac{6+h_0}{9}\right).
\]
The first digit pair $(2,2)$ gives the difference $2(a-1)$.
After the next pair $(2,0)$ the tails are $(3h_0,h_0)$.
Write $h_0=(.d_1d_2\ldots)_3$ and $w_k=(.d_{k+1}d_{k+2}\ldots)_3$.
After $k$ more pairs the difference is
\[
 w_{k+1}-aw_k=(3-a)w_k-d_{k+1},\qquad k\ge0.
\]
The ternary blocks of $h_0$ are $002$ and $022$. Every three
consecutive digits contain a two, so $w_k\ge\sum_{j\ge1}2\cdot
27^{-j}=1/13$. If $d_{k+1}=0$ the difference is at least
$(3-a)/13$. If $d_{k+1}=2$ it is at most $1-a$, and
$a-1>(3-a)/13$ since $a>4/3$. Values outside $[-a,1]$ have
absolute value greater than one. Finally, the block $022$ at
position $j!+1$ is followed by a run of $002$ blocks whose length
tends to infinity. Hence $w_{3(j!+1)}$ tends to $1/13$ from above.
This proves both assertions about $a_0$.

By \eqref{bands} and the first two assertions,
$\mathcal T\cap(1,3/2)$ is precisely the set $Z_A$ of
Corollary~\ref{cor:origin}. The relations
$3S_a\subset S_{3a}\subset S_a$ and $S_{1/a}=-a^{-1}S_a$
preserve membership in $\mathcal T$ and the dimension of $S_a'$
under $a\mapsto3a$ and $a\mapsto1/a$. By \eqref{bands}, every $a\in\mathcal T$
can be brought into $(1,3/2)$ by these maps and their inverses.
Countable stability of packing dimension and
Corollary~\ref{cor:origin} give $\DP\mathcal T\le s$.

For the lower bound fix $m\ge2$ and take the family
\eqref{eq:onefamily} below with
$h=(.002B_1\,02B_2\,02\ldots)_3$, $B_i\in\{0,2\}^{m-1}$.
As in the proof of Corollary~\ref{cor:origin}, the positive points
of $C\cap aC$ form a single geometric progression. Thus $A(a)=0$,
and the map $h\mapsto a$ is bi-Lipschitz for fixed $m$.
Choose the blocks independently with equal probabilities. By
considering disjoint trials, almost surely every finite string of
blocks occurs infinitely often. Such $h$ are irrational and form
a set of Hausdorff dimension $d_m=s(m-1)/(m+1)$. Indeed, each
cylinder of $n$ blocks has mass $2^{-n(m-1)}$ and lies in a
basic interval of length $3^{-3-n(m+1)}$, with gaps at least
this large between distinct intervals.

After the first $m$ pairs the tails are $(3h,h)$. Stopping just
before each separator $02$ gives the difference $(3-a)w$, where
$w$ is the tail of $h$ beginning at that separator. These tails
are distinct and every finite string of blocks recurs. Hence
\[
 S_a'\supset(3-a)\left\{(.02B_1\,02B_2\,02\ldots)_3:
                 B_i\in\{0,2\}^{m-1}\right\}.
\]
The set on the right has dimension $d_m$. The slopes just
constructed belong to $\mathcal T$ and form a set of dimension
$d_m$. Since $d_m\to s$ and $a\to3/2$ uniformly from below,
this gives the lower bound in $(1,3/2)$ even under the additional
condition $\HH S_a'>d$. Replacing $a$
by $3/a$ gives the same bound in $(2,2+\varepsilon)$.
\end{proof}

Combining \eqref{intro:six} with \eqref{eq:criterion}, we see that
$|\sqrt6\,q-p|$ can be made arbitrarily small with $p,q\in\Nt$
and $q>0$. The same conclusion holds for each of the four slopes
below. Indeed, by Theorem~\ref{main:slices},
\begin{equation}\label{eq:examples}
 H(3^{1/5})=H(\sqrt{18/11})=H(1+\sqrt2)=H(2+\sqrt3)=D.
\end{equation}
To check this, note that the prefix $0110$ gives
\begin{equation}\label{eq:fourbits}
 \frac{q^2-1}{q^3}<\theta_q<\frac{q^2-1}{q^3}+\frac{1}{q^4}.
\end{equation}
Using $\theta_9>80/729$ and $\theta_{81}>1/82$, we get
\[
 (1.24,1.248)\subset(b_1,b_2),\qquad
 (101/79,183/143)\subset(b_3,b_4).
\]
The interval $(1.24,1.248)$ contains $3^{1/5}$,
$3/(1+\sqrt2)$ and $(2+\sqrt3)/3$, while
$101/79<\sqrt{18/11}<183/143$. All four slopes in \eqref{eq:examples} satisfy
\eqref{bands}. In particular, $S_{1+\sqrt2}$ is dense in $\R$, while
$Y_2(1+\sqrt2)$ is uniformly discrete since $1+\sqrt2$ is a Pisot
number \cite[p.~182]{Feng}.

The phenomenon in \eqref{intro:countable} occurs arbitrarily close
to $2$. In every interval $(2,2+\varepsilon)$, the set of irrational
slopes for which the positive points of $C\cap aC$ form a single
geometric progression has Hausdorff and packing dimension $s$
(Corollary~\ref{cor:origin}). Yet $H(a)=D$ for almost every
$a\in(2,33/13)$.

In fact, for almost every $a\in(13/11,33/13)$ we have
\[
 \HH E(a,u)=D\qquad\text{for every }u\text{ with }\#E(a,u)\ge2 .
\]
Indeed, almost every such $a$ belongs to $\mathcal U$ by
Theorem~\ref{main:slices}(i), and the natural projection is absolutely
continuous for almost every $a$ by \cite[Theorem~B(i)]{SS}.
As the proof in Section~\ref{sec:translate} shows, for irrational
$a\in\mathcal U$ we use algebraicity only to establish absolute
continuity.
The exceptional slopes in this interval have Hausdorff dimension one,
even if we count only those admitting a two-point slice
(Proposition~\ref{prop:middle}).

\subsection*{Other contraction ratios}
When the middle gap is sufficiently small, at most countably many
slopes admit a countable slice with at least two points.
For $0<\lambda<1/2$ let $C_\lambda$ be the central Cantor set given by
\[
 C_\lambda=\lambda C_\lambda\cup(1-\lambda+\lambda C_\lambda).
\]
Write
\[
 E_\lambda(a,u)=C_\lambda\cap(aC_\lambda+u),\qquad
 s_\lambda=\frac{\log2}{\log(1/\lambda)},\qquad D_\lambda=2s_\lambda-1.
\]
Thus $C_{1/3}=C$. We shall use the two constants
\[
 \lambda_0=\frac{\sqrt3-1}{2}=0.366025\ldots,\qquad
 \lambda_1=\frac{3-\sqrt5}{2}=0.381966\ldots .
\]

\begin{theorem}\label{main:central}
Let $\lambda_0\le\lambda<1/2$. For every $a>0$ with
$a\notin\Q(\lambda)$, each $E_\lambda(a,u)$ containing at least
two points is uncountable.

There is a set $X_\lambda\subset(0,\infty)$ of Hausdorff dimension
zero such that
for every $a>0$ outside $X_\lambda$ and every $u\in\R$ with
$\#E_\lambda(a,u)\ge2$,
\begin{equation}\label{eq:centralall}
 \HH E_\lambda(a,u)=\DP E_\lambda(a,u)
 =\dim_{\rm B} E_\lambda(a,u)=\AAss E_\lambda(a,u)=D_\lambda .
\end{equation}
For each fixed $a>0$, $a\ne1$, the same assertion holds outside
a set of $\lambda\in[\lambda_0,1/2)$ of Hausdorff dimension zero.
If $\lambda\ge\lambda_1$, the requirement of a second point is
automatic for $u=0$.
\end{theorem}

For $\lambda=1/3$ the slopes admitting a countable slice with at least
two points form a set of Hausdorff dimension one. For
$\lambda\ge\lambda_0$ they all lie in the countable field
$\Q(\lambda)$. Moreover, outside a single set of contraction ratios
of Hausdorff dimension zero in $[\lambda_1,1/2)$,
\[
 \HH(C_\lambda\cap aC_\lambda)=D_\lambda
 \qquad\text{for every positive algebraic irrational }a .
\]
This follows by taking the union of the exceptional sets over the
countably many positive algebraic irrational slopes. The threshold
$\lambda_1$ for the existence of a second point in every direction
is sharp. We do not claim optimality of $\lambda_0$ in
Theorem~\ref{main:central}.

For a given $\lambda$ the distinction between rational and irrational
slopes can be misleading. For example, if $\lambda=\lambda_1$ and
$a=1+\lambda_1$, every slice with $-a<u<1$ is uncountable, yet
\[
 \HH(C_{\lambda_1}\cap aC_{\lambda_1})=\tfrac12>D_{\lambda_1}.
\]
In this example two different pairs of initial words give the same
projected interval. We return to this point in
Section~\ref{sec:central}.

This paper is organized as follows. In Sections~\ref{sec:strip}
and~\ref{sec:entropy}, we prove Theorem~\ref{main:fourier}.
We will prove Theorem~\ref{main:assouad} and give a
characterization of $\mathcal U$ in Sections~\ref{sec:return}
and~\ref{sec:translate}. Section~\ref{sec:windows} is devoted
to the proof of Theorem~\ref{main:slices}. Finally, we prove
Theorem~\ref{main:central} and give two algebraic examples
in Section~\ref{sec:central}.

Unless a base is indicated, logarithms are natural. Constants in
estimates may change from line to line. In Sections~\ref{sec:strip}
and \ref{sec:entropy} they may depend on the base, the digits, the
slope and the weights.

\subsection*{A countably infinite intersection}\label{sub:countable}
For $a=2$ a single progression is easy to obtain. If $x>0$ belongs
to $C\cap 2C$, remove the common initial zeros from $x$ and $x/2$.
Then $2/3\le x\le1$, so $x/2\in C\cap[1/3,1/2]=\{1/3\}$.
Thus $C\cap 2C=\{0\}\cup\{2\cdot3^{-n}:n\ge1\}$.

We prove \eqref{intro:countable}. Since $1/13=\sum_{k\ge1}2\cdot27^{-k}$,
the base-$27$ digits of $h_0$ are all $2$ except for an $8$ at
each position $j!+1$. The gaps between successive eights tend to
infinity, so the expansion is not eventually periodic. In ternary
the two blocks are $002$ and $022$. The first is $002$, and no
three consecutive digits are equal, even across a block boundary.

Thus $h_0$ is irrational, and so is $a_0$ since
$h_0=(6a_0-8)/(3-a_0)$. In fact, stopping the series after $j=N$
gives a rational $h_N$ with denominator dividing $Q_N=13\cdot27^{N!+1}$
and $0<h_0-h_N<7\cdot27^{-((N+1)!+1)}$.
The corresponding $a_N=(8+3h_N)/(6+h_N)$ has denominator at most
$7Q_N$ and satisfies $0<a_0-a_N<h_0-h_N$. The last bound is
smaller than $(7Q_N)^{-k}$ for every fixed $k$ and all large $N$,
as required.

We determine the intersection for a family of slopes that will
also be used in Corollary~\ref{cor:origin}. Let $m\ge2$ and let
$h\in C$ have a ternary expansion in the digits $0,2$ beginning
with $00$ and containing no run of more than $m$ equal digits. Set
\begin{equation}\label{eq:onefamily}
 x_m=\frac{3^m-1+3h}{3^m},\qquad
 y_m=\frac{2\cdot3^{m-1}+h}{3^m},\qquad a=\frac{x_m}{y_m}.
\end{equation}
The expansion of $x_m$ begins with $m$ twos followed by the digits
of $3h$, and that of $y_m$ begins with a two and $m-1$ zeros
followed by the digits of $h$. Thus both belong to $C$.
Since $0<h<1/9$, we have $4/3<a<3/2$.

Removing the first digit pair $(i,j)$ from a solution of
$x-ay=u$ gives
\[
 X-aY=3u-i+aj,\qquad X=3x-i,\quad Y=3y-j.
\]
Take a positive solution of $x=ay$ in $C^2$ and delete all common
initial pairs $(0,0)$. The next pair is $(2,2)$, since $x$ and
$y$ cannot lie in different first-level intervals when $1<a<3/2$.
Removing this pair leaves an equation $X-aY=u_1$ with
$u_1=2(a-1)$. We claim that the next $m-1$ pairs are all $(2,0)$.
Indeed, deleting such a pair replaces $u$ by $3u-2$. If the first $j-1$
pairs after $(2,2)$ are $(2,0)$, the resulting intercept is
\[
 u_j=1-3^{j-1}(3-2a),\qquad 1\le j\le m,\qquad
 u_m=(3-a)h>0.
\]
The identity for $u_m$ follows from \eqref{eq:onefamily}.
For $j<m$ we have $u_j\ge u_{m-1}=(2+u_m)/3>2/3$.
Thus $X\ge u_j>2/3$ and $Y\le(1-u_j)/a<1/3$. This forces
the next pair to be $(2,0)$ and proves the claim by induction.

It remains to solve $X-aY=(3-a)h$. For each ternary tail $w$ of
$h$, let $v=w$ if $w$ starts with $0$ and $v=1-w$ otherwise.
Reflection interchanges the digits $0$ and $2$.
Every such $v$ satisfies
\[
 \frac{1-2a/3}{3-a}=\frac{2/3-h}{1+3^m}
       <2\cdot3^{-m-1}\le v\le1/3 .
\]
The lower bound on $v$ follows because one of its first $m+1$
digits is a two. In the equation $X-aY=(3-a)v$ we must have
$Y\le1/3$, since $Y\ge2/3$ would give $X-aY\le1-2a/3$.
There are two cases.
\begin{itemize}
\item If $v$ starts with $00$, then
$X\le a/3+(3-a)/9<2/3$. Removing the forced pair $(0,0)$
replaces $v$ by $3v$.
\item If $v$ starts with $02$, then $X\ge2(3-a)/9>1/3$.
Removing the forced pair $(2,0)$ and reflecting both remaining
coordinates replaces $v$ by $1-3v$, since
$1-a-[3(3-a)v-2]=(3-a)(1-3v)$.
\end{itemize}
In both cases the new parameter is the next tail, reflected if
necessary to start with $0$. The same bounds on $v$ apply again.
Thus every digit pair is forced. Since $(3h,h)\in C^2$ solves the
equation for $v=h$, it is the unique solution. Restoring the
deleted pairs gives precisely
\[
 E(a,0)=\{0\}\cup\{3^{-n}x_m:n\ge0\}.
\]
Taking $m=2$ and $h=h_0$ proves \eqref{intro:countable}.

\section{A Fourier estimate in a strip}\label{sec:strip}

The sufficiency part of Theorem~\ref{main:fourier} leads to a
sum over lattice points in a strip. Indeed, if $P,Q$ are the nearest
integers to $\xi,a\xi$, respectively, then $|Q-aP|\le(1+|a|)/2$.
Lemma~\ref{lem:strip} gives the estimate for this sum that we need in
Section~\ref{sec:entropy}.

The following consequence of Shmerkin's $L^q$ dimension theorem
\cite[Theorem~6.2]{Sh} applies both to the strip of frequencies
considered here and to the words coding a slice in
Section~\ref{sec:return}.
Let $\nu$ be the self-similar measure generated by a finite family
of maps $x\mapsto rx+u_i$, $0<r<1$, with probabilities $q_i$.
Suppose that for some $c>0$ and infinitely many $n$ the translations
corresponding to distinct words of length $n$ differ by at least $c^n$.
This property is called \emph{exponential separation}. Then,
writing $q_*=\max_i q_i$, we have
\begin{equation}\label{eq:sh}
 \nu(J)\le C_\alpha |J|^\alpha,\qquad
 0<\alpha<\min\left\{1,\frac{\log q_*}{\log r}\right\},
\end{equation}
for every interval $J$. Here and below we omit the maps of weight zero.
The small-ball estimate in the last part of
\cite[Theorem~6.2]{Sh} gives \eqref{eq:sh} directly. An interval
of positive length $l$ lies in the open ball of radius $l$ about
its midpoint, and for $l$ bounded away from zero we use the total
mass one.

\subsection*{Necessity and the case of equality}
Write $\mathcal D_n$ for the dyadic partition of mesh $2^{-n}$.
Under exponential separation, \cite[Theorem~6.2]{Sh} gives, for $q>1$,
\[
 D_q(\nu):=\liminf_{n\to\infty}
 \frac{-\log\sum_{A\in\mathcal D_n}\nu(A)^q}{n(q-1)\log 2}
 =\min\left\{1,\frac{\log\sum_i q_i^q}{(q-1)\log r}\right\}.
\]
In particular $D_2<1$ when $\sum p_{ij}^2>1/b$, whereas
$D_2=1$ both at equality and below.
For example, with $b=3$ and digits $(0,0),(1,0),(0,1)$ of equal
weight, the projected digits at $a=\sqrt2$ are $0,1,\sqrt2$.
Here $D_q=1$ for every finite $q>1$, but the projected set has
length zero by \cite[Theorem~7(i)]{LW}. Adding $(1,1)$ and giving
the four digits equal weights gives $1/4<1/3$ and hence an $L^2$
density by the sufficiency proved below.

We give the argument for general weights. Suppose
$\mu_{a,p}=f\,dx$ with $f\in L^2(\R)$. The identity
$f(x)=b\sum_{(i,j)\in\Omega}p_{ij} f(bx-i-aj)$ holds almost everywhere.
On squaring and integrating, the diagonal terms alone give
\[
 \|f\|_2^2\ge b\sum_{(i,j)\in\Omega}p_{ij}^2\,\|f\|_2^2.
\]
If equality holds, all cross terms vanish almost everywhere. Thus
$U=\{f>0\}$ is, up to null sets, the disjoint union of
$(U+i+aj)/b$ over $\Omega$. Since $0<|U|<\infty$, we obtain $N=b$.

In this last case the projected attractor would have positive length.
Write $\pi(x,y)=x+ay$ and choose three noncollinear digits
$d_0,d_1,d_2\in\Omega$. The projected digits are distinct. Subtract
$\pi(d_0)$ from them and divide by $\pi(d_1-d_0)$. This only
translates and rescales the attractor. By Lagarias and Wang
\cite[Theorem~7(i)]{LW}, if a real digit set of cardinality $b$
contains $0,1$ and its base-$b$ attractor has positive length,
then all its digits are rational. But $\pi(d_2-d_0)/\pi(d_1-d_0)$
is irrational, since $\pi$ is injective on $\Q^2$ and the two
differences are linearly independent. This excludes equality.
Noncollinearity is essential. Equal weights on a
complete row of $b$ digits give a uniform interval measure.

\subsection*{A change of coordinates}
Assume \eqref{pcond}. We may take $b\ge3$. Indeed, in base two
we group consecutive pairs of levels. The new digits $2d+d'$ are
distinct in $\{0,1,2,3\}^2$, the new sum of squared weights is
$(\sum p_{ij}^2)^2<1/4$, and the projected random variable is unchanged.

For $\Omega=\{0,2\}^2$, the Fourier mask
$\sum p_{uv}e^{-2\pi i(ux+vy)}$ has modulus one at $(1/2,0)$.
We choose coordinates in which the mask has modulus one precisely
at the integer pairs. Fix a digit $d_0$ in the current alphabet.
Let $L$ be the subgroup of $\Z^2$
generated by the digit differences and let $P$ be the integer
matrix whose columns form a basis of $L$. Replace $d\in\Omega$ by
$P^{-1}(d-d_0)$, keeping its weight. These new integer digits have
differences generating $\Z^2$. They are still distinct modulo $b$,
since a difference in $b\Z^2$ would give an original difference
in $bP\Z^2\subseteq b\Z^2$. These are the only two properties of the
digits we shall use.

Write $(1,a)P=c(1,a')$. Here $c\ne0$ and $a'$ is algebraic and
irrational by the same independence argument. Changing the sign
of the second basis vector if necessary, we have $a'>0$. The original
random variable is $\pi(d_0)/(b-1)$ plus $c$ times the new one.
Both assertions on integrability are invariant under this change,
since the logarithmic weights at $\xi$ and $c\xi$ are comparable.
We again denote the digits, slope and weights by $\Omega,a,p$.

We use $\widehat\mu(\xi)=\int e^{-2\pi i\xi x}\,d\mu(x)$. Write
\[
 m_p(x,y)=\sum_{(u,v)\in\Omega}p_{uv}e^{-2\pi i(ux+vy)},\qquad
 \widehat\mu_{a,p}(\xi)=\prod_{j\ge1}m_p(b^{-j}\xi,b^{-j}a\xi).
\]
In estimating the product it is convenient to work with a smooth
logarithm, even at the zeros of $m_p$. By \eqref{pcond} we may
choose $\tau>0$ sufficiently small and then $\beta<1$ sufficiently
close to one, with $0<\tau,\beta<1$, so that
\begin{equation}\label{eq:rho}
 \rho=b^2\left(\tau+(1-\tau)\sum p_{ij}^2\right)^\beta<b .
\end{equation}
For $z\in\R^2$ define
\[
 V(z)=-\beta\log\big(\tau+(1-\tau)|m_p(z)|^2\big),\qquad
 E_n(z)=\sum_{j=1}^{n}V(b^{-j}z).
\]
Note that $V$ is smooth, nonnegative and $\Z^2$-periodic, and $E_n$
is $b^n\Z^2$-periodic. Equality in the triangle inequality for
$m_p(z)$ requires $z$ to have integer scalar product with every
digit difference. Since these generate $\Z^2$, $|m_p(z)|=1$
if and only if $z\in\Z^2$. Thus $V$ vanishes precisely
on $\Z^2$. Moreover, $|m_p(z)|^2\le e^{-V(z)/\beta}$. We shall use
the strict inequality $\beta<1$ at the end of Section~\ref{sec:entropy}.

\subsection*{Signed digits}
To represent the integer frequencies we use a different alphabet.
Let $h_b=\lfloor b/2\rfloor$, $J_b=\{h_b-b+1,\ldots,h_b\}$ and
$\omega_b=h_b/(b-1)<1$. A word $w=v_1\cdots v_n$ over
$\mathcal A=J_b^2$ represents the pair
\[
 [w]=\sum_{i=1}^n b^{n-i}v_i,\qquad
 \ell(P,Q)=Q-aP,\qquad r_0=0,\qquad r_i=br_{i-1}+\ell(v_i).
\]
Thus $r_i=\ell([v_1\cdots v_i])$. Since $J_b$ is a complete system
of residues modulo $b$, the last digit of an integer $x$ is determined.
Subtracting it and dividing by $b$ decreases $|x|$ strictly for $x\ne0$,
as $h_b<b-1$. Thus every integer pair has a unique finite expansion
up to leading zero columns. For $b=3$ this is the usual balanced
ternary expansion. For example, $(5,7)$ has word $(1,1)(-1,-1)(-1,1)$.
For even $b$ only one of the two representatives $\pm b/2$ is used.

Call a column \emph{active} if it is nonzero. Let $\mathcal W_{n,k}$
consist of words of length $n$ with first column active, $k$ active
columns in all, and $|r_n|\le H_0=(1+a)/2$. Every nonempty prefix
represents a nonzero pair, so $r_i\ne0$ for $i\ge1$. Since
$|r_{i-1}|\le (|r_i|+h_b(1+a))/b$ and $\omega_b\ge1/2$,
backward induction gives $|r_i|\le\omega_b(1+a)$. In particular
\begin{equation}\label{eq:res}
 0<|r_i|\le M:=2+a\qquad(1\le i\le n).
\end{equation}
For each integer $m\ge0$ and nonzero $z\in\Z^2$ with $\|z\|_\infty\le b^m$,
\begin{equation}\label{eq:norm}
 |\ell(z)|\ge c\,b^{-\kappa m},\qquad
 \kappa=[\Q(a):\Q]-1,\quad 0<c\le1.
\end{equation}
Indeed, take a fixed positive integer $d$ such that $da$ is an
algebraic integer. The norm of $d\ell(z)$ from $\Q(a)$ to $\Q$
is a nonzero integer. The $\kappa$ factors other than $d\ell(z)$
are each $O_a(b^m)$, which gives \eqref{eq:norm}.

Round $\xi,a\xi$ to the nearest integers $P,Q$, respectively. Then
$|Q-aP|\le H_0$. Unless $P=Q=0$, the word $w$ of $(P,Q)$ with no
leading zeros belongs to some $\mathcal W_{n,k}$. Since
\[
 \big|E_n(\xi,a\xi)-E_n(P,Q)\big|
 \le \|\nabla V\|_\infty\,\big|(\xi,a\xi)-(P,Q)\big|
               \sum_{j=1}^n b^{-j}\le C,
\]
the first $n$ factors of the Fourier transform give
\begin{equation}\label{eq:fourier}
 |\widehat\mu_{a,p}(\xi)|^2
 \le C\exp(-E_n([w])/\beta).
\end{equation}
Below $E_n(w)$ abbreviates $E_n([w])$. By periodicity,
\begin{equation}\label{eq:phase}
 E_n(w)=\sum_{i=1}^n V(\theta_i(w)),\qquad
 \theta_i(w)=\sum_{j=i}^{n}b^{i-1-j}v_j.
\end{equation}
Indeed, modulo $\Z^2$ the vector $b^{-(n+1-i)}[w]$ equals
$\theta_i(w)$. Hence this identity holds for arbitrary integer
columns. For signed words we have $\|\theta_i\|_\infty\le\omega_b$.
If $v_i$ is active, one coordinate of $\theta_i$ has absolute value
at least $(1-\omega_b)/b$, since $\theta_i=(v_i+\theta_{i+1})/b$
with $\theta_{n+1}=0$. It is also at most $\omega_b<1$. Compactness
and the description of the zeros of $V$ give $V(\theta_i)\ge c_*>0$.
On the other hand,
\[
 V(\theta_i(w))\le C|\theta_i(w)|
 \le C\sum_{j=i}^n b^{i-j}\ind_{\{v_j\ne0\}} .
\]
Summing over $i$ gives, for every signed word with $k$ active columns,
\begin{equation}\label{eq:cost}
 c_* k\le E_n(w)\le C k.
\end{equation}
We will also use the following observation. If $u,v$ are signed
words of lengths $l,j$, then for $1\le i\le l$,
$\theta_i(uv)-\theta_i(u)=b^{i-l-1}\theta_1(v)$.
Since $\|\theta_1(v)\|_\infty\le \omega_b$, the Lipschitz bound gives
\[
 |E_{l+j}(uv)-E_l(u)-E_j(v)|\le C
\]
with $C$ independent of both lengths. For the empty word we use energy zero.

\subsection*{An estimate in a strip}
We next estimate the sum of $e^{-E_L(z)}$ over integer pairs close
to a line of slope $a$. The factor $e^{\eps L}$ in the estimate will
suffice when $k$ is comparable with $L$. For $k=o(L)$ we need the
argument in Section~\ref{sec:entropy}.

\begin{lemma}\label{lem:strip}
Fix $C_1>0$. For every $\varepsilon>0$, every $L,R\ge1$ with $L$
an integer, and every $u\in\mathbb R$,
\[
 \sum_{\substack{z\in\mathbb Z^2,\ \|z\|_\infty\le Rb^L\\
                     |\ell(z)-u|\le C_1 R}}
             e^{-E_L(z)}
 \le C_\varepsilon(1+R)^3 e^{\varepsilon L}.
\]
\end{lemma}
\begin{proof}
Fix a positive integer $m$. Put $B=b^m$ and, for $w\in\mathcal A^m$, let
\[
 f(w)=e^{-E_m(w)},\quad Z=\sum_w f(w),\quad q_w=f(w)/Z.
\]
Since the mask digits are distinct modulo $b$, orthogonality on
$(\Z/b\Z)^2$ gives
\[
 \frac1{b^2}\sum_{v\in\mathcal A}|m_p((y+v)/b)|^2=\sum_{i,j}p_{ij}^2
 \qquad(y\in\R^2).
\]
By concavity of $x^\beta$ and \eqref{eq:rho},
$\sum_{v\in\mathcal A}e^{-V((y+v)/b)}\le\rho$. For a fixed suffix
only the first term of \eqref{eq:phase} depends on the first column.
Summing over successive columns gives $1\le Z\le\rho^m<B$,
where the lower bound comes from the zero word.

Let $\nu$ be the invariant probability for the maps
$x\mapsto(x+\ell([w]))/B$ with weights $q_w$. At level $j$ the
translations are $B^{-j}\ell([w_1\cdots w_j])$. Two distinct words
give different integer pairs whose difference has sup norm at most
$(b-1)\sum_{i=0}^{mj-1}b^i=B^j-1$. By \eqref{eq:norm}, the
translations are separated by at least $cB^{-(1+\kappa)j}$.

Take $R_0$ such that $\nu([-R_0,R_0])=1$ and put $s=e/Z$.
Then $s>\max_w q_w$ and $Bs>1$. If $s<1$, apply \eqref{eq:sh}
with $\alpha=-\log s/\log B$. If $s\ge1$, use the total mass one.
In either case every interval of radius $(1+R_0)B^{-j}$ has mass
at most $T_m s^j$. For $|\ell([w_1\cdots w_j])-u|\le1$, the
corresponding image of $[-R_0,R_0]$ lies in the interval of this
radius about $u/B^j$. Iterating the measure identity and retaining
these terms gives
\[
 \sum_{|\ell([w_1\cdots w_j])-u|\le1}\prod_{h=1}^j f(w_h)
 \le Z^j T_m s^j=T_m e^j .
\]
This argument allows the cylinder images to overlap.

By the bound following \eqref{eq:cost}, cutting at $j-1$ block
boundaries changes the energy by at most $Cj$, with $C$ independent
of $m$. Choose $m>(C+1)/\varepsilon$. The sum with the true energy
at length $mj$ is then at most $T_m e^{\varepsilon mj}$.
For a general length $L$, prepend fewer than $m$ zeros to reach
the next multiple of $m$. This preserves the integer pair and adds
at most $m\|V\|_\infty$ to the energy, so only the constant changes.

Finally each $z$ in the displayed sum of the lemma can be written uniquely
as $z=z_0+b^L h$ with $z_0$ a signed $L$-word value and
$\|h\|_\infty\le R+1$. The energy does not change. For each $h$ cover
the translated strip by $O(1+R)$ strips of half-width one. This gives
the three powers of $1+R$.
\end{proof}

\section{Sparse expansions and algebraic projections}\label{sec:entropy}
For a random variable $X$ with finite range we write
$\mathsf H(X)=-\sum_x\PP(X=x)\log\PP(X=x)$, with $0\log0=0$.
The conditional entropy $\mathsf H(X\mid Y)$ is the average of the
entropies of the conditional laws of $X$ given $Y=y$. We will use
the chain rule
\[
 \mathsf H(X,Y\mid Z)=\mathsf H(X\mid Z)+\mathsf H(Y\mid X,Z)
\]
and the fact that a variable taking at most $h$ values has entropy
at most $\log h$.
\begin{proposition}\label{prop:entropy}
For an arbitrary random word $W$ supported on $\mathcal W_{n,k}$,
\begin{equation}\label{eq:entropy}
 \mathsf H(W)\le \mathbb E\, E_n(W)+o(k).
\end{equation}
Here $o(k)$ means an upper error bounded by $\epsilon_n k$,
where $\epsilon_n\to0$ independently of $k$ and of the law on each
nonempty class.
\end{proposition}

Let $p_w$ be the probabilities of $W$ on $\mathcal W_{n,k}$.
By Jensen's inequality,
\[
 \mathsf H(W)-\EE E_n(W)
 =\sum_{p_w>0}p_w\log\frac{e^{-E_n(w)}}{p_w}
 \le \log\sum_{w\in\mathcal W_{n,k}}e^{-E_n(w)}
 \le \eps n+C_\eps,
\]
where the last inequality follows from Lemma~\ref{lem:strip}.
For small $k/n$, the error $\eps n$ may be much larger than $k$.
The Fourier bound \eqref{eq:fourier} uses $e^{-E_n(w)/\beta}$,
whereas Lemma~\ref{lem:strip} estimates the sum with weight
$e^{-E_n(w)}$. By \eqref{eq:cost}, the gain in the exponent,
$(\beta^{-1}-1)E_n(w)$, is of order $k$. An error of $o(k)$
therefore leaves exponential decay in $k$ even when $k/n\to0$.

We apply Lemma~\ref{lem:strip} to a sum of independent copies of a
block of $W$, each shifted by a random number of places. When few
columns are active, we can use many copies and incur the error in
the strip estimate only once. The difficulty is to recover the
individual blocks from the sum with little loss of entropy.

Suppose we know the column sums at each position and have read
all the copies up to position $i-1$.
If only one copy can be active at $i$, its next column is determined.
Having just one copy \emph{actually} active does not suffice, since
we might have no way of telling which copy it is. We therefore
estimate the number of positions at which a copy \emph{can} be
active, given its past. The bound on the residual in \eqref{eq:res}
gives a last possible position for each successive active column.
Lemma~\ref{lem:tail} controls the entropy needed to specify the
columns which occur much earlier than this last position.

\subsection*{Gaps between active columns}
We use the Subspace Theorem to rule out long final segments with
only a bounded number of active columns. We shall apply the same
estimate to shorter pieces of the word.

\begin{lemma}\label{lem:many}
Fix $M'>0$. Among all signed words of length $4R$, $R\in\mathbb N$,
with first column active
and $|\ell([w])|\le M'$, the minimum number of active columns in the
last $3R$ tends to infinity as $R\to\infty$. An empty minimum is $+\infty$.
In particular, uniformly on the nonempty classes $\mathcal W_{n,k}$,
\begin{equation}\label{eq:log}
 \log(2+n)=o(k)\qquad(n\to\infty).
\end{equation}
\end{lemma}

\begin{proof}
We first prove a claim in which the labels may be rational pairs.
This will allow us to eliminate one term at a time.
Fix $H>0$ and $d_1,\ldots,d_s\in\mathbb Q^2$. For all sufficiently
large integers $R$, there are no integers $p,q,e_1,\ldots,e_s$ with
$0\le e_i<3R$ satisfying
\begin{align*}
 R\le |p|+|q|,\qquad \max(|p|,|q|)&\le b^R,\\
 \left| b^{3R}(q-ap)+\sum_{i=1}^s b^{e_i}\ell(d_i)\right|&\le H .
 \tag{*}
\end{align*}
Here the exponents need not be distinct.

We use induction on $s$. At any stage put
$X=(b^{3R}p,b^{3R}q,b^{e_1},\ldots,b^{e_s})$ and
$S=\{\infty\}\cup\{l\text{ prime}:l\mid b\}$.
At every finite place take all coordinate forms. At infinity replace
the second coordinate by
\[
 X_2-aX_1+\sum_{i=1}^s\ell(d_i)X_{i+2}.
\]
The forms are algebraic and independent, since this substitution is
invertible. When $pq\ne0$, the product of the absolute values over
these places is bounded by
\[
 Hb^{4R+\sum e_i}\, b^{-6R-\sum e_i}
   = Hb^{-2R} < (b^{4R})^{-1/3}\le\|X\|_\infty^{-1/3}
\]
for large $R$. The integer form of the $S$-adic Subspace Theorem
\cite[Theorem~2.3]{Bilu} gives a finite list of nonzero rational relations,
one of which holds for $X$. Include the two coordinate relations
for $pq=0$. Write a relation as
\[
 b^{3R}(c_1p+c_2q)+\sum_i r_i b^{e_i}=0.
\]
Dividing this and $(*)$ by $b^{3R}$ gives
$|c_1p+c_2q|\le\sum_i|r_i|$ and
$|q-ap|\le H+\sum_i|\ell(d_i)|$.
If $(c_1,c_2)\ne(0,0)$, irrationality gives $c_1+ac_2\ne0$.
Both $p$ and $q$ are then bounded, contrary to $R\le|p|+|q|$.
This also proves the base case $s=0$.

In the remaining case choose $j$ with $r_j\ne0$.
Substitute $b^{e_j}=-\sum_{i\ne j}(r_i/r_j)b^{e_i}$ into $(*)$.
The same expression is obtained with $s-1$ labels
$d_i-(r_i/r_j)d_j$ for $i\ne j$. The induction hypothesis applies.
The list of relations is finite, so a single threshold works for all
of them. This proves the claim.

Apply the claim with $H=M'$ and $(p,q)=[v_1\cdots v_R]$.
The first column is active, so
\[
 (1-\omega_b)b^{R-1}\le\max(|p|,|q|)\le b^R.
\]
The size conditions hold for large $R$. A fixed bound on the
number of active columns in the last $3R$ permits only finitely
many lists of labels, all excluded by the claim.

For \eqref{eq:log} apply the first assertion with $M'=M$ to the
prefixes of lengths $4^{j+1}\le n$, using \eqref{eq:res}. The
corresponding ranges $(4^j,4^{j+1}]$ are disjoint. The lower bounds
for their active counts tend to infinity, so their average over the
$\lfloor\log_4 n\rfloor$ ranges also tends to infinity.
\end{proof}

By \eqref{eq:fourier}, \eqref{eq:cost} and \eqref{eq:log} the
Fourier transform already decays faster than every negative power
of $\log(2+|\xi|)$. For square integrability we still have to
control the sum over all the words at a level.

For $w\in\mathcal W_{n,k}$ let $1=t_1<\cdots<t_k$ be its active
positions and let $t_{k+1}=n+1$.
Once the word has been read through $t_{i-1}$, the next active position
$t_i$ has the following upper bound. For $2\le i\le k$ define
\begin{equation}\label{eq:deadline}
 T_i=\min\left(n,t_{i-1}+1+
 \left\lfloor\log_b\frac M{|r_{t_{i-1}}|}\right\rfloor\right),\qquad
 D_i=T_i-t_i.
\end{equation}
Indeed, $b^{t_i-t_{i-1}-1}|r_{t_{i-1}}|=|r_{t_i-1}|\le M$.
Thus $D_i\ge0$ and
\[
 D_i\le \min\{n-t_i,\log_b(M/|r_{t_i-1}|)\}.
\]
In particular a large $D_i$ requires a small residual just before
$t_i$. Let $D_1=0$. We shall need the following estimate for the
large values of $D_i$.

\begin{lemma}\label{lem:tail}
Uniformly over all the above words,
\[
 \lim_{S\to\infty}\ \sup_{n,k,w}
 \frac1k\sum_{\{i:D_i>S\}}\log(2+D_i)=0 .
\]
\end{lemma}
\begin{proof}
Let $L_1=0$, $C_0=\log_b(2/c)$ and $A=2(\kappa+1)$. For $i\ge2$ define
\[
 \sigma_i=-\log_b|r_{t_i-1}|,\qquad L_i=\min\left(n+1-t_i,\max\left(0,
 \left\lfloor\frac{\sigma_i-C_0}{A}\right\rfloor\right)\right).
\]
The preceding bound for $D_i$ gives $D_i\le C(1+L_i)$, also when
the minimum defining $L_i$ is attained at $n+1-t_i$.
We first explain the choice of $L_i$. For an integer
$u\in I_i=[t_i,t_i+L_i)$, let $m=u-t_i+1$ and $z=[v_{t_i}\cdots v_u]$.
Since $v_{t_i}$ is active, $z\ne0$ and \eqref{eq:norm} gives
$|\ell(z)|\ge c\,b^{-\kappa m}$. On the other hand, $m\le L_i$ and
$\sigma_i\ge C_0+AL_i$, so
\[
 b^m|r_{t_i-1}|\le (c/2)b^{m-AL_i}\le(c/2)b^{-\kappa m}.
\]
As $r_u=b^mr_{t_i-1}+\ell(z)$, we obtain
\begin{equation}\label{eq:local}
 |r_u|\ge (c/2)b^{-\kappa m},\qquad |\ell(z)|\le M+1 .
\end{equation}
If $i<l$, $t_l\in I_i$ and $L_l>0$, using $u=t_l-1$ gives
\begin{equation}\label{eq:sep}
 C_0+A L_l\le\sigma_l\le C_0+\kappa(t_l-t_i),
 \qquad t_l-t_i\ge (A/\kappa)L_l .
\end{equation}

Fix an integer $m\ge1$. By Lemma~\ref{lem:many} and \eqref{eq:local}, there is an integer $r=r(m)\ge0$, independent of $U,n,k$ and the word,
such that each interval
\[
 J(i,R)=[t_i+R,t_i+4R),\qquad R=4^\ell,\quad \ell\ge r,\quad 4R\le L_i,
\]
contains at least $m$ active columns. Indeed, apply Lemma~\ref{lem:many} to the word
of length $4R$ starting at $t_i$, with $M'=M+1$. Its first column is
active and \eqref{eq:local} applies at $u=t_i+4R-1$.

For $U>0$, mark the $h$ starts $t_i$ with $L_i>U$ and consider only intervals
$J(i,R)$ based at a marked start. Call such an interval bad if another
marked start $t_j$ satisfies
\[
                  R/2\le t_j-t_i<4R.
\]
We count the good and bad intervals separately.

\emph{Good intervals.} These are disjoint. This is clear for a common
start. If $J(i,R)$ meets $J(j,R')$ and $t_i<t_j$, write $d=t_j-t_i$.
Then $d<4R\le L_i$, so $2L_j\le d$ by \eqref{eq:sep}. The intersection gives
$R<d+4R'\le d+L_j\le 3d/2$. Hence $J(i,R)$ is bad.
There are therefore at most $k/m$ good intervals.

\emph{Bad intervals.} For each bad interval choose a witness $t_j$ as
above. Give each gap of length $g$ between consecutive marked starts
from $t_i$ to $t_j$ weight $2g/R$. The total weight is
$2(t_j-t_i)/R\ge1$. At a fixed scale $R$, the starts with $L_i\ge4R$
are at least $4R$ apart. Indeed, a smaller distance $d$ would give
$8R\le2L_j\le d$ by \eqref{eq:sep}. Thus each gap receives weight at most once
at this scale. Since it can receive weight only when $g<4R$, its
total weight is at most
\[
 \sum_{\ell\ge0:\,4^\ell>g/4} \frac{2g}{4^\ell}\le \frac{32}{3}<12.
\]
There are at most $12h$ bad intervals.

For each marked start the number of intervals is
$(\lfloor\log_4 L_i\rfloor-r)_+$. As $L_i$ is an integer, it follows that
\[
 h\log(1+U)\le \Sigma_U:=\sum_{L_i>U}\log(1+L_i)
 \le(\log 4)\big((r+13)h+k/m\big).
\]
For $\log(1+U)\ge2(r+13)\log4$, the term involving $h$ on the right
is at most $\Sigma_U/2$. Thus $\Sigma_U/k\le2(\log4)/m$. Since $m$ is arbitrary,
$\Sigma_U/k$ tends to zero uniformly as $U\to\infty$.
Now $D_i\le C(1+L_i)$. For large $S$, if $D_i>S$ then
$L_i>S/C-1$ and $\log(2+D_i)\le C'\log(1+L_i)$. 
This proves the lemma.
\end{proof}

\subsection*{The entropy of the exceptional entries}
For an integer $S\ge1$, let $Y_i=D_i$ if $D_i>S$ and $Y_i=*$ otherwise.
Put $Y=(Y_i)_{i=1}^k$ and write $p(y)=\mathbb P(Y=y)$. Take $q(*)=1$, $q(d)=(2+d)^{-2}$
for $d>S$ and $Q(y)=\prod_i q(y_i)$. By Jensen's inequality,
\[
\begin{aligned}
 \mathsf H(Y)-2\EE\sum_{D_i>S}\log(2+D_i)
 &=\sum_{p(y)>0}p(y)\log\frac{Q(y)}{p(y)}\\
 &\le\log\sum_{p(y)>0} Q(y)
 \le k\log\left(1+\sum_{d>S}\frac1{(2+d)^2}\right)
 \le\frac{k}{S+2}.
\end{aligned}
\]
The last inequality follows by comparison with the telescoping sum of
$1/((d+1)(d+2))$. Hence Lemma~\ref{lem:tail} gives
\begin{equation}\label{eq:side}
 \mathsf H(Y)\le \delta_S k,\qquad \delta_S\to0.
\end{equation}
We use the same $Y$ for
all blocks of $W$, with the original $n$ in \eqref{eq:deadline}.
\subsection*{The choice of blocks}
We divide $W$ into blocks. To shift a block to the right without
losing any of its columns we include a short interval immediately
following it. We choose these intervals using only the law of $W$,
before sampling the word.

Fix a large integer $J\ge2$. Use the integer coordinate $r=n+1-i$
measured from the right. For all $j$ with $2J\le 2^j\le n/2$ consider
the band $[2^j,2^{j+1})$ and let $B_j=\lfloor 2^j/J\rfloor$.
Among the intervals $[2^j+(l-1)B_j,2^j+lB_j)$, $1\le l\le J$,
choose one with the smallest expected number of active columns,
and denote it by $[c_j-B_j,c_j)$. All intervals here consist of
integer positions. Since the bands are disjoint, the sum of the
expected counts in the chosen intervals is at most $k/J$.

In the $r$-coordinate the main blocks are $[c_j,c_{j+1})$, where
for the largest $j$ we use $c_{j+1}=n+1$. The remaining positions
form a terminal word of length $O(J)$, since the smallest $2^j$
is less than $4J$. If there are no bands, $n<8J$ and the whole word
is terminal. In the original order a main block of length $L$ is
followed by $[c_j-B_j,c_j)$, which we call its buffer, of length
$B=B_j$. A buffer may be part of the next main block. We have
\begin{equation}\label{eq:block}
 F:=L+B\le 8JB,\qquad
 \sum_{\mathrm{blocks}} m\le(1+1/J)k,\qquad
 \sum_{\mathrm{blocks}} m_b\le k/J ,
\end{equation}
where $m$ and $m_b$ are the expected active counts in the extended
block (main block together with its buffer) and in the buffer alone.
Indeed, $2^j\le 2JB$ and $c_{j+1}\le4\cdot 2^j$, including the last
endpoint. This gives the first inequality. For the other two, the main
blocks are disjoint and only the buffers are counted in addition.
By \eqref{eq:log} the number of blocks is $O(\log(2+n))=o(k)$.

For one such block, starting at position $s$, denote the main word by
$U$ and the preceding prefix by $P$. Set $m_0=1+m$ and take
\[
 0<\eta<1/2,\qquad R=\max(1,\lfloor\eta B/m_0\rfloor).
\]
We have $R\ge \eta B/(2m_0)$ and $R-1\le\eta B/m_0$. It follows that
\[
 F/R\le16Jm_0/\eta,\qquad (R-1)m_0/(B+1)\le\eta.
\]
The first inequality will be used in estimating the error per copy.
The second will be used when two copies have active columns at the same
position.

Take $R$ independent copies $W^{(h)}$ of $W$. Write
$Y^{(h)},P_h,U_h,r_i^{(h)}$ for the variables in copy $h$.
Independently of the words, take independent uniform shifts $u_h$
in $\{0,\ldots,B\}$. In copy $h$ consider
\[
 A_h=0^{u_h} v^{(h)}_s\cdots v^{(h)}_{s+F-u_h-1}.
\]
Since $u_h\le B$, positions $u_h+1,\ldots,u_h+L$ of $A_h$ give
exactly $U_h$. For instance, when $L=3$ and $B=2$, a block
$v_1v_2v_3$ followed by $v_4v_5$ gives one of the three words
\[
 v_1v_2v_3v_4v_5,\qquad 0v_1v_2v_3v_4,\qquad 00v_1v_2v_3.
\]
Thus the shift can remove only columns from the buffer. Let
\[
 Z=\sum_{h=1}^R[A_h],\qquad
\mathcal G=((Y^{(h)},P_h,u_h))_{h=1}^R .
\]
Note that
\[
 \ell([A_h])=r^{(h)}_{s+F-u_h-1}-b^{F-u_h}r^{(h)}_{s-1}.
\]
Given $\mathcal G$, the second term is known, while the first has
absolute value at most $M$ by \eqref{eq:res}. Thus $Z$ lies in a
strip of known centre and half-width $MR$, and $\|Z\|_\infty\le Rb^F$.
For each value of $\mathcal G$ we apply Jensen's inequality as at the
beginning of this section to the conditional law of $Z$, with energy
$E_F$. By Lemma~\ref{lem:strip} with $L=F$ and $C_1=M$, on averaging
we obtain
\begin{equation}\label{eq:gibbs}
 \mathsf H(Z\mid\mathcal G)\le
 \mathbb E\, E_F(Z)+\varepsilon F+C_\varepsilon+3\log(1+R).
\end{equation}

\subsection*{Energy of the sum}
Write $d(x)=\operatorname{dist}(x,\Z^2)$. Since $V(0)=0$ and
$V$ has bounded second derivatives,
\[
 |V(x+y)-V(x)-V(y)|\le C d(x)d(y).
\]
Indeed, choose representatives $x',y'$ modulo $\Z^2$ of lengths
$d(x),d(y)$ and integrate the mixed derivative of
$V(sx'+ty')$ over the unit square. By induction, using
$d(x+y)\le d(x)+d(y)$ and \eqref{eq:phase} for the integer columns
$\sum_h(A_h)_i$, we obtain
\[
 \left|E_F(Z)-\sum_{h=1}^R E_F(A_h)\right|
 \le C\sum_{h<l}\sum_{i=1}^F d(\theta_i(A_h))d(\theta_i(A_l)).
\]

Let $p_i=\PP((A_h)_i\ne0)$. For each fixed word, an active column
of its extended block can reach $i$ for at most one of the $B+1$
shifts. Also the shift cannot increase the total number of active
columns. Hence $\max_i p_i\le m/(B+1)$ and $\sum_i p_i\le m$.
Writing $a_i=\EE d(\theta_i(A_h))$, we have
\[
 a_i\le C\sum_{j=i}^F b^{i-j}p_j,\qquad
 \max_i a_i\le Cm/(B+1),\qquad \sum_i a_i\le Cm .
\]
By independence the expected error in the preceding energy estimate
is at most
$CR(R-1)\sum_i a_i^2\le CR(R-1)m^2/(B+1)\le C\eta Rm$.
Separating $A_h$ into its initial zeros, $U_h$ and the remaining
part of the buffer changes the energy by at most a constant, by
the estimate following \eqref{eq:cost}. By \eqref{eq:cost} the
expected energy of the last part is at most $Cm_b$. Consequently
\begin{equation}\label{eq:sumenergy}
 \mathbb E\, E_F(Z)\le
 R\mathbb E\, E_L(U)+CR(1+m_b)+C\eta Rm .
\end{equation}

\subsection*{Recovering the separate words}
The sum $Z$ need not determine the column sums. Even in one
coordinate, the lists $(0,b-1)$ and $(1,-1)$ represent the same
integer $b-1$. Moreover, a column sum need not determine which of
the words $A_h$ contributed to it. We estimate the loss of entropy
in these two steps separately.

At position $i$ write $c_i=\sum_h(A_h)_i$ and let $\widetilde c_i$ be
$c_i$ clipped coordinate by coordinate to the interval $[h_b-b+1,h_b]$. Write
$e_i=c_i-\widetilde c_i$ and $e=(e_1,\ldots,e_F)$.
If $d$ copies are active at $i$, then $\|e_i\|_1\le2h_b d(d-1)$, since
$e_i=0$ for $d\le1$ and $\|e_i\|_1\le2h_b d$ otherwise. The expectation
of $d(d-1)$ is $R(R-1)p_i^2$ by independence. Thus
\[
 \mathbb E\sum_i\|e_i\|_1\le
 2h_b R(R-1)\sum_i p_i^2\le 2h_b\eta R m_0 .
\]
An integer-valued random variable $X$ with $\EE|X|=x$ has entropy
at most $G(x)=(1+x)\log(1+x)-x\log x+x\log2$, with $G(0)=0$.
Indeed, for $x>0$ comparison of $|X|$ with the geometric law
$g_j=x^j/(1+x)^{j+1}$, $j\ge0$, gives
$\mathsf H(|X|)\le-\EE\log g_{|X|}$. The sign contributes at most
$\PP(X\ne0)\log2\le x\log2$. Applying subadditivity to the $2F$
integer coordinates of $e$ and using the monotonicity and concavity
of $G$, we obtain
\begin{equation}\label{eq:clip}
 \mathsf H(e)\le 2F G(h_b\eta Rm_0/F)
 \le C\eta Rm_0\big(1+\log(1+16J/\eta^2)\big).
\end{equation}
Here we used $G(x)\le x(1+\log2+\log(1+1/x))$ and
$F/(Rm_0)\le16J/\eta$. Since
\[
 Z-\sum_{i=1}^F b^{F-i}e_i=\sum_{i=1}^F b^{F-i}\widetilde c_i,
\]
uniqueness of the signed expansion of length $F$ shows that $Z,e$
determine every $\widetilde c_i$ and hence every $c_i$.

Next suppose that $\mathcal G$ and the columns of all the copies
up to position $i-1$ are known. We describe which copies can be
active at $i$. If $i\le u_h$, then $(A_h)_i=0$. Otherwise
its original position is $s+i-u_h-1$, and we know all preceding
columns of $W^{(h)}$, including $P_h$. If all $k$ active columns
have occurred, the copy is excluded. Otherwise let $l$ be one plus
the number of active columns already read in this copy. For $l=1$
the only possible position is $1$. For $l>1$ we know $T_l$ from
\eqref{eq:deadline}, since it depends only on the word through
$t_{l-1}$. The possible positions are restricted to
\[
\{T_l-D_l\}\quad\text{if }(Y^{(h)})_l=D_l,\qquad
[T_l-S,T_l]\quad\text{if }(Y^{(h)})_l\text{ is a star}.
\]
Call copy $h$ a candidate if its original position passes this test.
Every active copy is a candidate. If there is just one candidate, its
column must equal $c_i$, even when $c_i=0$.

For a fixed unshifted word let $K$ be the number of active columns in
the extended block. Apply the test along this word before shifting.
Each $l$ gives at most $S+1$ candidate positions before and including
the actual $l$th active column. At most $K+1$ different indices $l$ can
occur in the block, including at most one whose active column comes
after the block. Hence the set of candidate positions has size at most
$(S+1)(K+1)$. Denote this set, in block coordinates, by $C(W)\subset\{1,\ldots,F\}$.
For shift $u_h$ the new set is exactly
$(C(W^{(h)})+u_h)\cap\{1,\ldots,F\}$.
Indeed, $Y^{(h)}$ and the prefix used at each retained original position
are unchanged. Thus, given $W^{(h)}$, the probability of being a
candidate at $i$ is
$\#(C(W^{(h)})\cap[i-B,i])/(B+1)$. Since
$\EE(K+1)=m_0$, the unconditional probability $q_i$ that a given
copy is a candidate at $i$ satisfies
\[
 \sum_i q_i\le(S+1)m_0,\qquad \max_i q_i\le(S+1)m_0/(B+1).
\]

Write $\mathbf A=(A_1,\ldots,A_R)$ and let $d_i$ count the
candidates at $i$. Given $Z,e,\mathcal G$ and all earlier columns,
the candidates are known. There is only one choice if $d_i\le1$
and at most $b^{2d_i}$ choices otherwise. Thus the conditional
entropy chain rule gives
\[
 \mathsf H(\mathbf A\mid Z,e,\mathcal G)
 \le (2\log b)\sum_i\EE\big[d_i\ind_{\{d_i\ge2\}}\big]
 \le (2\log b)\sum_i\EE[d_i(d_i-1)] .
\]
The chain rule averages over all values of the conditioning data.
Thus the expectation on the right is unconditional. We do not assume
that the copies remain independent when their sum is known.
The test along the actual
word in copy $h$ depends only on $W^{(h)}$ and $u_h$. The tests for
different copies are therefore independent before conditioning, and
$\EE[d_i(d_i-1)]=R(R-1)q_i^2$. It follows that
\begin{equation}\label{eq:decode}
 \mathsf H(\mathbf A\mid Z,e,\mathcal G)
 \le C R(R-1)\sum_i q_i^2\le C\eta(S+1)^2 R m_0 .
\end{equation}

\begin{proof}[Proof of Proposition~\ref{prop:entropy}]
The copies of $(U,P,Y)$ are independent of each other and of the
shifts. Moreover, $\mathbf A$ and the shifts determine all $U_h$.
By the chain rule,
\[
 \begin{split}
 R\mathsf H(U\mid P,Y)&=\mathsf H((U_h)_{h=1}^R\mid\mathcal G)\\
 &\le\mathsf H(Z\mid\mathcal G)+\mathsf H(e)
                   +\mathsf H(\mathbf A\mid Z,e,\mathcal G).
 \end{split}
\]
Use \eqref{eq:gibbs}, \eqref{eq:sumenergy}, \eqref{eq:clip} and
\eqref{eq:decode} and divide by $R$. With $C$ independent of the
four parameters $J,S,\eta,\varepsilon$ this yields
\[
 \begin{split}
 \mathsf H(U\mid P,Y)
 &\le\mathbb E\, E_L(U)+C m_b+C_\varepsilon\\
 &\quad+C m_0\left(\varepsilon J/\eta+
 \eta\big((S+1)^2+1+\log(1+16J/\eta^2)\big)\right).
 \end{split}
\]
Here $(\log(1+R))/R$ is bounded. We now return to the original
word $W$. Since $Y$ is a function of $W$, by the chain rule in
the original order of the main blocks we have
\[
 \mathsf H(W)=\mathsf H(Y)+\mathsf H(W\mid Y)
 \le \delta_S k+\sum_{\mathrm{blocks}}\mathsf H(U\mid P,Y)+O(J).
\]
The last term bounds the entropy of the terminal word. In this sum
$P$ consists precisely of all earlier main blocks. The buffers were
used only to estimate the individual terms. If there are $N_*$ blocks,
the estimate following \eqref{eq:cost} gives
$\sum_{\mathrm{blocks}} E_L(U)\le E_n(W)+CN_*$, and by \eqref{eq:block},
$\sum_{\mathrm{blocks}}m_0\le N_*+(1+1/J)k$.
Take $\varepsilon=\eta^2$ in the strip estimate. With $J,S,\eta$
fixed, the term $C_{\eta^2}N_*$ is $o(k)$ by \eqref{eq:log}.
Define $\epsilon_n$ as the supremum of
$(\mathsf H(W)-\EE E_n(W))_+/k$ over all nonempty classes and
all laws on them, with value zero if there is no such class.
Summing and dividing by $k$ gives
\[
 \limsup_{n\to\infty}\epsilon_n
 \le \delta_S+\frac C J+
 C\eta\big(J+(S+1)^2+1+\log(1+16J/\eta^2)\big).
\]
First let $\eta\downarrow0$ with $J,S$ fixed, then let $J,S$ tend
to infinity. This proves \eqref{eq:entropy}.
\end{proof}

\begin{proof}[Proof of the sufficiency in Theorem~\ref{main:fourier}]
For each nonempty class $\mathcal W_{n,k}$ define
\[
 Z_{n,k}=\sum_{w\in\mathcal W_{n,k}}\exp(-E_n(w)/\beta),\qquad
 \PP(W=w)=Z_{n,k}^{-1}\exp(-E_n(w)/\beta).
\]
By Proposition~\ref{prop:entropy} and \eqref{eq:cost},
\[
 \log Z_{n,k}=\mathsf H(W)-\beta^{-1}\EE E_n(W)
 \le -(1/\beta-1)c_* k+o(k)\le-c'k
\]
for all large $n$, uniformly in $k$, where $c'=(1/\beta-1)c_*/2>0$.
The frequencies rounded to a fixed pair $(P,Q)$ form a set of length
at most one, since $|\xi-P|\le1/2$. For a word of length $n$ we have
$\log(2+|\xi|)\le C(1+n)$. The pair $(0,0)$ and the finitely many
small levels contribute a bounded amount. Let $k_n$ be the least
$k$ with $\mathcal W_{n,k}\ne\varnothing$, taking $k_n=\infty$ if
the level is empty. For any fixed $A>0$, by \eqref{eq:fourier},
\begin{align*}
 \int_\R |\widehat\mu_{a,p}(\xi)|^2\big(\log(2+|\xi|)\big)^A\,d\xi
 &\le C_A+C_A\sum_{n\ge1}(1+n)^A\sum_{k\ge k_n}e^{-c'k}\\
 &\le C'_A\bigg(1+\sum_{n\ge1}(1+n)^A e^{-c'k_n}\bigg)<\infty.
\end{align*}
Indeed, by \eqref{eq:log}, $c'k_n\ge(A+2)\log(2+n)$ for all
large $n$. Plancherel's theorem now gives the desired $L^2$ density.
\end{proof}

\subsection*{Bernoulli convolutions at two algebraic parameters}
Let $\rho_{r,t}$ be the distribution of $\sum_{j\ge0}\epsilon_j r^j$,
where $0<r,t<1$ and the independent digits have
$\PP(\epsilon_j=1)=t$ and $\PP(\epsilon_j=0)=1-t$.
We use the contraction $r$ as the parameter. The usual choice of
digits $-1,1$ changes the distribution by an affine map.

\begin{corollary}\label{cor:bernoulli}
The measure $\rho_{3^{-1/2},t}$ has a density in $L^2(\R)$ if and only if
\begin{equation}\label{eq:bias}
 t^2+(1-t)^2<1/\sqrt3 .
\end{equation}
If \eqref{eq:bias} holds, then $\rho_{3^{-1/4},t}$ has a continuous
density $f$. In fact, for each $A>0$,
\[
 \sup_{x\in\R}|f(x+h)-f(x)|
 \le C_{A,t}\big(\log(1/|h|)\big)^{-A}\qquad(0<|h|<1/2).
\]
\end{corollary}

\begin{proof}
Write $v=1/\sqrt3$. Reading the even and odd places separately gives
\[
 \sum_{j\ge1}\epsilon_j v^j
  =\sum_{n\ge1}3^{-n}
       \big(\epsilon_{2n}+\sqrt3\,\epsilon_{2n-1}\big).
\]
The law on the left is a dilation of $\rho_{v,t}$ by $v$.
On the right the base is $3$, the slope is $\sqrt3$ and the four
digits in $\{0,1\}^2$ have weights $(1-t)^2,t(1-t),t(1-t),t^2$.
The sum of the squared weights is $(t^2+(1-t)^2)^2$.
Theorem~\ref{main:fourier} proves the equivalence, including the
failure of square integrability at equality.

Now set $r=3^{-1/4}$, so that $r^2=v$. The same splitting gives
$\widehat\rho_{r,t}(\xi)=\widehat\rho_{v,t}(\xi)\widehat\rho_{v,t}(r\xi)$.
By Cauchy--Schwarz and the last assertion of Theorem~\ref{main:fourier},
\[
 \int_\R|\widehat\rho_{r,t}(\xi)|(\log(2+|\xi|))^A\,d\xi<\infty
 \qquad(A>0).
\]
Fourier inversion gives a continuous density. To estimate its increment,
split the integral at $|\xi|=|h|^{-1/2}$. On the inner part
$|e^{2\pi ih\xi}-1|\le2\pi |h|^{1/2}$. On the outer part the logarithmic
weight is at least $2^{-A}(\log(1/|h|))^A$. This proves the estimate.
\end{proof}

In particular, \eqref{eq:bias} holds for $t=1/2$. For this bias
Yu \cite[Theorem~1.1]{Yu} proved H\"older continuity for Garsia
expansion parameters in $(1,\sqrt2]$. Both $\sqrt3$ and $3^{1/4}$
have Mahler measure $3$, whereas Garsia numbers have Mahler
measure $2$. The more general criterion in \cite[Theorem~1.2]{Yu}
requires a power bound on the Fourier transform. The proof above
uses an integral estimate and does not assume this bound.

Kittle and Kogler \cite{KK} obtained explicit non-Garsia examples
with continuous densities. For an algebraic contraction $r$ of degree
$d_r$ and Mahler measure $M_r$, the sufficient condition stated in
\cite[Theorem~1.3]{KK} for an $L^2$ density at $r^2$ and a continuous
density at $r$ is
\[
 r\ge 1-\left(\frac{\min\{1,\log M_r\}}
                       {1+d_r+\log M_r}\right)^3.
\]
At $r=3^{-1/4}$ the primitive minimal polynomial over the integers
is $3x^4-1$, so $d_r=4$
and $M_r=3$. The right hand side is $1-(5+\log3)^{-3}>0.995$,
whereas $3^{-1/4}<0.760$.

\subsection*{A singular projection in a non-Liouville direction}
The norm estimate \eqref{eq:norm} alone does not suffice for
Theorem~\ref{main:fourier}. In Lemma~\ref{lem:many} we used the
Subspace Theorem to show that the number of nonzero columns grows
faster than $\log n$. In the example below the analogue of
\eqref{eq:norm} holds, but along a sequence of frequencies there
are only $O(\log n)$ nonzero columns.

Nazarov, Peres and Shmerkin \cite[Theorem~4.1]{NPS} obtained a dense
$G_\delta$ set of singular convolutions of two Cantor measures with
different contraction ratios under arithmetic assumptions on those
ratios. Simon and V\'ag\'o \cite[Theorem~14]{SV} proved that a dense
$G_\delta$ set of projections of the natural measure on the Sierpi\'nski
carpet are singular. Here both factors are the middle-third Cantor
measure. We specify the slope and bound its rational approximations
from below.

\begin{proposition}\label{prop:singular}
Let $B=1000$ and
\[
 a_{\rm s}=\frac43+\sum_{j\ge1}3^{-B^j}\in(13/11,3/2).
\]
Then $a_{\rm s}$ is transcendental and
$|a_{\rm s}-p/q|\ge c q^{-B}$ for $p\in\Z$ and $q\ge1$ integral.
The natural projection $\sigma_{a_{\rm s}}$ is singular with respect
to Lebesgue measure and has support $[-a_{\rm s},1]$. Nevertheless,
the projected system is exponentially separated at every level,
\[
 D_q(\sigma_{a_{\rm s}})=1\quad(1<q<\infty),\qquad
 |\widehat\sigma_{a_{\rm s}}(\xi)|\lesssim
       (\log(2+|\xi|))^{-c_1}
\]
for some $c_1>0$.
\end{proposition}

\begin{proof}
In this proof abbreviate $a=a_{\rm s}$ and
$\mathcal R=\{0,1,B,B^2,\ldots\}$, so $a=\sum_{r\in\mathcal R}3^{-r}$.
Let $X=\sum_{j\ge1}X_j3^{-j}$ and $Y=\sum_{j\ge1}Y_j3^{-j}$,
where all the digits are independent and uniform on $\{0,1\}$.
Write $\gamma$ for the law of $X$ and $\mu$ for the law of $X+aY$.
Since $2X$ and $1-2Y$ have the natural Cantor distribution,
$\sigma_a$ is the image of $\mu$ under $z\mapsto2z-a$.
The four maps $z\mapsto(z+d)/3$ with $d=0,1,a,1+a$ send
$[0,(1+a)/2]$ to intervals covering it, since $1<a<3$.
This gives the assertion about the support.

\smallskip\noindent\emph{Rational approximation.}
The ternary expansion of $a$ is not eventually periodic. Truncating
it at position $B^k$ gives a reduced fraction $P_k/Q_k$ with
$Q_k=3^{B^k}$, $k\ge0$, and
\[
 Q_k^{-B}<a-P_k/Q_k<2Q_k^{-B}.
\]
Roth's theorem \cite{Roth} implies that $a$ is transcendental.
Given $q\ge1$ choose the least $k\ge0$ with $Q_k^{B-1}\ge4q$.
Then $Q_k\lesssim q^{B/(B-1)}$. If $p/q\ne P_k/Q_k$, then
\[
 |a-p/q|\ge(qQ_k)^{-1}-2Q_k^{-B}\ge(2qQ_k)^{-1}.
\]
Otherwise $q\ge Q_k$. In either case $|a-p/q|\gtrsim q^{-B}$.

Distinct level $n$ translations for $\mu$ differ by $3^{-n}(u+av)$
with $(u,v)\in\Z^2\setminus\{0\}$ and $|u|,|v|<3^n$.
They are thus separated by at least $c'3^{-Bn}$ at every level.
Shmerkin's formula \cite[Theorem~6.2]{Sh} gives
$D_q(\mu)=\min\{1,\log_3 4\}=1$ for every finite $q>1$.
For the logarithmic bound apply \cite[Corollary~1.8]{VY} with
translations $0,(1+a)/3,1/3,a/3$. The ratio of the second to the
third is $1+a$, which satisfies the same rational approximation bound.

In fact, the two estimates hold for the separate factors in the
splitting used in \cite[Section~9]{Sh}. For any $k\ge5$, write
$\mu=\mu_k*\nu_k$, where $\mu_k$ uses the digit pairs in positions
$k,2k,3k,\ldots$ and $\nu_k$ uses the remaining pairs.
The same argument with contraction $3^{-k}$ gives logarithmic
Fourier decay for $\mu_k$. In blocks of length $k$, the measure
$\nu_k$ has $4^{k-1}$ equally weighted maps of ratio $3^{-k}$.
Inserting the digit pair $(0,0)$ in each omitted position shows that
this system inherits exponential separation. Since $4^{k-1}>3^k$,
\cite[Theorem~6.2]{Sh} gives $D_2(\nu_k)=1$. We next show why
their convolution is nevertheless singular.

\smallskip\noindent\emph{Fourier coefficients at powers of three.}
Put $F=\widehat\mu$, $\phi(s)=(1+e^{-2\pi i s})/2$ and
$H(s)=\phi(s)\phi(as)$. Independence gives $F(s)=H(s/3)F(s/3)$.
Writing $\{u\}$ for the fractional part, set
\[
 d_{m,l}=\{3^{m-l}\}+\{a3^{m-l}\},\qquad
 D_N=\tfrac12\log_B N+\tfrac74 .
\]
For $1\le m\le N$ and $l\ge1$ we have
\[
 \sum_{j\ge1}d_{m,j}\le D_N,\qquad
 \sum_{n=1}^N d_{n,l}\le D_N .
\]
Indeed, the first fractional part contributes at most $1/2$ to either
sum. The second equals $\sum_{r\in\mathcal R,\,r>m-l}3^{m-l-r}$.
For fixed $r$, summing these terms along either a row or a column
gives at most $\sum_{j\ge1}3^{-j}=1/2$. There are
$2+\lfloor\log_B N\rfloor$ indices $r\le N$. Each $r>N$ contributes
at most $3^{N-r}/2$, giving at most $1/4$ in all.

Both fractional parts are at most $0.\overline{1100}_3=9/20$,
since any four consecutive ternary places contain at most two ones.
On $0\le x\le9/20$ we have $\cos(\pi x)\ge1-2x\ge e^{-6x}$
by concavity of the cosine and convexity of the exponential
($e^{27/10}>10$). Iterating the recursion and using $F(0)=1$ gives
\begin{equation}\label{eq:signal}
 |F(3^m)|=\prod_{l\ge1}|H(3^{m-l})|
 \ge e^{-6D_m}\gtrsim m^{-\eta},\qquad \eta=3/\log B<1/2 .
\end{equation}
Since $|\widehat\mu_k(3^m)|\ge |F(3^m)|$, no sparse factor with
$k\ge5$ has the power decay required in \cite[Theorem~9.1]{Sh}.
Bessel's inequality on $[0,2]$ also rules out an $L^2$ density for
$\mu$, since $\sum_m m^{-2\eta}=\infty$.

\smallskip\noindent\emph{Distinguishing the two measures.}
Put $C(s,t)=F(s-t)-F(s)\overline{F(t)}$. The identity
\[
 \phi(s-t)-\phi(s)\overline{\phi(t)}
 =\tfrac14(1-e^{-2\pi i s})(1-e^{2\pi i t})
\]
bounds the left side in modulus by $\pi^2\{s\}\{t\}$.
Applying this to the two factors of $H$ and using $|F|,|\phi|\le1$
in the recursion gives
\[
 |C(3s,3t)|\le |C(s,t)|+
 \pi^2\big(\{s\}\{t\}+\{as\}\{at\}\big).
\]
Iterating towards $(0,0)$, where $C$ vanishes, yields
$|C(3^m,3^n)|\le\pi^2\sum_{l\ge1}d_{m,l}d_{n,l}$.

Choose $|c_m|=1$ with $c_m F(3^m)=|F(3^m)|$ and write
$S_N(x)=\sum_{m=1}^N c_m e^{-2\pi i3^m x}$.
By \eqref{eq:signal}, $M_N=\int S_N\,d\mu\gtrsim N^{1-\eta}$.
Expanding the square and using the column and row bounds in turn gives
\begin{equation}\label{eq:variance}
 \int |S_N-M_N|^2\,d\mu
 \le\sum_{m,n=1}^N |C(3^m,3^n)|
 \le\pi^2\sum_{l\ge1}\Big(\sum_{m=1}^N d_{m,l}\Big)^2
 \le\pi^2 N D_N^2 .
\end{equation}
For normalized Lebesgue measure $\ell$ on $[0,2]$, orthogonality
gives $\int |S_N|^2\,d\ell=N$. Thus $S_N/M_N$ tends to $1$ in
$L^2(\mu)$ and to $0$ in $L^2(\ell)$. Any measure dominated by both
$\mu$ and $\ell$ must therefore vanish. This proves $\mu\perp\ell$,
and the affine change of variables gives the singularity of $\sigma_a$.
\end{proof}

\section{The dimension of a prescribed slice}\label{sec:return}

In this section we first study all the lines parallel to $x=ay$.
By enlarging a basic square met by such a line, we obtain a parallel
line whose intercept depends on the square. It is convenient to
change the intercept so that it always lies in $[0,1]$.

Fix $1<a<3$ and write
\[
 t=\frac{a-1}{a+1},\quad
 \cD=\{0,1-t,1+t,2\},\quad I=[0,1],\quad f_d(z)=\frac{z+d}{3}.
\]
A pair $(x,y)\in C^2$ gives a coding of the number
\begin{equation}\label{state}
 z=\frac{x+a(1-y)}{1+a}
   =\sum_{j\ge1}3^{-j}d_j,\qquad d_j\in\cD .
\end{equation}
In fact, if $x=(.x_1x_2\ldots)_3$ and $y=(.y_1y_2\ldots)_3$
with $x_j,y_j\in\{0,2\}$, then $1-y=\sum_{j\ge1}3^{-j}(2-y_j)$.
Thus $d_j=(x_j+a(2-y_j))/(1+a)$, and we have
\[
 \begin{array}{c|cccc}
  (x_j,y_j)&(0,2)&(2,2)&(0,0)&(2,0)\\ \hline
  d_j&0&1-t&1+t&2
 \end{array}.
\]
On the line $x=ay+u$ we have $z=(u+a)/(1+a)$. We call $z$ the
state of the line. Enlarging the first basic square corresponding
to $d_1$ replaces $z$ by $3z-d_1$.

Let $\pi_t$ denote the map in \eqref{state} from $\cD^{\mathbb N}$
to $I$, and let $F_z=\pi_t^{-1}(z)$. The distance between two
distinct sequences is $3^{-k}$ if their longest common prefix has
length $k$. The corresponding points of $C^2$ belong to the same
square of side $3^{-k}$, and in at least one coordinate they are
separated by a gap of length $3^{-k-1}$. Since projection onto the
first coordinate is bi-Lipschitz on $x=ay+u$, so is the map from
$F_z$ onto $E(a,u)$.

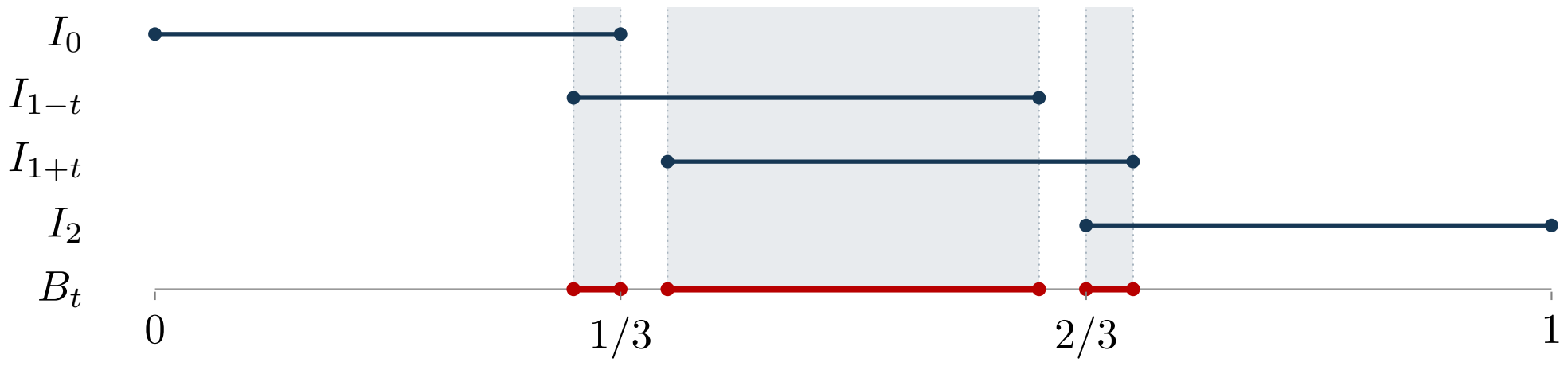
\begin{figure}[htb]
\centering
\begin{tikzpicture}[x=11.6cm,y=.53cm, every node/.style={font=\small}]
 \foreach \lft/\rgt in {.29965983/.33333333,.36700684/.63299316,.66666667/.70034017}{
   \fill[navy!10] (\lft,-.02) rectangle (\rgt,4.42);
   \draw[navy!38,densely dotted] (\lft,0)--(\lft,4.42) (\rgt,0)--(\rgt,4.42);
 }
 \foreach \lvl/\lft/\rgt/\sym in {4/0/.33333333/0,3/.29965983/.63299316/1-t,2/.36700684/.70034017/1+t,1/.66666667/1/2}{
   \node[anchor=east] at (-.039,\lvl) {$I_{\sym}$};
   \draw[navy,line width=1pt] (\lft,\lvl)--(\rgt,\lvl);
   \fill[navy] (\lft,\lvl) circle[radius=1.6pt] (\rgt,\lvl) circle[radius=1.6pt];
 }
 \node[anchor=east] at (-.039,0) {$B_t$};
 \draw[black!40] (0,0)--(1,0);
 \foreach \lft/\rgt in {.29965983/.33333333,.36700684/.63299316,.66666667/.70034017}{
   \draw[red!72!black,line width=1.55pt] (\lft,0)--(\rgt,0);
   \fill[red!72!black] (\lft,0) circle[radius=1.65pt] (\rgt,0) circle[radius=1.65pt];
 }
 \foreach \pt/\sym in {0/0,.33333333/{1/3},.66666667/{2/3},1/1}{
   \draw[black!50] (\pt,-.04)--(\pt,-.17) node[below,text=black] {$\sym$};
 }
\end{tikzpicture}
\caption{The four intervals $I_d$ for $a=\sqrt{3/2}$. Each shaded strip
corresponds to two possible first digits, including at its endpoints.}
\label{fig:choices}
\end{figure}

For $w=d_1\cdots d_n$ write $f_w=f_{d_1}\circ\cdots\circ f_{d_n}$,
$I_w=f_w(I)$ and $T_w=f_w^{-1}$. The empty word gives the identity.
In the rest of the paper $[w]$ denotes the cylinder of sequences
beginning with $w$. As $0<t<1/2$, the four intervals $I_d$
cover $I$. Hence every
$z\in I$ has a coding. In particular, a word $w$ can be continued
to a coding of $z$ if and only if $z\in I_w$. In this case we have
\[
 F_z\cap[w]=\{w\omega:\omega\in F_{T_wz}\}.
\]
This is a copy of $F_{T_wz}$ with distances multiplied by $3^{-|w|}$.
Since the cylinders of length $n$ are closed balls of radius $3^{-n}$,
\[
 N_n(z):=\#\{w:|w|=n,\ z\in I_w\},\qquad
 \BB F_z=\limsup_{n\to\infty}\frac{\log N_n(z)}{n\log 3}.
\]
At most two first digits are possible. Comparing the endpoints of
$I_d$, we see that there are two choices precisely for $z$ in
\begin{equation}\label{branch}
 B_t=\left[\frac{1-t}{3},\frac13\right]\cup
 \left[\frac{1+t}{3},\frac{2-t}{3}\right]\cup
 \left[\frac23,\frac{2+t}{3}\right].
\end{equation}
On the middle component of $B_t$ the two children are
$3z-1+t$ and $3z-1-t$ (Figure~\ref{fig:choices}). Their distance
is $2t$, independently of $z$. We shall use this observation to construct
lines meeting the dust in exactly two points.

Let $\nu_a$ be the image under $\pi_t$ of the Bernoulli measure giving
each digit probability $1/4$. This is the law of $X/(1+a)$, where
$X$ has law $\mu_{a,p}$ for $b=3$, $\Omega=\{0,2\}^2$ and $p_{ij}=1/4$.

\begin{proposition}\label{prop:return}
Suppose $a$ is irrational, $\nu_a$ is absolutely continuous, and
there is a nondegenerate closed interval $J_0\subset(0,1)$ such that
$\BB F_z>0$ for every $z\in J_0$. Then for every $z\in I$,
\[
 \HH F_z=\DP F_z=\dim_{\rm B}F_z=\AAss F_z\in\{0,D\}.
\]
The common value is $D$ whenever $\BB F_z>0$.
\end{proposition}

An estimate valid for almost every state may fail at the particular
state $z=a/(1+a)$ corresponding to the line through the origin.
The positivity of the upper box dimension throughout $J_0$ ensures
that each $z\in J_0$ admits two incomparable words of uniformly
bounded length leading back to $\intt J_0$. Iterating these two
choices gives a positive lower bound for the Hausdorff dimension.
To obtain $D$ we count returns of a given length. Absolute continuity
gives the required estimate for almost every state. For a prescribed
starting state we apply \eqref{eq:sh} with probabilities that give
extra weight to words from states with few returns.

\subsection*{Words of equal length}
For irrational $a$ and a fixed block length $q$, all subsystems
on words of length $q$ satisfy exponential separation. In fact at
level $l$ a difference of translations is
\[
 2(P+aQ)/((1+a)3^{ql}),\quad
 (P,Q)\in\Z^2\setminus\{(0,0)\},\quad |P|,|Q|\le3^{ql}.
\]
Indeed, after multiplying by $(1+a)3^{ql}/2$, the two coefficients
are differences of integers with ternary digits $0,1$. They cannot
both vanish since the two words are different. For infinitely many $l$
every such pair satisfies
$|P+aQ|\ge3^{-2ql}$. Otherwise choose a violating pair at each
large $l$. Two consecutive pairs have determinant of absolute value
at most $3^{q(l+1)-2ql}+3^{ql-2q(l+1)}$, so eventually all
these determinants are zero. Since a violating pair has $Q\ne0$,
the quotients $-P/Q$ would be eventually constant and tend to $a$,
a contradiction.

In particular, if a probability vector $(p_w)_{|w|=q}$ satisfies
$\max p_w\le3^{-q}$, then for every $\eta>0$,
\begin{equation}\label{blockmass}
 \sum_{\substack{|w_i|=q\\z\in I_{w_1\cdots w_l}}}
     p_{w_1}\cdots p_{w_l}
 \le C_{q,p,\eta}3^{-ql}e^{\eta l}\qquad(z\in I).
\end{equation}
Indeed, the symbolic cylinders in the sum are disjoint, and their
images lie in $[z-3^{-ql},z+3^{-ql}]$. Apply \eqref{eq:sh} with
contraction ratio $3^{-q}$ and $0<\alpha<1$ so close to $1$ that
$(1-\alpha)q\log3<\eta$. In particular, for $q=1$ and equal weights
we obtain $4^{-l}N_l(z)\le C_\eta 3^{-l}e^{\eta l}$ and hence
$\BB F_z\le D$ for every $z$.

\subsection*{Coding fibres and the Assouad dimension}
We give the interval argument in a slightly more general form.
Recall that $\AAss F$ is the infimum of $h$ for which $F$ in every
ball of radius $R$ can be covered by at most $C_h(R/\delta)^h$
balls of radius $\delta$, uniformly for $0<\delta<R\le1$.
For the upper bound on coding fibres under exponential separation
see also Simon and Xiao \cite[Proposition~1.4(2)]{SX}. The point
here is to decide when the upper bound is attained.

Let $g_i(x)=rx+b_i$, $1\le i\le m$, where $0<r<1$ and
$\bigcup_i g_i(I)=I=[0,1]$. Assume exponential separation as in
Section~\ref{sec:strip}. Write $Q_n(z)$ for the number of length-$n$
words $w$ with $z\in g_w(I)$. Let $F_z^g$ be the set of codings of
$z$, with distance $r^j$ for a common prefix of maximal length $j$.
The possible states after deleting a prefix form the set
\[
 \mathcal O_g(z)=\{g_w^{-1}(z):z\in g_w(I)\},
\]
where the empty word is allowed.

\begin{lemma}\label{avoid}
Let $V$ be a nonempty open interval with $\overline V\subset(0,1)$
and $K=I\setminus\bigcup_w g_w(V)$. Then $\max_{y\in K}Q_n(y)=\exp(o(n))$.
Moreover, for every $z\in I$,
\begin{equation}\label{eq:fibreA}
 \AAss F_z^g=
 \begin{cases}
 \log m/\log(1/r)-1 &\text{if }\overline{\mathcal O_g(z)}=I,\\
 0 &\text{otherwise}.
 \end{cases}
\end{equation}
\end{lemma}
\begin{proof}
Write $L=\log(1/r)$. Fix a nonempty list $\mathcal L$ of distinct
$q$-words. The corresponding subsystem has exponential separation.
Indeed at any separated level $n$, extend two distinct words of
length $q\lfloor n/q\rfloor$ by the same suffix to length $n$.
Their translation difference is unchanged, and the added length is
less than $q$. Thus at infinitely many levels $l=\lfloor n/q\rfloor$
of the subsystem the separation is at least $c^{q(l+1)}\ge(c^{2q})^l$, where
$0<c<1$ is the original separation constant.

Give the maps of this subsystem equal weights. By \eqref{eq:sh},
for every $\eta>0$,
\begin{equation}\label{subalphabet}
 \max_{y\in I}\#\{(w_1,\ldots,w_l)\in\mathcal L^l:
       y\in g_{w_1\cdots w_l}(I)\}
 \le C_{\mathcal L,\eta}
 \exp\big(l(\max\{\log\#\mathcal L-qL,0\}+\eta)\big).
\end{equation}
In fact the images counted on the left lie in the ball of radius
$r^{ql}$ about $y$. The symbolic cylinders are disjoint, each of
mass $(\#\mathcal L)^{-l}$. Use an exponent arbitrarily close to
$\min\{1,\log\#\mathcal L/(qL)\}$ in \eqref{eq:sh}. A one-word
list is immediate.

Take a closed interval $J\subset I$ of positive length. Follow a
coding of its midpoint until $|g_w(I)|\le |J|/2$ for the first time.
Then $g_w(I)\subset J$ and $|g_w(I)|>r|J|/2$. Thus $J$ contains
an open interval $g_w(V)$ disjoint from $K$, of length exceeding
$r|J||V|/2$. Fix an integer $b_0>4/(r|V|)$. On dividing $J$ into
$b_0$ equal parts, at least one closed part lies in this gap.
Starting with $I$ and repeating the argument, we obtain
$d_0=\BB K\le\log(b_0-1)/\log b_0<1$.

Notice that $0,1\in K$. If $y\in K\cap g_v(I)$, then $g_v^{-1}(y)\in K$, since otherwise
$y\in g_{vw}(V)$ for some $w$. Consequently $M_n=\max_K Q_n$
satisfies $M_{n+j}\le M_nM_j$, and
$b=\lim_n(\log M_n)/(nL)$ exists. Let $\mathcal L_q$ consist of
the $q$-words with $g_w(I)\cap K\ne\varnothing$. A path from $K$
uses only blocks in $\mathcal L_q$. By \eqref{subalphabet},
\[
 b\le\max\{0,\log\#\mathcal L_q/(qL)-1\}.
\]
Cover $K$ by $O_\eps(r^{-q(d_0+\eps)})$ intervals of length $r^q/2$.
For each $w\in\mathcal L_q$ choose $y_w\in K\cap g_w(I)$ and assign
$w$ to a covering interval containing $y_w$. Among the points assigned
to the same interval let $y_-$ and $y_+$ be the smallest and the
largest. Since $y_+-y_-\le r^q/2$, each $g_w(I)$ of length $r^q$
in this group contains $y_-$ or $y_+$. Thus at most
$Q_q(y_-)+Q_q(y_+)\le2M_q$ words are assigned to one interval.
It follows that
\[
 \#\mathcal L_q\le C_\eps M_q r^{-q(d_0+\eps)},\qquad
 b\le\max\left\{0,\frac{\log(C_\eps M_q)}{qL}+d_0+\eps-1\right\}.
\]
Letting $q\to\infty$ and then $\eps\downarrow0$, we have
$b\le\max\{0,b+d_0-1\}$. Since $d_0<1$, this gives $b=0$.

Now let $M_n(z)=\max_{y\in\mathcal O_g(z)}Q_n(y)$. This sequence
is again submultiplicative. A closed ball of radius $r^k$ in $F_z^g$
is a cylinder of length $k$. If its remaining state is $y$, precisely
$Q_n(y)$ balls of radius $r^{k+n}$ are needed to cover it.
Conversely, every $y\in\mathcal O_g(z)$ occurs in this way for some
$k$. Hence the Assouad estimate at these radii is equivalent to
$M_n(z)\le C_h r^{-nh}$ for every $n$. Rounding the radii to powers
of $r$ changes their ratio by at most a fixed factor. By
submultiplicativity,
\begin{equation}\label{eq:treeA}
 \AAss F_z^g=\lim_{n\to\infty}\frac{\log M_n(z)}{nL}.
\end{equation}
If $\mathcal O_g(z)$ is not dense, choose $V$ as above disjoint from it.
Every successor of a point of $\mathcal O_g(z)$ belongs to
$\mathcal O_g(z)$, so $\mathcal O_g(z)\subset K$ and the limit
in \eqref{eq:treeA} is zero.
Otherwise, for each $n$ we have
\[
 \int_I Q_n(y)\,dy=\sum_{|w|=n}|g_w(I)|=(mr)^n.
\]
Off the finitely many endpoints $Q_n$ is locally constant, so on
some open interval $Q_n\ge(mr)^n$. By density this interval meets
$\mathcal O_g(z)$.
Hence $M_n(z)\ge(mr)^n$. The reverse bound for the exponent follows
from \eqref{subalphabet} with all one-letter words, since $mr\ge1$.
\end{proof}

\subsection*{The line through the origin}
\begin{proof}[Proof of Theorem~\ref{main:assouad}(i) and (ii)]
For $1<a<3$ apply Lemma~\ref{avoid} to the four maps $f_d$.
Here $Q_n=N_n$, $F_z^g=F_z$ and $\log_3 4-1=D$, which gives the
dichotomy for every intercept. For $u=0$ the initial state is
$x_a=a/(1+a)$. Write $S_a=a\Nt-\Nt$. Then
\begin{equation}\label{eq:orbitA}
 \mathcal O_f(x_a)=\left(\frac{a+S_a}{1+a}\right)\cap I .
\end{equation}
Indeed, if $p,q$ are the first $n$ digits of the two coordinates
read as integers, the remaining line has equation $X-aY=aq-p$.
Its state is $(a+aq-p)/(1+a)$ by \eqref{state}. Conversely, pad the two
integer words on the left with zeros to give them equal length.
Every remaining state in $I$ has a coding, so this prefix extends.

If $\Delta(a)>0$ then $S_a$ misses $(0,\Delta(a))$. Thus
$\mathcal O_f(x_a)$ misses an interval immediately to the right of
$x_a$, and \eqref{eq:fibreA} gives $A(a)=0$. We show that $\Delta(a)=0$
implies $\overline{S_a}=\R$ for every positive irrational $a$.
By irrationality the approximating differences are nonzero.
Choose $S=S_a$ or $S=-S_a$ with arbitrarily small positive elements.
For $v\in S$ fix a representation and choose $k$ larger than both
digit lengths. For instance, if $S=S_a$, $v=aq-p$ and
$v_1=aq_1-p_1$, we have
\[
 v+3^jv_1=a(q+3^jq_1)-(p+3^jp_1)\qquad (j\ge k).
\]
In each sum the two sets of nonzero digit positions are disjoint.
Thus there is no carry. The same argument applies to $-S_a$, so
\[
 v+3^j S\subset S\qquad(j\ge k).
\]
Given $x>v$, choose $\delta\in S$ with $0<3^k\delta<x-v$ and take
the largest $j$ with $3^j\delta\le x-v$. Then $v'=v+3^j\delta\in S$
and $0\le x-v'\le 2(x-v)/3$, since $3^{j+1}\delta>x-v$.
If $v'\ne x$, repeat with $v'$ and a new $k$. The error tends to zero.
Both choices of $S$ are unbounded below, since $-2\cdot3^n\in S_a$
and $-2a\cdot3^n\in-S_a$. Thus $S_a$ is dense in $\R$. Conversely, every positive element
$aq-p$ of $S_a$ has $q>0$, so density implies $\Delta(a)=0$. Equations~\eqref{eq:fibreA} and
\eqref{eq:orbitA} now prove \eqref{eq:criterion} for $1<a<3$.

In general, $3S_a\subset S_{3a}\subset S_a$, so density is unchanged
on replacing $a$ by $3a$. Since $C/3\subset C$,
$E(a,0)\subset E(3a,0)\subset3E(a,0)$ and $A(3a)=A(a)$.
For translated slices, splitting the first digit of $y$ or $x$ gives
\begin{equation}\label{eq:shiftA}
 E(3a,u)=E(a,u)\cup E(a,u+2a),\qquad
 E(a/3,u)=\bigcup_{i\in\{0,2\}}\frac{i+E(a,3u-i)}{3}.
\end{equation}
The Assouad dimension of a finite union is the largest dimension of
its nonempty members. Multiplication of the slope by powers of $3$
therefore gives both assertions for every positive irrational $a$.
\end{proof}

One consequence of \eqref{eq:criterion} is useful for constructing
examples. Suppose $x,y\in C$, $y>0$ and $a=x/y$ is irrational.
If the joint digit sequence of $(x,y)$ is recurrent under the left
shift, then $A(a)=D$. Indeed, along a sequence of return times the
tails $(X_n,Y_n)$ tend to $(x,y)$, so the corresponding differences
$aq_n-p_n=X_n-aY_n$ tend to zero, with $q_n>0$ for all large $n$.

\subsection*{Returns to an interval}
We return to the four maps $f_d$ and the hypotheses of
Proposition~\ref{prop:return}. Take $V=\intt J_0$, let $K$ be as in
Lemma~\ref{avoid} and write $M_j=\max_K N_j$, with $M_0=1$.
A state reaches $V$ if and only if its fibre has positive upper box
dimension. Indeed, reaching $V$ gives a copy of a fibre over $J_0$.
If $V$ cannot be reached, the state belongs to $K$ and we apply
Lemma~\ref{avoid}.

We claim that each $z\in J_0$ has two incomparable words leading
to $V$, i.e., neither is a prefix of the other. In the tree of
admissible words from $z$ mark a vertex $w$ if $\BB F_{T_wz}>0$.
The root is marked. Each marked vertex has a marked child by
finite stability of the upper box dimension. Suppose all marked
vertices lie on a single path. At each step there is at most one
other child, and its state belongs to $K$. Counting the prefixes
according to the first step at which they leave this path gives
\[
 N_n(z)\le1+\sum_{j=0}^{n-1}M_j=\exp(o(n)),
\]
contrary to $z\in J_0$. Thus there are two incomparable marked
vertices. Each can be continued to $V$, proving our claim.

For the two words $w,w'$ just obtained, $f_w(V)\cap f_{w'}(V)$
is an open neighbourhood of $z$. By compactness of $J_0$ we may
therefore take a common bound $L_0$ for the lengths of the two
words at every $z\in J_0$.
Choosing each of the two words with probability $1/2$ at successive
returns gives
\begin{equation}\label{binary}
 N_n(z)\ge c\rho^n,\qquad \HH F_z\ge\log_3\rho
 \qquad (z\in J_0),\qquad \rho=2^{1/L_0}.
\end{equation}
Indeed a prefix of length $n$ fixes at least $\lfloor n/L_0\rfloor$
choices, by incomparability. Thus its mass is at most
$2^{-\lfloor n/L_0\rfloor}\le2\rho^{-n}$. This proves both bounds
since the cylinders are balls.

To count returns of a given length, we enlarge $J_0$ by including
all states which can reach it in at most a fixed number of steps.
Lemma~\ref{core} shows that a fixed proportion of the words from
this larger set return to it at every level.

\begin{lemma}\label{core}
There is a finite union $J$ of closed intervals containing $J_0$
such that for $z\in J$ and $n\ge1$,
\begin{align}
 R_n(z):=\#\{w:|w|=n,\ z\in f_w(J)\}&\ge c_0 N_n(z)\ge c_1\rho^n,
 \label{ret}\\
 \#\{w:|w|=n,\ \operatorname{dist}(z,I_w)\le3^{-n}\}
 &\le C N_n(z).\label{near}
\end{align}
\end{lemma}
\begin{proof}
Choose $1<\sigma<\rho$ and then $k$ with $M_k<\sigma^k$. For
$L\ge L_0$ let
\[
 K_L=I\setminus\bigcup_{|w|\le L} f_w(V).
\]
The compact sets $K_L$ decrease to $K$. Also $N_k$ is a finite
sum of indicator functions of closed intervals, so
$\{N_k\ge\sigma^k\}$ is closed. As this set misses $K$, it misses
$K_L$ for some $L$. Fix such an $L$ and take
\[
 J=\bigcup_{|w|\le L}f_w(J_0).
\]
Thus $N_k(y)<\sigma^k$ whenever $y\notin J$. On the other hand,
each $y\in J$ reaches $J_0$ in at most $L$ steps. By \eqref{binary},
$N_n(y)\ge c\rho^n$ on $J$, with a possibly smaller $c>0$.
Moreover, the intermediate states on the way to $J_0$ are in $J$.
The same is true during each of the returns in \eqref{binary},
since $L_0\le L$. Hence a word ending in $J$ can be continued
indefinitely inside $J$, and $R_j(z)\le R_n(z)$ for $j\le n$.

Fix $z\in J$ and let $R_0(z)=N_0(z)=1$. For each admissible word
of length $i\le n$, let $j$ be the last multiple of $k$ up to time
$i$ at which the state lies in $J$. There are at most $R_j(z)$ possible
prefixes up to time $j$. After time $j$, allow all the choices for
the first block of length $k$ and for the incomplete final block.
Each intervening block starts outside $J$ and has at most $\sigma^k$
choices. It follows that
\[
 N_i(z)\le4^{2k}\sum_{\substack{0\le j\le i\\ k\mid j}}
 R_j(z)\sigma^{i-j},\qquad
 R_j(z)\le c^{-1}\rho^{j-n}N_n(z).
\]
The second inequality holds since each of the $R_j(z)$ prefixes
has at least $c\rho^{n-j}$ continuations to level $n$. Consequently
\[
 N_i(z)\le \frac{4^{2k}}c\rho^{i-n}N_n(z)
       \sum_{l=0}^i(\sigma/\rho)^l
 \le C\rho^{i-n}N_n(z).
\]
For $i=n$, choose $A$ so large that
$(4^{2k}/c)\sum_{l>A}(\sigma/\rho)^l<1/2$. The terms with $j<n-A$
then contribute at most $N_n(z)/2$. The remaining terms contribute
at most $4^{2k}R_n(z)\sum_{l=0}^A\sigma^l$, proving \eqref{ret}.

To prove \eqref{near}, consider a word counted there with $z\notin I_w$.
Let $v$ be its shortest prefix such that $z\notin I_v$, write
$j=|v|$ and $w=vu$. There are at most $4N_{j-1}(z)$ choices for $v$.
Now $T_vz\notin I$ and $\operatorname{dist}(T_vz,I_u)\le3^{j-n}$.
If $T_vz<0$, the left endpoint of $I_u$ is at most $3^{j-n}$.
If $j<n$, a nonzero digit before the last place of $u$ would give
a contribution of at least $(1-t)3^{j+1-n}>3^{j-n}$. Hence only
the last digit, if any, can be nonzero. If $T_vz>1$, the same argument by
reflection forces all digits except possibly the last to be $2$.
Thus there are at most four choices for $u$, including the case
$j=n$. The required bound follows from
\[
 N_n(z)+16\sum_{j=1}^n N_{j-1}(z)
 \le N_n(z)\left(1+16C\sum_{l=1}^n\rho^{-l}\right).
\]
\end{proof}

\subsection*{An estimate along a single path}
\begin{proof}[Proof of Proposition~\ref{prop:return}]
Write $\nu_a=f\,dx$. We first show that $f>0$ almost everywhere
on $I$. Let $U=\{f>0\}$. By self-similarity,
$f(f_w(y))\ge (3/4)^{|w|}f(y)$ for almost every $y\in I$. Thus
$|U\cap I_w|\ge |U||I_w|$. For each $z\in I$ and $n\ge1$ some
$I_w$ of length $3^{-n}$ contains $z$. Hence
$|U\cap[z-3^{-n},z+3^{-n}]|\ge |U|3^{-n}$. Since $|U|>0$, no
point of $I\setminus U$ is a density point of this set.

In particular Lebesgue measure restricted to $I$ is absolutely
continuous with respect to $\nu_a$.

Fix $0<\eps<D$. Partition $I$ into the $3^m$ ternary cells of
length $3^{-m}$, assigning a boundary point to just one cell.
In sums and minima over the cells we consider only those
meeting $J$. Write
\[
 r_A=\min_{z\in A\cap J} R_m(z),\qquad
 \mathcal L_A=\{w:|w|=m,\ I_w\cap A\ne\varnothing\}.
\]
By \eqref{ret} and \eqref{near}, $\#\mathcal L_A\le C_0 r_A$,
where $C_0\ge1$ is independent of $m$. Indeed the minimum is
attained even for a half-open cell, since $R_m$ takes finitely many
integer values. Choose $z_A\in A\cap J$ with $R_m(z_A)=r_A$. Every interval $I_w$
meeting $A$ lies at distance at most $3^{-m}$ from $z_A$, so
$\#\mathcal L_A\le C N_m(z_A)\le(C/c_0)r_A$.
Call $A$ bad if $r_A<3^{m(D-\eps)}$, and good otherwise. Let
$\mathcal B_m$ be the union of the bad cells and put $\delta_m=|\mathcal B_m|$.
The measure identity at level $m$ gives
$\nu_a(A)\le4^{-m}\#\mathcal L_A$. Summing over bad cells, we get
\[
 \nu_a(\mathcal B_m)\le 3^m4^{-m}C_0\,3^{m(D-\eps)}
              = C_0\,3^{-m\eps}.
\]
The absolute continuity just proved gives $\delta_m\to0$.

Starting at a fixed $z\in J$, choose uniformly among the $m$-step
returns to $J$ and repeat at the new state. The smallness of
$\delta_m$ alone tells us nothing about the frequency of visits
to bad cells along this path.

From $y\in A\cap J$ each choice has probability
$1/R_m(y)\le1/r_A$. Giving every word in $\mathcal L_A$ weight
$1/r_A$ therefore covers all choices from $A$ at a total cost
of at most $C_0$. We can multiply this weight on the bad cells by
$L_m=\min\{(\delta_m+1/m)^{-1},\min_A r_A\}$, since
$L_m\delta_m\le1$. By \eqref{ret}, $L_m\to\infty$.
Put $b_A=L_m$ on bad cells and $b_A=1$ elsewhere. For $|w|=m$ set
\[
 q_w=\frac{3^{-m}}{2C_0}
 \max_{A:\,w\in\mathcal L_A}\frac{b_A}{r_A},
 \qquad \max\varnothing=0 .
\]
We have $q_w\le3^{-m}$ and
\[
 \sum_w q_w\le\frac{3^{-m}}{2C_0}
   \sum_A\frac{b_A}{r_A}\#\mathcal L_A
 \le\frac{1+L_m\delta_m}{2}\le1 .
\]
Since the upper bounds $3^{-m}$ sum to $(4/3)^m>1$, we may
increase the $q_w$ to probabilities $p_w\in[q_w,3^{-m}]$ by
distributing the deficit in proportion to $3^{-m}-q_w$. These
probabilities are independent of the starting state.

Now fix $z\in J$. Let $\PP_z$ be the probability on $F_z$
obtained by the uniform choices at successive returns described
above. At a state $y\in J\cap A$ every chosen
word $w$ belongs to $\mathcal L_A$, and hence
\[
 \frac{b_A}{R_m(y)}\le\frac{b_A}{r_A}\le 2C_0\,3^m p_w .
\]
For a given sequence of choices $w_1,\ldots,w_l$, write $y_0=z$,
$y_i=T_{w_i}y_{i-1}$, and let $A_i$ contain $y_i$. Let $B_l$ be
the number of bad cells among $A_0,\ldots,A_{l-1}$, counted with
repetition. We have
\[
 L_m^{B_l}\PP_z([w_1\cdots w_l])
 =\prod_{i=1}^l\frac{b_{A_{i-1}}}{R_m(y_{i-1})}
 \le(2C_0\,3^m)^l\prod_{i=1}^lp_{w_i}.
\]
Each such concatenation satisfies $z\in I_{w_1\cdots w_l}$. Summing
over the choices and using \eqref{blockmass} with $q=m$ and
$\eta=1$ gives
\begin{equation}\label{moment}
 \EE_z L_m^{B_l}
 \le (2C_0\,3^m)^l\!\!
 \sum_{\substack{|w_i|=m\\z\in I_{w_1\cdots w_l}}}p_{w_1}\cdots p_{w_l}
 \le C_m(2eC_0)^l .
\end{equation}
Here $C_m$ may depend on $m$ but is independent of $l$ and $z$.
The factor $3^{ml}$ from normalization has cancelled against
$3^{-ml}$ in \eqref{blockmass}, leaving the base $2eC_0$
independent of $m$ in \eqref{moment}.
Fix $m$ so large that $L_m^\eps>2eC_0$. By Markov's inequality,
\[
 \PP_z\{B_l\ge\eps l\}\le C_m\big(2eC_0/L_m^\eps\big)^l.
\]
It follows from the Borel--Cantelli lemma that $B_l<\eps l$
eventually, almost surely. At a step starting in a
good cell, each choice has conditional probability at most
$3^{-m(D-\eps)}$. Thus for $\PP_z$-almost every path $\omega$
and all sufficiently large $l$,
\[
 \PP_z([\omega|_{ml}])
 \le 3^{-m(D-\eps)(l-B_l)}
 \le 3^{-ml(1-\eps)(D-\eps)}.
\]
Put $h=(1-\eps)(D-\eps)$. Restrict to a set of positive
probability on which this bound holds for every $l\ge l_0$ with
the same $l_0$. For $ml\le n<m(l+1)$ the length-$n$ cylinder is
contained in the length-$ml$ cylinder, so its mass is at most
$3^{mh}3^{-nh}$. After normalization the mass distribution
principle gives $\HH F_z\ge h$. Letting $\eps\downarrow0$ and
using \eqref{intro:upper} gives $\HH F_z=D$ for every $z\in J$.

Finally, take any $z\in I$. If $\AAss F_z>0$, Lemma~\ref{avoid} gives a dense set of remaining
states. Thus $z$ reaches $\intt J_0$ and $F_z$ contains a scaled copy
of a fibre over $J$. Hence $\HH F_z=D=\AAss F_z$. If $\AAss F_z=0$,
all the other dimensions vanish as well. In both cases the
conclusion follows from
\[
 \HH F_z\le\DP F_z\le\BB F_z\le\AAss F_z,
 \qquad \HH F_z\le\underline{\dim}_{\rm B}F_z\le\BB F_z.
 \qedhere
\]
\end{proof}

\subsection*{Typical slices in an integer base}
For the set $K$ of the introduction write $\delta=\log_b N-1$.

\begin{corollary}\label{critical}
Let $a$ be irrational. For every $u\in U_a$,
$\AAss E_K(a,u)\le\max\{0,\delta\}$. If $U_a$ is an interval of
positive length, then $\AAss E_K(a,u)\in\{0,\delta\}$.
If $a$ is algebraic irrational and $N>b$, then $|U_a|>0$ and
$\HH E_K(a,u)=\AAss E_K(a,u)=\delta$ for Lebesgue almost every $u\in U_a$.
\end{corollary}

\begin{proof}
The similarities on the projected coordinate are
$g_{ij}(z)=(z+i-aj)/b$. The determinant argument preceding
\eqref{blockmass} applies with $3$ replaced by $b$, since a
difference of level-$n$ translations is $b^{-n}(P-aQ)$ with
$|P|,|Q|<b^n$ and $(P,Q)\ne(0,0)$. Thus we have exponential
separation. Write $\mathcal F(u)$ for the space of codings of $u$,
with distance $b^{-k}$ for a longest common prefix of length $k$.

Here basic squares may touch. Nevertheless the Hausdorff and
Assouad dimensions of $\mathcal F(u)$ agree with the corresponding
dimensions of $E_K(a,u)$. Indeed, the map to the planar slice is
Lipschitz in the maximum norm, and the inverse image of a ball of
radius $b^{-k}$ is covered by at most $16$ cylinders of length $k$,
one for each grid square it meets. For Hausdorff dimension lift
any ball cover in this way, rounding radii up to powers of $b^{-1}$.
For Assouad dimension lift the large ball and project the small
cylinders covering its inverse image. In the other direction project
the large cylinder and lift each small covering ball. Finally the
first coordinate is bi-Lipschitz on the line.

If $N=1$ the upper estimate is immediate. Otherwise \eqref{eq:sh}
with equal weights bounds the number of length-$n$ continuations
from any state by $C_\eps b^{n(\max\{0,\delta\}+\eps)}$.
Indeed, their projected cylinders lie in an interval of length
$2(1+|a|)b^{-n}$ and have symbolic mass $N^{-n}$ each.
This proves the Assouad bound. If $U_a$ is an interval, rescale it
to $[0,1]$ and apply Lemma~\ref{avoid}.

Now suppose in addition that $a$ is algebraic and $N>b$. The digits cannot be
collinear, since any line contains at most $b$ grid points.
By Theorem~\ref{main:fourier} with slope $-a$ and equal weights,
the projected probability has an $L^2$ density $f$, so $|U_a|>0$.
Choose a nonnegative Borel version of $f$, zero off $U_a$. With $\tau=b/N$,
\[
 f(u)=\tau\sum_{(i,j)\in\Omega}f(g_{ij}^{-1}u)
 \quad\text{almost everywhere}.
\]
In fact $f>0$ almost everywhere on $U_a$. For $V=\{f>0\}$ each
$g_w(V)$ lies in $V$ up to a null set by this identity. Every
$u\in U_a$ belongs to some $g_w(U_a)$ of level $n$, hence the ball
of radius $(1+|a|)b^{-n}$ about $u$ contains a subset of $V$ of
length $b^{-n}|V|$. The density theorem gives the assertion.

For each word $w$, including the empty word, put
$m_w(u)=\tau^{|w|}f(g_w^{-1}u)$. Since similarities preserve null
sets, almost everywhere we have $m_w=\sum_{d\in\Omega}m_{wd}$
simultaneously for all $w$. Fix $0<\eps<\delta\log b$ and put
\[
 G_n(u)=\sum_{|w|=n,\ f(g_w^{-1}u)>e^{\eps n}}m_w(u).
\]
Changing variables and using $N^n\tau^nb^{-n}=1$ gives
\[
 \int G_n(u)\,du=\int_{\{f>e^{\eps n}\}} f
 \le e^{-\eps n}\|f\|_2^2.
\]
Thus for almost every $u\in U_a$ we can choose $m$ so that
$\sum_{n\ge m}G_n(u)<f(u)/2$.

Cover $\mathcal F(u)$ by cylinders of lengths at least $m$.
By compactness retain a finite subcover and discard repetitions.
Its total weight is at least $f(u)$. Indeed, on refining to the
longest length, every word of positive weight is counted, since
$g_w^{-1}u\in U_a$ gives an extension coding $u$. In the original finite
subcover the words counted by the $G_n$ contribute less than $f(u)/2$. Each remaining word has
weight at most $b^{-|w|(\delta-\eps/\log b)}$. Hence the sum of
these powers over the cover is at least $f(u)/2$. Any set of
positive diameter in the prefix metric lies in a cylinder of that
diameter, and singletons can be covered at arbitrarily small cost.
This gives the lower bound $\delta-\eps/\log b$. Let $\eps$
decrease to zero along a sequence and use the preceding comparison
and upper bound.

\end{proof}

\section{Branching and exceptional slopes}\label{sec:translate}

First we compare the slices at different slopes. Interchanging $x$
and $y$ replaces $a$ by $1/a$ and changes each slice by a similarity.
For $a>1$, at most one set on the right of the first identity in
\eqref{eq:shiftA} is nonempty, since $2a>1+a$. Every nonempty
$E(a,u)$ occurs as $E(3a,u)$.

Now let $1<a<3$. If both terms in the second identity in
\eqref{eq:shiftA} are nonempty, then $3u\ge2-a>3-2a$.
Thus every solution of $x=ay+u$ in $C^2$ has $y<2/3$, so $y\in C/3$.
Consequently $E(a/3,u)=E(a,u)$. If just one term is nonempty,
it is already a similar copy of a slice at slope $a$. Conversely,
a nonempty $E(a,v)$ occurs alone in this union if we take $3u=v$
when $v<2-a$, and $3u=v+2$ otherwise, since then $v>-1$.
This proves that for $1<a<3$ the families of nonempty slices at
$a$ and at $3^ja,3^j/a$ agree up to similarities. Indeed one can
start with $a$ and $3/a$, multiply either by positive powers of $3$
and take reciprocals. The remaining slopes $3^j$ lie outside
$\mathcal U$, since $E(1,1/3)=\{1/3,2/3,1\}$ by the first digits,
and the same slice occurs at slope $3$.

\subsection*{The two choices at a branching state}
Return to $1<a<3$ and the notation of Section~\ref{sec:return}.
To understand what happens if a path avoids the interior of $B_t$,
let $P_t=I\setminus\intt B_t$. By \eqref{branch}, $P_t$ consists of
the intervals
\[
 [0,(1-t)/3],\qquad [1/3,(1+t)/3]
\]
and their reflections about $1/2$. We call the first interval and
its reflection \emph{outer}, the second and its reflection
\emph{inner}. On the two displayed intervals prescribe the digits
$0$ and $1-t$, respectively. At the reflected state $1-z$ prescribe
$2-d$ if the digit at $z$ is $d$. The prescribed digit is the only
choice outside $B_t$. At the six endpoints of $B_t$ the other
choice leads directly to $0$ or $1$. A path is \emph{eventually
prescribed} if, from some point on, its states lie in $P_t$ and
it always takes the prescribed digit.

\begin{lemma}\label{witness}
For $1<a<3$ we have $a\in\mathcal U$ if and only if
\begin{equation}\label{eq:tworeturns}
 \text{for every }z\in B_t\text{ there are incomparable }w,w'
 \text{ with }T_wz,T_{w'}z\in\intt B_t .
\end{equation}
If this holds, the Hausdorff dimensions of all nonsingleton slices
are bounded below by a positive constant depending only on $a$.
Otherwise some nonsingleton slice is countable and has Assouad
dimension zero. In the latter case two distinct eventually prescribed
paths have the same image under $\pi_t$.
\end{lemma}
\begin{proof}
For each pair in \eqref{eq:tworeturns} the set
$f_w(\intt B_t)\cap f_{w'}(\intt B_t)$ is open. Compactness of
$B_t$ gives a common bound $L$ for the lengths needed. As in
\eqref{binary}, choosing the two words with equal probabilities
at each return gives $\HH F_z\ge s/L$ for all $z\in B_t$.
Two distinct codings first disagree at a state in $B_t$.
Restoring the common prefix gives a similar copy of its fibre
in the original slice. This proves the lower bound.

Suppose \eqref{eq:tworeturns} fails at $z\in B_t$. Keep both
children at the root. At each later vertex keep both children
in $\intt B_t$ and just the prescribed child elsewhere.
All splitting vertices in this tree lie on one chain, since two
incomparable ones would give the excluded pair of words.
Thus a path either follows this chain or leaves it at a finite
split and has only one continuation. At an endpoint of $B_t$ the
discarded child leads to $0$ or $1$ and also has just one
continuation. Restoring all these paths therefore gives at most
countably many codings. In each of the two subtrees of the root
we can follow the only path up to the first split, if any, then
choose a child with no split below it. This gives the two
eventually prescribed paths.

Countability alone would not imply Assouad dimension zero.
From any retained vertex there are at most $j+1$ retained descendants
at distance $j$, since each level adds at most one. Restoring the
discarded paths gives at most
\[
 n+1+\sum_{j=0}^{n-1}(j+1)=(n+1)(n+2)/2
\]
descendants at distance $n$. The same bound holds on a discarded
path. In the symbolic metric this bounds the number of balls of
radius $3^{-l-n}$ needed in any ball of radius $3^{-l}$, uniformly
in $l$. This proves $\AAss F_z=0$.
\end{proof}

For a fixed $L$, condition \eqref{eq:tworeturns} with both lengths
at most $L$ is open in $t$. Indeed, if it fails along a convergent
sequence, take a convergent subsequence of the offending states.
The limiting state is still in $B_t$ and every pair still fails,
since success is a strict condition. This proves openness of
$\mathcal U$ by the preceding reduction. In fact, for fixed $L$,
the slopes in $(1,3)$ satisfying \eqref{eq:tworeturns} with this
bound form a finite union of open intervals with rational endpoints.
Indeed, $T_wz$ is affine in $z,t$ with rational coefficients.
Failure is expressed by finitely many systems of linear inequalities
in these two variables. In each system we can eliminate $z$ by
comparing its lower and upper bounds. The assertion follows on
taking complements and using $a=(1+t)/(1-t)$.

Let $a$ be irrational. If $a\in\mathcal U$, the lower bound in
Lemma~\ref{witness} and Theorem~\ref{main:assouad}(i) give Assouad
dimension $D$ on every nonsingleton slice. The converse follows
from the same lemma. This proves Theorem~\ref{main:assouad}(iii).

If $a\in\mathcal U\cap(1,3)$ is algebraic and irrational, the uniform
weights give $\sum p_{ij}^2=1/4<1/3$. Theorem~\ref{main:fourier}
therefore gives absolute continuity of $\nu_a$. In
Proposition~\ref{prop:return} take $J_0$ to be the middle interval
in \eqref{branch}. At every point of $J_0$ the lower bound of
Lemma~\ref{witness} applies, including both endpoints. Consequently
every nonsingleton slice has all four dimensions equal to $D$.
The converse follows since a set of positive Hausdorff dimension
is uncountable. By the symmetries this proves the equivalence in
Theorem~\ref{main:slices} for every positive algebraic irrational.

In fact the equivalence just proved holds for all positive
irrational slopes outside a set of \emph{transcendental} numbers of
Hausdorff dimension zero. To see this, first take $1<a<3$.
In the forward implication the only use of algebraicity was the
absolute continuity of $\nu_a$. By \cite[Corollary~9.3]{Sh} the set
on which absolute continuity fails has dimension zero, and by
Theorem~\ref{main:fourier} it contains no algebraic irrationals.
The reduction to $(1,3)$ uses the countable family of similarities
of slices described at the beginning of this section. The corresponding
changes of slope $a\mapsto3^j a,3^j/a$ are locally bi-Lipschitz and
preserve transcendence. This exceptional set concerns the equivalence
in Theorem~\ref{main:slices}. The complement of $\mathcal U$ itself
has dimension one in $(13/11,33/13)$.

\subsection*{The line \texorpdfstring{$x=\sqrt6\,y$}{x = sqrt(6) y}}
In the proof of \eqref{intro:six} we used \eqref{bands} to find
a nonzero point. One can also see this directly from the
first-level squares. Let $\alpha=\sqrt{3/2}$. If $x=\sqrt6\,y$
with $x,y\in C$, then $y\le1/\sqrt6<2/3$, so $y=Y/3$ for some
$Y\in C$. Conversely, $Y/3\in C$ for every $Y\in C$. The equation
becomes $Y=\alpha x$, whence
\[
 E(\sqrt6,0)=E(1/\alpha,0)=\alpha^{-1}E(\alpha,0).
\]
After interchanging the coordinates we can therefore work with
the line $x=\alpha y$.

\begin{figure}[htb]
\centering
\begin{tikzpicture}[x=4.14cm,y=4.14cm]
\foreach \offset/\slope/\base/\panel in {0/0.40824829/0/1,1.18/0.81649658/0/2,2.36/0.81649658/-0.36700684/3}{
 \begin{scope}[shift={(\offset,0)}]
 \draw[black!35,line width=.3pt] (0,0) rectangle (1,1);
 \foreach \i in {0,2}{
  \foreach \j in {0,2}{
   \draw[navy!50,line width=.4pt] (\i/3,\j/3) rectangle ({(\i+1)/3},{(\j+1)/3});
  }}
 \foreach \i in {0,2,6,8,18,20,24,26}{
  \foreach \j in {0,2,6,8,18,20,24,26}{
   \fill[navy!82] (\i/27,\j/27) rectangle ({(\i+1)/27},{(\j+1)/27});
  }}
 \begin{scope}
  \clip (0,0) rectangle (1,1);
  \draw[red!75!black,line width=1pt] (0,\base)--(1,{\base+\slope});
 \end{scope}
 \node[font=\small] at (.5,-.095) {\ifcase\panel\or $x=\sqrt6\,y$\or $x=\alpha y$\or $X=\alpha Y+2(\alpha-1)$\fi};
 \end{scope}
}
\end{tikzpicture}
\caption{The third approximation to the Cantor dust. Removing the
initial zero of $y$ and interchanging the coordinates gives the
middle panel. Enlarging its upper right square gives the last panel.}
\label{fig:three}
\end{figure}
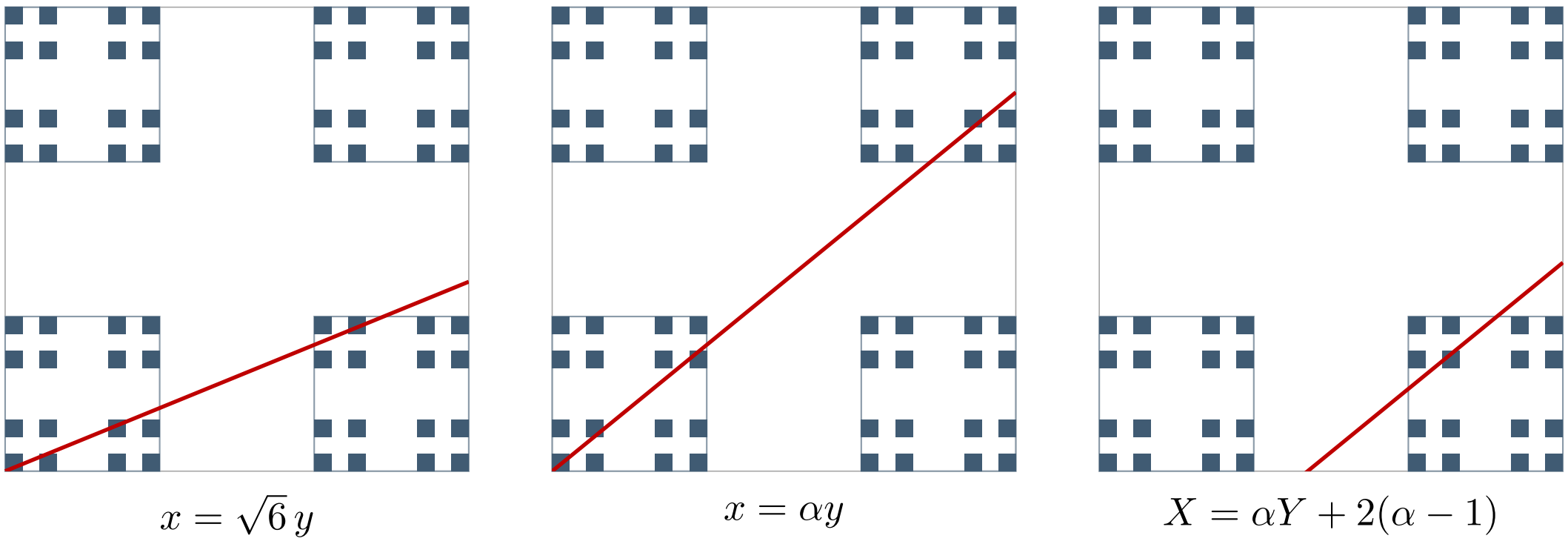

In the lower left square, deleting the initial pair $(0,0)$ gives
the same line. In the upper right square write
$x=(2+X)/3$ and $y=(2+Y)/3$. The new equation is
\[
 X=\alpha Y+2(\alpha-1).
\]
Since $1<\alpha<3/2$, the new intercept $2(\alpha-1)$ belongs
to $(0,1)$. Thus the state $(3\alpha-2)/(1+\alpha)$ is in
$(0,1)$ and has a coding by \eqref{state} and the covering
$I=\bigcup_{d\in\cD}I_d$. This gives a point of $E(\alpha,0)$
in $[2/3,1]$ and hence a positive point of $E(\sqrt6,0)$.
Figure~\ref{fig:three} shows how a line missing the origin arises
even when we start with a line through it.

\subsection*{The two coordinates of a prescribed path}
For $a\in(1,3)\setminus\mathcal U$, Lemma~\ref{witness} gives two
distinct eventually prescribed paths. Their images in $C^2$
determine the slope $a$. Our estimate for the exceptional slopes
in Proposition~\ref{prop:middle} uses a relation between the two
ternary expansions along a path. Unless the path reaches $0$ or $1$,
the expansions eventually agree up to a shift of one place in
the range $9/7<a<5/3$.

We use the folded coordinate $r=\min(z,1-z)$. Throughout
$0<t<1/4$, a prescribed path other than the fixed paths at $0,1$
eventually enters $Z=[t,1-t]$ and then stays there. Indeed, below
$t$ the state triples until entering $Z$, since $3t<1-t$.
The images of the two left branches restricted to $Z$ are
$[3t,1-t]$ and $[t,2t]$, both contained in $Z$. The other side
follows by reflection.

\begin{proposition}\label{prop:middle}
In $(9/7,5/3)$ the complement of $\mathcal U$ has measure zero.
In $(9/7,3/2)$ the slopes admitting a two-point slice have
Hausdorff dimension one.
\end{proposition}

The upper bound and the construction use the same affine map.
Suppose first that $9/7<a<5/3$, so $1/8<t<1/4$. Take an
eventually prescribed path with coordinates $(x,y)$ which never
reaches $0$ or $1$. After entering $Z$, an outer step changes
sides, since $3t>(1+t)/3$ excludes both left intervals for the
next prescribed digit if the current state is on the left.
An inner step preserves the side, since $2t<1/2$.
For a left state we have $y_j=2$ and for a right state $y_j=0$.
An outer step has $x_j=2-y_j$, an inner step $x_j=y_j$.
Thus
\begin{equation}\label{eq:lock}
 x_j=y_{j+1}\quad\text{for all sufficiently large }j,\qquad
 x-3y\in\Q .
\end{equation}
For a sufficiently late ternary tail $v$ of $y$ the corresponding
tail of $x$ equals $3v$ or $3v-2$, according to the first digit of
$v$. Substitution in \eqref{state} with $h=\min(v,1-v)$ gives
\begin{equation}\label{middle:bounds}
 r=R_t(h):=\frac{1-t}{2}-(1-2t)h,\qquad
 \delta:=\frac{1-5t}{6(1-2t)}\le h\le
 \rho:=\frac{1-3t}{2(1-2t)}=\frac{2-a}{3-a}.
\end{equation}
The inequalities follow from $t\le r\le(1+t)/3$. A folded tail of
a point of $C$ is obtained by reflecting a tail if necessary so
that it begins with $0$.

\begin{lemma}\label{lem:unique}
Suppose $1/8<t<1/4$, $h\in C$ begins with zero, and all its folded
tails, including $h$, belong to $(\delta,\rho]$. If every proper
folded tail is strictly less than $\rho$, then $R_t(h)$ has a
unique coding.
\end{lemma}
\begin{proof}
Write $v$ for a folded tail. We have $t\le R_t(v)<(1+t)/3$.
If $v$ starts with $00$, the next folded tail is $3v<\rho$,
so $R_t(v)>1/3$. Its only child is $3R_t(v)-1+t=R_t(3v)$.
If $v$ starts with $02$, then $1-3v<\rho$ gives $R_t(v)<(1-t)/3$.
Its only child is $3R_t(v)=1-R_t(1-3v)$. Reflection and induction
give a unique digit at every step.
\end{proof}

\begin{proof}[Proof of Proposition~\ref{prop:middle}]
Fix a compact subinterval of $(9/7,3/2)$ or $(3/2,5/3)$.
Below $3/2$, $\delta$ is uniformly positive, so sufficiently long
runs of either digit are excluded by \eqref{middle:bounds}.
Above $3/2$, $\rho$ is uniformly below $1/3$. Since a zero
followed by $m+1$ twos has value at least $1/3-3^{-m-2}$, this
prefix and its reflection are excluded for large $m$. Thus after
the next digit change all runs are bounded, unless the word is
eventually constant. Let $C_m$ consist of the points of $C$ with
runs of length at most $m$. For some fixed $m$, each $y$ under
consideration therefore has a tail in $C_m\cup\{0,1\}$.
This property and $x-3y\in\Q$ also hold for paths reaching $0$ or $1$.

If $a\notin\mathcal U$, take the two paths of Lemma~\ref{witness}
on the same line, with coordinates $(x_i,y_i)$, $i=1,2$.
Since the points are distinct, $y_1\ne y_2$, and
\begin{equation}\label{rationaldifference}
 c=(3-a)(y_1-y_2)=(x_2-3y_2)-(x_1-3y_1)\in\Q\setminus\{0\}.
\end{equation}
Delete equally long prefixes to write $y_i=3^{-n}(q_i+v_i)$
with $q_i$ integers and $v_i\in C_m\cup\{0,1\}$. Then
\[
 \frac1{3-a}=\frac{q_1-q_2+v_1-v_2}{3^nc}.
\]
Since $1-C_m=C_m$ and $C_m\subset(C_m+C_m)/2$, these values
belong to countably many affine images of $C_m+C_m$ and a
countable set. The averages of two elements of $C_m$ have ternary
expansions omitting $0^{m+1}$, since averaging digits produces
no carries. Counting disjoint blocks of $m+1$ digits gives
\begin{equation}\label{eq:cm}
 \BB(C_m+C_m)\le\frac{\log_3(3^{m+1}-1)}{m+1}<1 .
\end{equation}
The change of variable $a\mapsto1/(3-a)$ is bi-Lipschitz here.
Countable stability of Hausdorff dimension gives a null exceptional
set on each compact subinterval. A countable exhaustion and the
one omitted point $3/2$ give the measure assertion.

For the lower bound fix $m\ge3$. Start $h,h'$ with a zero, then
use complementary alternating words of length $m-1$, beginning
respectively with $0$ and $2$. In each expansion continue by
repeating the following rule. Write $02$ and then choose $m-1$
digits freely in $\{0,2\}$. At either end of a free block a run
can extend by at most one place into the neighbouring pair $02$.
Thus all runs have length at most $m$, including the first join.

Write $K=h+h'$. Positions $2$ to $m$ contribute
$2\sum_{j=2}^m3^{-j}=1/3-3^{-m}$, and position $m+1$ contributes
zero. Hence
\[
 \frac16<\frac13-3^{-m}\le K\le
 \frac13-3^{-m}+2\cdot3^{-m-1}<\frac13 .
\]
To obtain two codings, we want the children $R_t(h)$ and
$1-R_t(h')$ to differ by the gap $2t$ between the middle digits.
The required equation is
\[
 1-R_t(h')-R_t(h)=t+(1-2t)K=2t,
 \qquad\text{so}\qquad t=\frac{K}{1+2K}.
\]
Now $1/8<t<1/5$, $\rho>1/3$ and
$\delta=(1-3K)/6\le3^{-m}/2$. Each folded tail is at least
$2\cdot3^{-m-1}>\delta$. Lemma~\ref{lem:unique} gives unique
codings for both children, so the state
\[
 z=\frac{1+t+R_t(h)}{3}=\frac{1-t+1-R_t(h')}{3}
\]
has exactly two codings. On each free position the average $K/2$
may take all three ternary digits independently. Indeed the
pairs $(0,0),(0,2),(2,2)$ give $0,1,2$, respectively. After the
initial prefix, the set of tails consists of $3^{m-1}$ separated
copies of itself of ratio $3^{-m-1}$. To see the separation,
different blocks have translation parts differing by at least
$3^{-m-1}$, while the set of tails has diameter at most $1/9$
since every block begins with $02$. Its dimension is therefore
$\log(3^{m-1})/\log(3^{m+1})=(m-1)/(m+1)$. The map
$K\mapsto a=(1+3K)/(1+K)$ is bi-Lipschitz on $[1/6,1/3]$.
Letting $m\to\infty$ proves the second assertion.
\end{proof}

\begin{samepage}
\subsection*{Exceptional lines through the origin}
In Proposition~\ref{prop:middle} the intercept could vary. For
$u=0$ we already know one point, the origin. We can therefore
estimate the slope from a single additional path.

\begin{corollary}\label{cor:origin}
Let $I_0=(1,3/2)\setminus\Q$, $Z_H=\{a\in I_0:H(a)=0\}$ and
$Z_A=\{a\in I_0:A(a)=0\}$. Then
$\HH Z_H=\HH Z_A=\DP Z_A=s$.
Let
\[
 \mathcal N=\{a>0:a\notin\Q,\ C\cap aC
               \text{ is countably infinite}\}.
\]
For $J=(1,3/2)$ or $J=(2,2+\varepsilon)$ with $\varepsilon>0$,
\[
 \HH(\mathcal N\cap J)=\DP(\mathcal N\cap J)
   =\HH\mathcal N=\DP\mathcal N=s .
\]
These equalities still hold if the positive points are required
to form a single geometric progression of ratio $1/3$.
Moreover, $H(a)=D$ for Lebesgue almost every $a\in(2,33/13)$.
\end{corollary}
\end{samepage}
\begin{proof}
For $a\in I_0$ we have $0<t<1/5$. The state $z_0=(1+t)/2$
has children $z_0$ and $z_*=(1+5t)/2$ from the digit pairs
$(0,0)$ and $(2,2)$, respectively. Apart from the origin, every
solution therefore starts with some number of pairs $(0,0)$
followed by $(2,2)$ and then a coding of $z_*$. Thus
$H(a)=\HH F_{z_*}$, and a unique coding of $z_*$ gives a single
geometric progression.

\smallskip\noindent\emph{The upper bounds.}
Fix $\delta>0$ and restrict first to $4\delta\le t<1/5$.
We claim that one list of $M_k\le C_\delta(k+1)2^k$ words covers
all prescribed paths of length $k$ in this parameter range. The
letters are the four digit-pair labels, with values depending on $t$.
Partition $[0,1]$ into finitely many intervals of length at most $\delta$.
Record the intervals containing $t$ and the terminal state, the
left or right side at each of the $k$ steps, and the first entry
time into $Z=[t,1-t]$, capped at $k$.

These data determine the word. Before entry the side determines
the outer digit. Once in $Z$, a prescribed step stays in $Z$.
On the left, the outer and inner branches send states in $Z$ to
$[3t,1-t]$ and $[t,2t]$, respectively. Two parameters $t,t'$ in
the same cell satisfy $3t-2t'\ge t-2\delta\ge2\delta$, and the
same holds with $t,t'$ interchanged. Thus if two successor states
are within $\delta$ of one another, the branch on the recorded side
must be the same. Reflection gives the right-hand case. The two
digits then differ in value by at most $\delta$, so the preceding
states differ by at most $2\delta/3$. Reading backwards proves
the claim. We take a countable union over $\delta\downarrow0$
at the end.

Starting at $z_*$, divide the mass at each vertex equally among
its children. A prefix of length $n$ has mass $2^{-j}$ if the
first $n$ states, including the initial one, visit $B_t$ exactly
$j$ times. For $a\in Z_H$ and any $\eta>0$, infinitely many $l$
admit a prefix of length $n=lk$ with at most $\eta n$ visits.
Otherwise every sufficiently long prefix of length $n$ would
have mass at most $2^{-\eta k\lfloor n/k\rfloor}$, giving
$\HH F_{z_*}\ge\eta s$ by the mass distribution principle.

Divide such a prefix into $l$ consecutive blocks. At most $\eta n$
of them contain visits. We have at most $2^l$ choices for their
positions, at most $4^k$ possibilities for each such block, and at most $M_k$
possibilities for any other block. This gives at most
$2^l M_k^l 4^{k\eta n}$ words. For each one the terminal state is
\[
 z_n(t)=3^n(1+5t)/2-\sum_{i=1}^n3^{n-i}d_i(t).
\]
Since $|d_i'(t)|\le1$, its derivative exceeds $2\cdot3^n$.
Consequently $z_n(t)\in I$ confines $a$ to an interval of length
$O(3^{-n})$. For
\[
 d>\frac{\log(2M_k)}{k\log3}+\eta k\frac{\log4}{\log3}
\]
the sum of the $d$th powers of these lengths over all $l$ converges.
Taking arbitrarily late tails of the covers gives $\HH Z_H\le d$.

For $a\in Z_A$ the cover applies at every sufficiently large $l$.
Indeed, $\BB F_{z_*}=0$ since a copy lies in $F_{z_0}$, whence
$N_n(z_*)=\exp(o(n))$. The heaviest prefix has mass at least
$1/N_n(z_*)$ and hence has $o(n)$ visits.

The same cover applies at every sufficiently large $l$ if
$a\in\mathcal N\cap I_0$. Since $E(a,0)$ is countably infinite,
$F_{z_*}$ is nonempty, countable and compact. Hence it has an
isolated point. Otherwise
each nonempty cylinder in the fibre would contain two disjoint
nonempty subcylinders, giving uncountably many paths. Some finite
prefix therefore has only one infinite continuation. This
continuation never visits $B_t$ after that prefix, since both
choices at a visit extend to infinite paths. The total number of
visits along this path is bounded independently of $n$.

Group the slopes in $Z_A\cup(\mathcal N\cap I_0)$ according to a
common threshold $l_0$ beyond which all the covers apply. Each
group has upper box dimension at most $d$, since consecutive
scales have fixed ratio $3^{-k}$. Packing dimension is countably
stable and bounded by upper box dimension. Letting $\eta\downarrow0$
and then $k\to\infty$ gives the upper bound $s$.
By \eqref{bands} every $a\in\mathcal N$ can be brought into $I_0$
by multiplication by a power of $3$ and possibly taking the reciprocal.
These operations preserve countable infinity, since
\[
 E(a,0)\subset E(3a,0)\subset 3E(a,0),\qquad
 E(1/a,0)=a^{-1}E(a,0).
\]
The maps $a\mapsto 3^j a$ and $a\mapsto 3^j/a$ are bi-Lipschitz
on $I_0$ for each fixed $j$. Thus $\DP\mathcal N\le s$.

\smallskip\noindent\emph{The lower bounds.}
We return to the family in \eqref{eq:onefamily}.
For each $m\ge2$ start $h$ with $002$, then repeat blocks of
$m-1$ free digits in $\{0,2\}$ followed by $02$. Each run has
length at most $m$, since the digits adjoining a free block
are $2$ on the left and $0$ on the right. This set has dimension
$s(m-1)/(m+1)$ by the disjoint construction with $2^{m-1}$ choices
every $m+1$ places. Removing the rational points does not change
the dimension. For fixed $m$ the map $h\mapsto a=x_m/y_m$ is
bi-Lipschitz on $[0,1/9]$ and preserves irrationality.

The positive points of $E(a,0)$ form a single geometric progression.
In any interval of length $2R$ at most one term exceeds $3R$.
Only $O(1+\log(R/r))$ terms lie between $r$ and $3R$, and a
single ball of radius $r$ covers the rest. Thus $A(a)=0$.
As $m\to\infty$ these slopes tend uniformly to $3/2$ from below.
For $b=3/a$ we have
\[
 E(b,0)=E(1/a,0)=a^{-1}E(a,0)
\]
by \eqref{eq:shiftA}, since $2/a>1$. The resulting slopes $b$
therefore lie in $(2,2+\varepsilon)$ for all sufficiently large $m$,
and their positive points still form a single progression. Since
$Z_A\subset Z_H$ and $a\mapsto 3/a$ is bi-Lipschitz on $(1,3/2)$,
letting $m\to\infty$ gives all the lower bounds.

Finally, the argument following Lemma~\ref{witness} gives
$H(a)=D$ whenever $2<a<33/13$, $a\in\mathcal U$ is irrational
and $\nu_a$ is absolutely continuous. Indeed \eqref{bands} gives
a second point, and algebraicity was used only to prove absolute
continuity. By Shmerkin and Solomyak \cite[Theorem B(i)]{SS},
$\nu_a$ is absolutely continuous for almost every such slope.
The four maps of the dust satisfy strong separation and the
uniform weights have entropy $\log4>\log3$. Up to translation
and scaling, $\nu_a$ is the orthogonal projection in direction
$(1,-a)$, and $a\mapsto-\arctan a$ is bi-Lipschitz on this interval.
The measure assertion of Theorem~\ref{main:slices}(i), proved
below independently of this corollary, now gives the conclusion.
\end{proof}

\subsection*{Small slices with regular projections}
The preceding constructions can be combined with Shmerkin's
projection theorem without any information about individual
exceptional directions. Recall that $\sigma_a$ is the law of $X-aY$
for two independent random variables with the natural Cantor law.
\par
\begin{samepage}
\begin{corollary}\label{cor:regularsmall}
Let $\mathcal P$ be the set of irrational $a\in(13/11,3/2)$ for
which $\sigma_a$ has a density in $L^q(\R)$ for every $1<q<\infty$.
Then
\[
 \HH\{a\in\mathcal P:\#E(a,u)=2\text{ for some }u\}=1.
\]
The set of $a\in\mathcal P$ for which
\[
 E(a,0)=\{0\}\cup\{3^{-n}x:n\ge0\}
 \quad\text{for some }x>0
\]
has Hausdorff and packing dimension $s$.
\end{corollary}
\end{samepage}

\begin{proof}
For the four equal weights, $\sum p_{ij}^q=4^{1-q}<3^{1-q}$
for every $q>1$. By \cite[Corollary~9.3]{Sh}, the complement of
$\mathcal P$ in $(13/11,3/2)$ has Hausdorff dimension zero.
It would also suffice to apply that result to the integers $q\ge2$
and use bounded support. Proposition~\ref{prop:middle} now gives
the first assertion, since $(9/7,3/2)\subset(13/11,3/2)$.

For the second assertion the families constructed in the lower
bound of Corollary~\ref{cor:origin} approach $3/2$ uniformly from
below. For all large $m$ they lie in $(13/11,3/2)$ and have dimension
$s(m-1)/(m+1)$. Deleting the complement of $\mathcal P$ preserves
each of these positive Hausdorff dimensions. Letting $m\to\infty$
gives the lower bound $s$. The packing upper bound follows directly
from Corollary~\ref{cor:origin}.
\end{proof}

\subsection*{Reading several digits at a time}
Just below $9/7$ the identity in \eqref{eq:lock} can fail. We group the
digits in pairs. Near $1$ we use longer blocks for the same reason.

\begin{proposition}\label{window}
Let $k\ge2$, $q=3^k$ and
\[
 I_k=\left(1+\frac{2(q-3)}{q^2-2q+3},\,1+\frac2{q-2}\right).
\]
Then $\mathcal U$ has full measure in $I_k$. In particular
$I_2=(13/11,9/7)$.
\end{proposition}
\begin{proof}
Here $(q-3)/(q(q-1))<t<1/(q-1)$. A prescribed path other than
the fixed paths at $0,1$ eventually enters $Z=[t,1-t]$ and stays
there. Write $r$ for the folded coordinate and $M=2/(q-1)$.
An inner step gives $r\in[t,2t]\subset[t,M]$. When $k=2$ we
also reach $[t,M]$ without an inner step, since an outer step
from $r>1/4$ gives $1-3r<1/4$.

Start in $[t,M]$, on the left by reflection. The first $k-1$
steps have digit zero, since $3^{k-2}M<(1-t)/3$. Write $v$ for
the folded coordinate after the $k$th step. Since $qt>1/2$ and
$qM-2=M\le1/4$, the four possibilities are
\begin{equation}\label{eq:fourpairs}
\begin{array}{c|cccc}
 \text{label}&P&L&R&Q\\ \hline
 \text{last digit}&0&1-t&1+t&2\\
 qr&1-v&1-t+v&2+t-v&2+v\\
 \text{next side}&\text{right}&\text{left}&\text{right}&\text{left}
\end{array}
\end{equation}
In the first column $v\le1-qt<M$, in the middle columns
$v\le2t<M$, and in the last $v\le M$. Invariance of $Z$ gives
$v\ge t$. We can therefore repeat the table, reflecting it when
starting on the right. Given the initial side, the labels determine
both ternary words.

For $t>1/(q+1)$ the label $P$ is impossible, since $qt>1-t$.
For $t\le1/(q+1)$ we allow all four labels after $P,Q$, but only
$P,L$ after $L,R$, since $2qt<2-t$. Give $P,L,R,Q$ the weights
$2,1,1,2$. In this enlarged list of transitions the sum of the
weights of the successors is three times the weight of the current
letter. For the three-letter case allow all transitions with
weights one. Either list gives $O(3^n)$ words of $n$ blocks, even
when the slope varies.

For $k=2$ we need a strict improvement. Work on a compact
subinterval of $I_2$. After a label other than $Q$ the coordinate
is uniformly below $M$ by the bounds above. Under $Q$ the distance
to $M$ is multiplied by $q$. Hence after deleting an initial
string of $Q$'s we can forbid $Q^l$ for some fixed $l$. An infinite
initial string is periodic. From each letter in either enlarged
list there is a continuation of length $l+1$ ending in $Q^l$,
using $P$ first in the four-letter case. Deleting it loses weight
at least one out of at most $2\cdot3^{l+1}$. Repeating the estimate
in disjoint blocks gives $O(\tau^n)$ words of $n$ labels with
$1<\tau<3$. Summing over the initial run changes only the
constant.

Suppose $a\notin\mathcal U$. Take two paths as in
Lemma~\ref{witness} and fix their initial words before the counts
start. Fixed endpoint tails contribute one word each. When $k=2$, the two points together require $O(\tau^{2n})$
boxes of side $3^{-2n}$. Their slope $(x_1-x_2)/(y_1-y_2)$ is
Lipschitz on each set $|y_1-y_2|\ge1/j$. By countable stability
over $j$ and the initial words the packing dimension of the slopes
is at most $\log_3\tau<1$. Exhausting $I_2$ by compact
subintervals proves the assertion there.

For $k\ge3$ a path either has an all-outer tail or we can start
the table just after an inner step. An all-outer tail has at most
$2^{nk}$ prefixes of length $nk$. If at least one path uses the
table we therefore need $O(3^n2^{nk})$ boxes of side $3^{-nk}$,
giving dimension at most $1/k+s<1$. If both tails are outer,
$x_i+y_i\in\Q$ since the digits add up to $2$. In $Z$ there cannot
be $k+1$ consecutive zeros, since $3^{-k-1}<t$, and similarly for
twos. Thus each $y_i$ has a tail in $C_k\cup\{0,1\}$. Now
$(1+a)(y_1-y_2)\in\Q\setminus\{0\}$, so the argument following
\eqref{rationaldifference}, with $1+a$ in place of $3-a$, gives
the upper bound $\HH(C_k+C_k)<1$ by \eqref{eq:cm}.
\end{proof}

\subsection*{Completion of the measure estimate}
For $5/3<a\le\sqrt3$ we have $1/4<t\le2-\sqrt3$. A left outer
step cannot reach the right outer interval, since $1-t<(2+t)/3$.
Successive left outer steps triple the distance to $0$.
Thus an infinite prescribed path, unless fixed at $0$ or $1$, must
eventually take an inner step. A left inner step gives a state in
$[t,2t]$, which misses the left outer and both right intervals,
since $t>(1-t)/3$ and $2t<(2-t)/3$. By reflection the same holds
on the right. The path therefore ends in a constant digit.
Two distinct eventually prescribed paths on the same line would
make the slope rational. By Lemma~\ref{witness} all irrational slopes
in $(5/3,\sqrt3]$ belong to $\mathcal U$.

Together with Propositions~\ref{prop:middle} and~\ref{window}
this gives full measure in $(13/11,\sqrt3)$. The symmetry
$a\mapsto3/a$ gives full measure up to $33/13$. The two-point
slices in Proposition~\ref{prop:middle} show that the complement
has Hausdorff dimension one. In particular $\mathcal U$ has
infinitely many components in $(9/7,3/2)$, since otherwise its
relative complement there would be a finite union of intervals and
points. This proves Theorem~\ref{main:slices}(i).

\section{Three maximal intervals of slopes}\label{sec:windows}
All six endpoints in \eqref{intro:windows} arise from the same
lexicographic bound on normalized binary suffixes.

For a binary word $w$ let $\bar w$ be its complement. We normalize
a nonempty word by complementing it if its first digit is $1$.
Let $\mu(0)=01$, $\mu(1)=10$ and $W_n=\mu^n(0)$. Since
$W_{n+1}=W_n\bar W_n$, the limit is the Thue-Morse word
$W=\eta_0\eta_1\cdots$ of \eqref{intro:tm}. The same symbolic threshold
for the doubling map with a symmetric hole is discussed in \cite[Introduction]{GlSi}.

\begin{lemma}\label{lem:tmword}
If all normalized suffixes of an infinite binary word are bounded
above in lexicographic order by a fixed word strictly smaller than
$W$, the word is eventually periodic.
\end{lemma}
\begin{proof}
Choose the largest $n$ for which $W_n$ or $\bar W_n$ occurs.
Such an $n$ exists by the strict bound. If $n=0$ the word is
constant. Otherwise write $A=W_{n-1}$ and $B=\bar A$. After
complementing if necessary, select an occurrence of $W_n=AB$ and
write the word from there as $ABCD\cdots$ in blocks of length $|A|$.
Since $W$ begins with $ABBA$, comparison at the first $A$ gives
$C\le B$. At the following $B$ we must first complement the suffix,
so that $A\bar C\cdots\le ABBA\cdots$ and hence $C\ge A$. At $C$ we
get $C\le A$ if it starts with $0$, and $C\ge B$ otherwise.
If $C=B$, comparison at $C$ gives $D\ge A$, while comparison at
the first $A$ gives $D\le A$. This would give $ABBA=W_{n+1}$.
Hence $C=A$. We can repeat the argument at the occurrence of
$BA=\bar W_n$ one block later. The tail is $ABAB\cdots$.
\end{proof}

For $q=3,9,81$ write $V_q(w)=\sum_{j\ge0}(q-1)w_jq^{-j-1}$.
Thus $V_q(W)=\theta_q$. We shall use the words
\begin{equation}\label{eq:seeds}
 W,\qquad W^{(n)}=\mu^n(011W)\quad(n\ge1).
\end{equation}
Each of these words is strictly larger than all its normalized
proper suffixes. Indeed, in a word of the form $\mu(w)$ a suffix
beginning at the second letter of a pair starts, after normalization,
with $001$ or $010$. At the start of a pair, normalization commutes
with $\mu$, which preserves order. For $W=\mu(W)$ we can thus
divide an even shift by two until it is odd, when the comparison
with $011$ is strict. For $011W$ the first two shifts give $001$
and $010$ after normalization, and the others are at most
$W<011W$. The property passes to each substituted word.
Since $\mu$ preserves order and fixes $W$, we have $W^{(n)}>W$.
The common prefix $W_n$ gives $W^{(n)}\to W$.

None of the words in \eqref{eq:seeds} is eventually periodic.
Indeed, for any proposed period $p\ge1$ and $2^k>p$, the binary
digits of $2^k-p$ are the complements of those of $p-1$ in $k$
places. Thus $\eta_{2^k-p}$ alternates with $k$, whereas
$\eta_{2^k}=1$. Each $W^{(n)}$ has a tail $W$. Consequently all
their values $V_q$ are irrational.

We shall use a simple observation twice. If $t$ itself has a unique
coding, the state $1/3$ has exactly two codings, since its two
children are $1$ and $t$. If $2t$ has a unique coding, the same
holds at $(1+t)/3$, whose children are $2t$ and $0$.
Since $u=(1+a)z-a$, the corresponding intercepts are
$(1-2a)/3$ and $-a/3$, respectively.

\begin{proposition}\label{prop:central}
Every irrational slope in $(b_*,3/b_*)$ belongs to $\mathcal U$.
At $b_*$ and $3/b_*$ the two intercepts in
Theorem~\ref{main:slices}(ii) give two-point slices. There are also
irrational slopes admitting two-point slices arbitrarily close to
either endpoint from outside this interval.
\end{proposition}
\begin{proof}
By the symmetry $a\mapsto3/a$ it suffices to treat $b_*<a\le\sqrt3$.
By \eqref{eq:fourbits} with $q=3$ we have $3/2<b_*<5/3$.
The case $5/3<a\le\sqrt3$ follows from Section~\ref{sec:translate}.
Suppose $b_*<a<5/3$. For any eventually prescribed path which does
not reach $0$ or $1$, the upper bound in \eqref{middle:bounds} gives
\[
 h\le\rho=\frac{2-a}{3-a}<\frac{2-b_*}{3-b_*}=\theta
\]
for all sufficiently late folded tails of $y$. Read the digits $0,2$
as $0,1$. The set of binary words with $V_3$-value at most $\rho$
is compact and lies strictly below $W$ in lexicographic order.
Lemma~\ref{lem:tmword} gives eventual periodicity. Thus $y$ is
rational, and so is $x$ since $x-3y\in\Q$. Paths which reach
$0$ or $1$ also have rational coordinates. By Lemma~\ref{witness}
a slope outside $\mathcal U$ would be the slope of a line through
two distinct rational points.

For the left endpoint take $w=W$ and choose $a$ by $\rho=V_3(w)$.
This gives $a=b_*$. The initial folded tail is $\rho$ and all
subsequent ones are strictly smaller by \eqref{eq:seeds} and the
argument following it. Since $t>1/5$ gives $\delta<0$,
Lemma~\ref{lem:unique} shows that $R_t(\rho)=t$ has a unique
coding. Thus $E(a,(1-2a)/3)$ consists of exactly two points.
The same reasoning with $w=W^{(n)}$ for large $n$ gives irrational
slopes tending to $b_*$ from below.

For the right endpoint, every solution of $x=ay+(1-2a)/3$ in $C^2$
has $y\ge(2a-1)/(3a)>1/3$. Write $y=(2+X)/3$ with $X\in C$.
The original equation is then equivalent to
$X=(3/a)x-1/a$, giving a bijection of the two sets of solutions.
This gives the required intercept at $3/b_*$ and proves the last
assertion on the right as well.
\end{proof}

\begin{proposition}\label{prop:explicit}
Every irrational in $(b_1,b_2)\cup(b_3,b_4)$ belongs to $\mathcal U$.
Each of the four endpoints admits a two-point slice, as do
irrational slopes arbitrarily close to it from outside the intervals.
\end{proposition}
\begin{proof}
We use \eqref{eq:fourpairs} with $k=2$.
In the four ranges below $t>1/11$.
After the first inner digit we may therefore use \eqref{eq:fourpairs}
on $[t,2t]$, since $1-9t<2t$ and $18t-2<2t$. A path with no inner
digit is eventually periodic. Indeed only $P,Q$ can occur and $P$
cannot be followed by $Q$, since $1-9t<(2+t)/9$.

Write $P,L,R,Q$ also for the maps taking $v$ back to $r$ in
\eqref{eq:fourpairs}, with $LR=L\circ R$, for instance. In this proof $q$ will
denote the base for a whole block, either $9$ or $81$.
Apart from eventually periodic paths, the labels can be grouped
after a finite prefix into the two blocks $A,B$ in the table.
We can omit the rational division points. All decimals in the
first column are exact.
\[
\setlength{\arraycolsep}{4pt}\begin{array}{c|cc|c|cc|c}
 t & A&B&q& c&d&\alpha(t) \\ \hline
 (.098,.1)&P&L&9&1&1-t&(1-9t)/(2-10t)\\
 (.1,.111)&R&L&9&2+t&1-t&(17t-1)/(6+18t)\\
 (.122,.1225)&LR&LQ&81&11-8t&11-9t&(11-89t)/(22-98t)\\
 (.1225,.1228)&QR&QL&81&20+t&19-t&(161t-19)/(42+162t)
\end{array}
\]
Indeed, $Q$ is impossible in the first two rows since $18t<2+t$.
In the first row $18t<2-t$ excludes $R$, and in all other rows
$P$ is impossible. In the third row $Q$ forces $L$ since
$18t-2<(2-t)/9$, and $L$ cannot repeat since $10t-1>(1+t)/9$.
After $LR$ the new coordinate is at most $11-89t<(2-t)/9$,
forcing $L$. Thus the grouping starts at the first $L$.
In the last row $L$ forces $Q$ since $10t-1>2/9$, and $Q$ cannot
repeat since $18t-2<(2+t)/9$. After $QR$ the new coordinate is at
least $20-161t>2/9$, forcing $Q$. Here the grouping starts at the
first $Q$. If the starting label never occurs, only $R$ can repeat.

For example, in the third row we start on one side of the
interval and read two pairs of ternary digits. By \eqref{eq:fourpairs},
\begin{align*}
 L(R(v))&=\frac{1-t+(2+t-v)/9}{9}=\frac{11-8t-v}{81},\\
 L(Q(v))&=\frac{1-t+(2+v)/9}{9}=\frac{11-9t+v}{81}.
\end{align*}
This explains the base $81$ and the opposite signs of $v$.
In general the two inverse maps in each row are $A(r)=(c-r)/q$
and $B(r)=(d+r)/q$.
Let $r_0=d/(q-1)$, $K=c-(q+1)r_0$ and write $r=r_0+Kv$.
The point $r_0$ is fixed by $B$. The choice of $K$ gives
\[
 A(r_0+Kv)-r_0=K(1-v)/q,\qquad B(r_0+Kv)-r_0=Kv/q.
\]
The reversal in the first formula is the reason for using
complemented suffixes. Start a binary word $w$ with $0$, changing the bit
at each $A$ and keeping it at each $B$. If $v_j$ denotes $V_q$
of the normalized suffix beginning at $w_j$, then
\[
 v_j=\begin{cases}
 (1-v_{j+1})/q &\text{if }w_j\ne w_{j+1},\\
 v_{j+1}/q     &\text{if }w_j=w_{j+1}.
 \end{cases}
\]
Indeed, deletion of the initial zero requires complementation of
the rest precisely in the first case. Both inverse maps contract
by $1/q$, so the bounded sequence of transformed coordinates must
be this sequence $v_j$. We have $t<r_0<2t$ in every row, with
$K<0$ in rows one and three and $K>0$ in rows two and four.
Thus for $v_j\ge0$, $t\le r_0+Kv_j\le2t$ amounts to
$v_j\le\alpha(t)$, where $\alpha=(t-r_0)/K$ in the odd rows and
$\alpha=(2t-r_0)/K$ in the even rows.

The equation $\alpha(t)=\theta_q$ gives $a=b_i$ in row $i$.
To locate the roots in the indicated ranges, substitute the two
ends of each row in $\alpha(t)$. In the first two rows the values
straddle $\theta_9$ by $1/10<\theta_9<11/100$, and in the last
two they straddle $\theta_{81}$ by $1/82<\theta_{81}<1/81$.
Both bounds follow from \eqref{eq:fourbits}.
The functions $\alpha$ decrease in the odd rows and increase in
the even rows. Thus inside the two asserted intervals every
normalized suffix has value at most $\alpha(t)<\theta_q$.
Lemma~\ref{lem:tmword} gives eventual periodicity, since the
words with value at most $\alpha(t)$ form a compact set below $W$.
The block labels are then eventually periodic. A period acts on
the two sides either by fixing or by interchanging them, so at
most two periods bring us back to the same side.
Both coordinates are rational, so Lemma~\ref{witness} proves
membership in $\mathcal U$ for irrational slopes.

Conversely, take $w$ from \eqref{eq:seeds} and solve
$\alpha(t)=V_q(w)$ in the corresponding row. For $W$ we obtain the
endpoint itself. For $W^{(n)}$, $n$ large, we obtain irrational
slopes approaching the endpoint from outside, by strict monotonicity.
At the $j$th block boundary take $r=r_0+Kv_j$, with $v_j$ as
above. Since $v_0=\alpha(t)$, we start at $t$ in the odd rows
and at $2t$ in the even rows. The strict suffix comparison after
\eqref{eq:seeds} gives $t<r<2t$ at every later block boundary.
In the third row an intermediate coordinate is $R(r')$ or $Q(r')$
with $t<r'\le r_0<1/8$. In the last row it is $R(r')$ or $L(r')$
with $10t-1<.23<r_0\le r'<2t$. To check that these coordinates
also lie in $(t,2t)$, use
\[
 R(r')=\frac{2+t-r'}9,\qquad Q(r')=\frac{2+r'}9,\qquad
 L(r')=\frac{1-t+r'}9 .
\]
In both rows $(2-t)/9<R(r')<2/9$. In the third row
$2/9<Q(r')<17/72<2t$. In the last row the lower bound
$r'>10t-1$ gives $L(r')>t$, while $L(r')<(1+t)/9<2t$.
Each pair now has two forced digits. The first is outer since
$r\le2t<1/4<(1-t)/3$. For the second digit, if the pair ends at $v\in(t,2t)$,
the four values of $9r$ in \eqref{eq:fourpairs} lie respectively in
\[
 (0,1-t),\quad (1,1+t),\quad (2-t,2),\quad (2+t,3).
\]
After division by $3$ these are precisely the interiors of the
four intervals on which only one digit is possible. Thus $r$ has a
unique coding. At $a=b_1,b_3$ the two-point slice has intercept
$(1-2a)/3$, and at $a=b_2,b_4$ it has intercept $-a/3$.
\end{proof}

\subsection*{An interval of slopes with two-point slices}
\begin{proposition}\label{prop:badbands}
For every $9/8<a<37/32$ there is a $u$ for which $\#E(a,u)=2$.
\end{proposition}
\begin{proof}
Here $1/17<t<5/69$. Since the middle digits differ by $2t$,
it suffices to find two uniquely coded states at distance $2t$.

Let $H$ be the compact attractor of the three similarities given by
\[
 3H=(1-H)\cup(1-L)\cup(1-t+L),\qquad L=H/3.
\]
They preserve $[l,r]$, where $r=3(1-t)/8$ and $l=(1-r)/3$.
Indeed $1-r=3l$ and $1-t+r/3=3r$.
Also $l/3=(5+3t)/72$ and $r/3=(1-t)/8$. Thus the two strict
inequalities $t<l/3$ and $r/3<2t$ are precisely $t<5/69$ and
$t>1/17$, respectively. In particular $L\subset(t,2t)$.
The first two pieces of $H$ therefore lie below $(1-t)/3$ and the
third lies strictly between $1/3$ and $(1+t)/3$. The first digit
is forced and the next state belongs to $1-H$, $1-L$ or $L$.
Every state in $L$ has only the digit $0$ and leads to $H$.
Reflection and iteration give uniqueness throughout $H\cup L$.

We show that $2t\in(H-H)\cup(H-L)$. To use integer endpoints let
\[
 S=39(H+H),\quad P=39(H+L),\quad V=39(H-H),\quad Q=39(H-L),
 \qquad T=39t .
\]
In each row the set $X$ contains the interval $I_X$ in the
second column. To prove this simultaneously, the last column
lists subsets of $3X$ obtained from the equation for $3H$.
\[
\begin{array}{c|c|l}
 X&I_X&\text{Subsets of }3X\\ \hline
 S &[18,24]&78-S,\quad78-P,\quad78-T-Q,\quad78-S/3\\
 P &[12,18]&39+V,\quad39+Q,\quad39-T+P\\
 V &[-5,5]&V,\quad\pm Q,\quad\pm(P-T)\\
 Q &[5,10]&39-S,\quad39-P,\quad39-T-Q
\end{array}
\]
For instance $3Q=39(3H-H)$ contains $39-S$ by taking
$1-H$ from $3H$. Taking $1-L$ and $1-t+L$ instead gives $39-P$
and $39-T-Q$. The other rows follow by adding or subtracting the
same three pieces.

Replace each set in the last column by its proposed interval.
The intervals so obtained cover $3I_X$ in every row. Indeed
$2<T<3$ and the four lists, with only the positive half needed
in the third row by symmetry, are
\[
 \begin{array}{c|llll}
 S &[54,60]&[60,66]&[68-T,73-T]&[70,72]\\
 P &[34,44]&[44,49]&[51-T,57-T]&\\
 V &[0,5]&[5,10]&[12-T,18-T]&\\
 Q &[15,21]&[21,27]&[29-T,34-T]&
 \end{array}
\]
Let $\varepsilon$ be the maximum of $\operatorname{dist}(x,X)$
over the four rows and $x\in I_X$. For such $x$ the number $3x$
belongs to one of the intervals in its row. Replacing the
interval by the corresponding compact set moves $3x$ by at most
$\varepsilon$, since each affine map in the table has slope of
absolute value at most one. Thus $\operatorname{dist}(x,X)\le
\varepsilon/3$. Hence
$\varepsilon\le\varepsilon/3$, proving the inclusions.

Now $2T\in I_V\cup I_Q$. Choose $x\in H$, $y\in H\cup L$
with $x-y=2t$. The state
\[
 z=(1-t+x)/3=(1+t+y)/3
\]
has precisely two children, each uniquely coded. Thus $u=(1+a)z-a$
gives the required slice.
\end{proof}

Propositions~\ref{prop:central} and~\ref{prop:explicit} prove
Theorem~\ref{main:slices}(ii).
Proposition~\ref{prop:badbands} proves part (iii), completing the proof.

\section{Central Cantor sets}\label{sec:central}

For $\lambda=1/3$ we used the arithmetic of the base to treat
individual algebraic directions. For a general pair $(\lambda,a)$
we give a return criterion which reduces the geometric part of
Theorem~\ref{main:central} to the study of isolated points in slices.

\subsection*{A fixed contraction ratio and a fixed slope}
Throughout this section $1/4<\lambda<1/2$ and $a>0$. Write
$\mathcal U_\lambda$ for the set of slopes at which every slice with
at least two points is uncountable. Normalize the projection by
\[
 z=\frac{x+a(1-y)}{1+a}=\frac{u+a}{1+a},
 \qquad h=\frac{1-\lambda}{1+a},\qquad k=ah .
\]
The maps for the projected coordinate and their first-level intervals are
\[
 g_d(z)=\lambda z+d,\qquad I_d=g_d([0,1]),\qquad
 d\in\{0,h,k,1-\lambda\}.
\]
The labels are the four digit pairs, counted separately even if
$h=k$. Write $\nu_{\lambda,a}$ for the measure with equal weights.
We use exponential separation in the sense of Section~\ref{sec:strip},
with distinct words in these four labels.

The projection fills $[0,1]$ precisely when the four intervals cover
it. For $a\ge1$ this amounts to
\begin{equation}\label{eq:centrange}
 h\le\lambda,\qquad k-h\le\lambda,
 \qquad\text{or equivalently}\qquad
 \lambda^{-1}-2\le a\le(1-2\lambda)^{-1}.
\end{equation}
For $a<1$ we interchange the coordinates. Under this covering
condition let $B$ be the set of points lying in at least two
closed intervals $I_d$, and let $W$ be the set of points lying
in the interiors of at least two of them. We distinguish these sets
because three of the intervals may meet. A successor of $z$ is any
$(z-d)/\lambda$ in $[0,1]$.

\begin{proposition}\label{prop:centralcrit}
Suppose that the projection fills $[0,1]$.
Then $a\in\mathcal U_\lambda$ if and only if every $z\in B$ admits
two incomparable words $v,w$ such that $z\in g_v(W)\cap g_w(W)$.
If the projected system is exponentially separated, then every
nonempty slice has Assouad dimension either $0$ or $D_\lambda$.
If, in addition, $\nu_{\lambda,a}$ is absolutely continuous, then
\[
 a\in\mathcal U_\lambda
 \quad\Longleftrightarrow\quad
 \eqref{eq:centralall}\text{ holds for every }u
                  \text{ with }\#E_\lambda(a,u)\ge2 .
\]
\end{proposition}

\begin{proof}
We use the notation of Lemma~\ref{avoid}, with $r=\lambda$ and
$m=4$. The coding fibre $F_z^g$ is bi-Lipschitz equivalent to
$E_\lambda(a,u)$. Indeed two codings first differing after $n$
common pairs give points at distance between
$(1-2\lambda)\lambda^n$ and $\lambda^n$ in the maximum norm, and
the first coordinate is bi-Lipschitz on the line.
Thus the Assouad assertion follows from Lemma~\ref{avoid}.

If the return condition fails at $z\in B$, all vertices whose
remaining states belong to $W$ lie on one chain in the coding tree.
Outside $W$ at most one child has its state in $(0,1)$. Each other
child leads to $0$ or $1$ and has a unique continuation. Paths
hitting an endpoint form a countable set. Among the other paths,
at most one can follow an infinite chain of splits, and a path
leaving the chain has at most one continuation avoiding endpoints.
This gives a countable fibre with at least two elements. Conversely,
the open sets $g_v(W)\cap g_w(W)$ cover the compact set $B$ under
the return condition. There is a common length bound $L$ for both
words. Iteration gives a binary tree over each point of $B$.
Any two distinct codings first separate over $B$, so every
nonsingleton fibre is uncountable.

Assume the return condition and the two analytic hypotheses.
We give the details needed to apply the argument of
Proposition~\ref{prop:return} at a nonintegral value of $1/\lambda$.
Let $J=\bigcup_{|v|\le L}g_v(B)$ and write
\[
 Q_n(z)=\#\{w:|w|=n,\ z\in g_w([0,1])\},\quad
 R_n(z)=\#\{w:|w|=n,\ z\in g_w(J)\}.
\]
Every point of $J$ reaches $B$ within $L$ steps. On this path and
during each subsequent return all intermediate states belong to
$J$, by the definition of $J$. In particular any path ending in
$J$ can be continued inside $J$ for an arbitrary number of steps.
For $z\in J$ and $0\le j\le n$ we therefore have
\[
 R_n(z)\ge 2^{\lfloor(n-j)/(2L)\rfloor}R_j(z),\qquad
 Q_n(z)\le R_n(z)+4\sum_{j<n}R_j(z)\le C R_n(z).
\]
Here $R_0(z)=1$. For the first estimate concatenate the two
incomparable choices available within $2L$ steps and complete each
path to length $n$. For the second, group paths ending outside
$J$ by their last visit to $J$. Outside $J$ there is only one
possible child.

For the analogue of \eqref{near}, choose an integer $l$ with
$\min(h,k)>\lambda^l$. If a word of length $n$ misses $z$ by at
most $\lambda^n$, let $j$ be the first length at which its prefix
misses $z$. After deleting that prefix, the state lies outside
$[0,1]$ and the suffix interval has distance at most
$\lambda^{n-j}$ from the nearer endpoint. All but the last $l$
digits of the suffix must be the corresponding extreme digit.
There are at most $4Q_{j-1}(z)$ choices for the prefix. Summing
over $j$ gives
\begin{equation}\label{eq:centrnear}
 \#\{w:|w|=n,\ \operatorname{dist}(z,g_w([0,1]))\le\lambda^n\}
 \le C'R_n(z)\qquad(z\in J).
\end{equation}

Write $\nu=\nu_{\lambda,a}$. As in the proof of
Proposition~\ref{prop:return}, its density is positive almost
everywhere on $[0,1]$. Indeed each level-$n$ interval contains
a scaled copy, up to a null set, of the positivity set of the
density. The density theorem gives the assertion.

Fix $0<\eps<D_\lambda$ and partition $[0,1]$ into
$\lceil\lambda^{-m}\rceil$ equal cells, assigning each endpoint
to one cell. For a cell $A$ meeting $J$ let
$r_A=\min_{A\cap J}R_m$, and let $\mathcal L_A$ be the list of
$m$-words whose intervals meet $A$. By \eqref{eq:centrnear} at
a minimizer, $\#\mathcal L_A\le C_0r_A$ with $C_0\ge1$.
Call $A$ bad if $r_A<\lambda^{-m(D_\lambda-\eps)}$.
If $M_m$ is the number of bad cells, their union has $\nu$-mass at most
\[
 2\lambda^{-m} C_0\lambda^{-m(D_\lambda-\eps)}4^{-m}
 =2C_0\lambda^{m\eps}.
\]
Its length tends to zero by absolute continuity of Lebesgue measure
with respect to $\nu$ on $[0,1]$. Hence $\gamma_m=M_m\lambda^m\to0$.

Choose $T_m=\min\{(\gamma_m+1/m)^{-1},\min_A r_A\}$, which tends
to infinity. Set $b_A=T_m$ on bad cells and $b_A=1$ otherwise.
We can choose probabilities $p_w$ on the $m$-words with
\[
 \frac{\lambda^m}{3C_0}
   \max_{A:\,w\in\mathcal L_A}\frac{b_A}{r_A}
 \le p_w\le\lambda^m,\qquad \max\varnothing=0 .
\]
The lower bounds sum to at most $(2+T_m\gamma_m)/3\le1$ and the
upper bounds sum to $(4\lambda)^m>1$. Starting at a fixed $z\in J$,
choose uniformly among the $m$-step returns to $J$ and repeat.
Let $B_j$ count bad starting cells in the first $j$ steps.
The conditional probability of choosing $w$ from a cell $A$,
multiplied by $b_A$, is at most $3C_0\lambda^{-m}p_w$. Thus
\[
 \EE_z T_m^{B_j}\le(3C_0\lambda^{-m})^j
  \sum_{z\in g_{w_1\cdots w_j}([0,1])}p_{w_1}\cdots p_{w_j}
 \le C_m(3eC_0)^j .
\]
For the last step apply \eqref{eq:sh} to the block system, which
inherits exponential separation as in Lemma~\ref{avoid}. Each
counted image lies in $[z-\lambda^{mj},z+\lambda^{mj}]$. Iterating
the block measure identity bounds the sum of the displayed products
by the mass of this interval, even when the images overlap. Take
$\alpha<1$ with $(1-\alpha)m\log(1/\lambda)<1$.

Fix $m$ with $T_m^\eps>3eC_0$. As in \eqref{moment}, almost surely
$B_j<\eps j$ eventually. Each good step has probability at most
$\lambda^{m(D_\lambda-\eps)}$, so the lower local dimension of
this probability is at least $(1-\eps)(D_\lambda-\eps)$ almost
surely. Letting $\eps\downarrow0$ gives $\HH F_z^g\ge D_\lambda$.
Every nonsingleton fibre contains a copy of a fibre over $B\subset J$.
The Assouad bound now gives all four equalities. The converse
follows from $D_\lambda>0$.
\end{proof}

\subsection*{The exceptional parameters}
For each fixed $\lambda\in(1/4,1/2)$ both analytic hypotheses of
Proposition~\ref{prop:centralcrit} hold outside a set of slopes
of Hausdorff dimension zero. For each fixed $a>0$, $a\ne1$, they
hold outside a set of contraction ratios of Hausdorff dimension
zero. To see both assertions, consider two distinct infinite words.
Up to a nonzero factor their difference is
\[
 P(\lambda)+aQ(\lambda),
\]
where $P,Q$ are power series with coefficients $0,1,-1$, at least
one of which is nonzero. For fixed $\lambda<1/2$ the first nonzero
coefficient of such a series dominates its tail. Hence the
difference is not identically zero as a function of $a$.
For fixed $a>0$, $a\ne1$, the first position at which the words
differ gives a nonzero coefficient. This proves analytic
nondegeneracy in either parameter. We apply Hochman's
parameter theorem \cite[Theorems~1.7 and~1.8]{Hoch} on compact
subintervals to exclude failure of exponential separation, and
Shmerkin and Solomyak \cite[Theorem~A]{SS} to obtain absolute
continuity, since $\log4>\log(1/\lambda)$. In the notation of
\cite{Hoch}, failure of exponential separation means that the
minimum distance $\Delta_n$ between distinct labelled cylinders
of level $n$, measured between their translation parameters, tends
to zero superexponentially. A countable exhaustion by compact
parameter intervals suffices.

For later use we also exclude lines containing two distinct points
whose coordinates all have eventually periodic binary addresses
in $C_\lambda$. For fixed $\lambda$ these slopes form a countable
subset of $\Q(\lambda)$. For fixed $a\ne1$, each pair of eventually
periodic addresses gives a rational function $P(\lambda)+aQ(\lambda)$.
It is nonzero as a function by the coefficient argument above.
Clearing the two geometric denominators leaves a nonzero polynomial
and hence only finitely many roots per pair. The union is countable.

\subsection*{Changing the scale}
Interchanging $x,y$ replaces $a$ by $1/a$. Splitting off one
digit in either coordinate gives
\begin{equation}\label{eq:centscale}
\begin{split}
 E_\lambda(a/\lambda,u)&=
 \bigcup_{i=0,1}E_\lambda(a,u+ai(1-\lambda)/\lambda),\\
 E_\lambda(\lambda a,u)&=
 \bigcup_{i=0,1}\left(i(1-\lambda)+
 \lambda E_\lambda(a,(u-i(1-\lambda))/\lambda)\right).
\end{split}
\end{equation}
Thus every slice is a finite union of similar copies of slices
at a normalized slope $b$ with
\[
 1\le b\le\lambda^{-1/2},\qquad
 b=\lambda^j a\ \text{ or }\ b=\lambda^j/a,\quad j\in\Z .
\]
The construction inserts finite prefixes and interchanges
coordinates, so eventual periodicity is preserved.

Both analytic hypotheses are invariant under these changes.
For absolute continuity, the law of $x-ay$ for independent
uniform Cantor variables is a mixture with weights $1/2,1/2$
of the law of $x-\lambda ay$ and a translate of it.
For separation, the unnormalized differences at level $n$,
apart from a common factor $1-\lambda$, are $P+aQ$ with
polynomials in $\lambda$ of degree less than $n$.
A difference $P+\lambda aQ$ is a difference at level $n+1$
for slope $a$. Conversely, $\lambda(P+aQ)$ is a difference at
level $n+1$ for slope $\lambda a$. Padding the shorter word by
zeros in the appropriate coordinate proves the assertion.
Taking reciprocals merely interchanges the coordinates and
rescales differences. Coincidences of eventually periodic pairs
are likewise invariant, since multiplication of one coordinate
by $\lambda$ prefixes a zero.

\subsection*{Isolated points}
For $1/3\le\lambda<1/2$ every normalized slope $b$ satisfies
\eqref{eq:centrange}. A smaller range of slopes works even for
some $\lambda<1/3$. Let $\lambda_-$ be the positive root of
$(1+\lambda)^3-(1+\lambda)-1=0$, so that
$\lambda_-=0.324717\ldots$. In what follows $h,k$ refer to the
normalized slope $b$, so $h\le k$ and $k\le 1-\sqrt\lambda$.

\begin{lemma}\label{lem:periodlambda}
Suppose $\lambda_-<\lambda<1/2$ and $1<b\le\lambda^{-1/2}$. If
\[
 \lambda\ge\lambda_0\qquad\text{or}\qquad
 b>\lambda^{-1}-1-\lambda ,
\]
then every isolated point of a slice at slope $b$ has eventually
periodic addresses in both coordinates.
\end{lemma}
\begin{proof}
For $\lambda<1/3$ the second hypothesis gives
$h<\lambda/(1+\lambda)$, and
$k-h\le(1-\sqrt\lambda)^2<\lambda$. Thus the covering condition
holds in all cases. An isolated point has a prefix after which
the coding is unique. As the projection fills $[0,1]$, every subsequent state belongs
to just one first-level interval. At the states $0,1$ the
continuation is constant, so we may consider interior states.

Suppose first that $k\le\lambda$. Only the two outer intervals
$[0,h)$ and $(1-h,1]$ can contain a state with a unique first
digit. We have
\[
 h<\frac{\lambda}{1+\lambda^2}.
\]
Indeed, for $\lambda\ge\lambda_0$ this follows from
$h\le(1-\lambda)/2$ and
$1-3\lambda+\lambda^2-\lambda^3<0$.
The other hypothesis gives $h<\lambda/(1+\lambda)$.
If the orbit moves from the left interval to the right one,
its new state is less than $h/\lambda<1-\lambda h$.
Its distance to $1$ therefore exceeds $\lambda h$. After the
next step this distance exceeds $h$, so the orbit must switch
back to the left. The same argument applies by reflection.
An interior orbit cannot stay on the same side forever, since
its distance from the corresponding endpoint is multiplied
by $1/\lambda$. Thus its tail alternates.

Suppose now that $k>\lambda$. In this case
\[
 h<\frac{\lambda}{1+\lambda}.
\]
For $\lambda\ge\lambda_0$ use $h<1-2\lambda$ and
$1-2\lambda\le\lambda/(1+\lambda)$.
The latter inequality is equivalent to $2\lambda^2+2\lambda-1\ge0$.
The other hypothesis gives the strict bound directly.
The possible states on the left are now $[0,h)$ and
$(\lambda,k)$, with their reflections on the right.
From the left outer interval we cannot reach the right outer
one since $h/\lambda<1-h$. Hence an interior orbit eventually
enters an inner interval. From the left inner interval the
next state lies in
\[
 \left(\frac{\lambda-h}{\lambda},\frac{k-h}{\lambda}\right)
      \subset (h,1-k).
\]
The lower bound follows from $h<\lambda/(1+\lambda)$. The upper
bound is equivalent to $k<1/(2+\lambda)$, which follows from
$k\le1-\sqrt\lambda$ and
$(2+\lambda)(1-\sqrt\lambda)<1$ for $\lambda>\lambda_-$.
Indeed, squaring $1+\lambda<(2+\lambda)\sqrt\lambda$ gives
$(1+\lambda)^3-(1+\lambda)-1>0$.
The only admissible continuation with a unique first digit is
therefore again in the left inner interval. Reflection gives
the other case. The tail is constant.
\end{proof}

\begin{proof}[Proof of Theorem~\ref{main:central}]
Exclude the exceptional parameters described above. In particular
$b\ne1$, since slope one gives coincident projected maps.
If a countable compact slice at slope $b$ contained two points,
it would have two distinct isolated points. Indeed, each of two
disjoint nonempty cylinders in the fibre is countable and compact
and has an isolated point. Lemma~\ref{lem:periodlambda} would
then give the excluded pair of eventually periodic points.
Thus $b\in\mathcal U_\lambda$, and
Proposition~\ref{prop:centralcrit} gives \eqref{eq:centralall}
at slope $b$.

In the finite union \eqref{eq:centscale} iterated back to slope
$a$, a nonsingleton piece gives the lower bound, and finite
stability of Assouad dimension gives the upper bound.
If every nonempty piece is a singleton, each has eventually
periodic coordinates by Lemma~\ref{lem:periodlambda}. Two
different points would again give an excluded pair.
This proves both metric assertions. For the uncountability
assertion no analytic hypothesis is needed. For $a\notin\Q(\lambda)$
the normalized slope also lies outside $\Q(\lambda)$. The same
argument with isolated points makes every nonsingleton normalized
slice uncountable. In the finite union, two distinct singleton
pieces would express $a$ as a quotient of differences of elements
of $\Q(\lambda)$, since an eventually periodic address gives a
geometric series in $\lambda$.

Finally, the existence of a positive point at $u=0$ is invariant
under reciprocals and multiplication of $a$ by $\lambda$, since
$\lambda E_\lambda(a,0)\subset E_\lambda(\lambda a,0)
\subset E_\lambda(a,0)$. When $\lambda\ge\lambda_1$,
$b\le\lambda^{-1/2}\le(1-\lambda)^{-1}$. The number
$(b-1)(1-\lambda)/\lambda$ belongs to $[0,1]$, hence to
$C_\lambda-bC_\lambda=[-b,1]$. Prefixing a one to each of the two
addresses of a solution gives a positive solution of $x=by$.
For $\lambda<\lambda_1$ and
\[
 (1-\lambda)^{-1}<a<(1-\lambda)/\lambda
\]
there is no positive solution. After deleting common initial
zeros, either both first digits are one, giving $a\le(1-\lambda)^{-1}$,
or only the first coordinate starts with one, giving
$a\ge(1-\lambda)/\lambda$. This proves sharpness.
\end{proof}

\subsection*{Near the middle-third Cantor set}
For every fixed $\lambda_-<\lambda<\lambda_0$ the same proof gives
\eqref{eq:centralall} simultaneously for all nonsingleton slices
outside a set of slopes of Hausdorff dimension zero in
\[
 \big(\lambda^{-1}-1-\lambda,\ \lambda^{-1/2}\big).
\]
This interval is nonempty, since
$(1-\lambda-\lambda^2)^2-\lambda
 =(\lambda-1)((1+\lambda)^3-(1+\lambda)-1)<0$.
At $\lambda=1/3$ it is $(5/3,\sqrt3)$. In that interval the
slice through the origin is a singleton.

The return condition also gives a local extension of the examples
in the introduction. There are open intervals $L$ about $1/3$ and
$V$ about $\sqrt{3/2}$ such that $a\in\mathcal U_\lambda$ and
$E_\lambda(a,0)\ne\{0\}$ throughout $L\times V$.
Indeed, the covering inequalities in \eqref{eq:centrange} and
$a<(1-\lambda)^{-1}$ are strict at this pair. The return
condition holds there by Theorem~\ref{main:slices} and
Proposition~\ref{prop:centralcrit}. Its finite length bound
persists in a neighbourhood. Otherwise there would be offending
states in the corresponding closed branching sets tending along a
subsequence to a point of $B$ at the original pair. The two words
there would still work nearby since both returns are to open
overlaps. The positive point follows by prefixing two ones as above.

Consequently for each $\lambda\in L$, equality
\eqref{eq:centralall} holds for all $a\in V$ outside a set of
Hausdorff dimension zero and all $u$ with at least two points.
For each fixed $a\in V$ the same holds outside a zero-dimensional
set of $\lambda\in L$. In particular one may keep the slope
$\sqrt{3/2}$ fixed while varying the contraction ratio.

\subsection*{A spectrum in base \texorpdfstring{$1/\lambda$}{1/lambda}}
Let $\beta=1/\lambda$ and write
\[
 M_\beta=\left\{\sum_{j=0}^{n-1}e_j\beta^j:
           n\ge1,\ e_j\in\{0,1\}\right\},\qquad
 S_{\lambda,a}=aM_\beta-M_\beta .
\]
The factor $2$ in \eqref{eq:criterion} is immaterial for density.

\begin{corollary}\label{cor:centdensity}
Suppose $1/3\le\lambda<1/2$ and the projected system is
exponentially separated. Then every nonempty slice has Assouad
dimension $0$ or $D_\lambda$, and
\[
 \AAss E_\lambda(a,0)=D_\lambda
 \ \Longleftrightarrow\
 \inf_{\substack{p,q\in M_\beta\\q>0}}|aq-p|=0
 \ \Longleftrightarrow\
 \overline{S_{\lambda,a}}=\R .
\]
\end{corollary}
\begin{proof}
At a normalized slope the projection is an interval. The remaining
states on the line through the origin are exactly
\[
 \left(\frac{a+(\beta-1)S_{\lambda,a}}{1+a}\right)\cap[0,1],
\]
as is seen by deleting equal numbers of digits from the two
coordinates. Exponential separation rules out $aq=p$ for $q>0$,
since padding with zeros would give two equal cylinder maps.
The proof of \eqref{eq:criterion} now applies. In particular
concatenating disjoint blocks uses only the identity
$v+\beta^j S\subset S$ for $S=\pm S_{\lambda,a}$, $v\in S$ and
all sufficiently large $j$. Each approximation step reduces
the error by a factor at most $1-1/\beta$. Thus arbitrarily small
nonzero differences imply density. If the infimum is positive
the states miss an interval, so Lemma~\ref{avoid} gives the zero
alternative.

For arbitrary slopes use \eqref{eq:centscale} for the dichotomy.
At $u=0$ the inclusions in the proof of Theorem~\ref{main:central}
give equality of Assouad dimensions under scaling. Also
$\beta S_{\lambda,a}\subset S_{\lambda,\beta a}\subset S_{\lambda,a}$
and $S_{\lambda,1/a}=-a^{-1}S_{\lambda,a}$. These preserve density
and accumulation at zero.
\end{proof}

\subsection*{Two algebraic examples}
First let $\beta$ be the real root of $\beta^3-\beta-2=0$ and take
$\lambda=\beta^{-2}$ and $a=\beta$. For this pair
\eqref{eq:centralall} holds for every $-a<u<1$.
Indeed $\sqrt2<\beta<(1+\sqrt5)/2$. Interleaving the digits of
$1-y$ and $x$ turns the normalized projection into
\[
 z=(\beta-1)\sum_{j\ge1}e_j\beta^{-j},\qquad e_j\in\{0,1\}.
\]
Every interior point has uncountably many expansions. Rescale to
$[0,1/(\beta-1)]$. The open overlap is
$(1/\beta,1/(\beta(\beta-1)))$. Below or at its left endpoint,
multiply a positive state by $\beta$ until it first exceeds
$1/\beta$. It lands at most at $1$, strictly below the other
endpoint. Reflection treats the right side. Both children of a
point of the open overlap are interior, so this construction can
be repeated indefinitely.

For completeness, Garsia's norm argument \cite{Gar} gives both
analytic hypotheses. The cubic is irreducible by the rational
root test. Its two nonreal roots have modulus $(2/\beta)^{1/2}>1$.
No nonzero polynomial $P$ with coefficients $0,\pm1$ vanishes at
$\beta$, since after removal of initial powers of the variable
its constant term is $\pm1$. For $\deg P<n$, the product over the
three conjugates is a nonzero integer, whence
$|P(\beta)|\ge c(\beta/2)^n$. Thus distinct binary sums of length
$n$ are separated by at least $c'2^{-n}$ after division by $\beta^n$.
Taking $n$ even gives exponential separation of the paired system.
For an interval of length $s>0$, take $n$ even with $\beta^{-n}\le s$.
The remaining tail is at most $\beta^{-n}$ in the normalized
coordinate, so at most $1+Cs2^n$ prefixes can contribute. Each
has mass $2^{-n}\le s$. The projected law thus has bounded density.
Proposition~\ref{prop:centralcrit} applies.

For a different phenomenon take $a=1+\lambda$. We claim that for
$1/4<\lambda<\sqrt2-1$,
\begin{equation}\label{eq:goldencounter}
 \HH E_\lambda(1+\lambda,0)=\AAss E_\lambda(1+\lambda,0)
       =\frac{\log\varphi}{\log(1/\lambda)},\qquad
 \varphi=\frac{1+\sqrt5}{2}.
\end{equation}
Write $F=E_\lambda(1+\lambda,0)$. In fact
\[
 F=\lambda F\ \cup\ (1-\lambda^2+\lambda^2 F).
\]
To see this, write $x=(1+\lambda)y$ with $x,y\in C_\lambda$.
If $y\le\lambda$, then $x\le(1+\lambda)\lambda<1-\lambda$,
so both points lie in the left first-level interval. Removing
the first digit gives $x/\lambda\in F$.

Otherwise $y=1-\lambda+\lambda v$ and $x=1-\lambda+\lambda u$
with $u,v\in C_\lambda$. Substitution gives
$u=1-\lambda+(1+\lambda)v$. Hence $u$ lies on the right and
$v\le\lambda/(1+\lambda)$ lies on the left. Writing
$u=1-\lambda+\lambda u'$ and $v=\lambda v'$ gives
$u'=(1+\lambda)v'$ and $x=1-\lambda^2+\lambda^2u'$.
Both constructions reverse. The two pieces are separated, so
$F$ is Ahlfors regular of dimension $d$ given by
$\lambda^d+\lambda^{2d}=1$. Indeed, giving each cylinder mass
equal to its contraction ratio to the power $d$ and stopping
at the first scale below a ball radius $R$ gives intervals of
length between $\lambda^2 R$ and $R$. A ball centred on $F$
contains one of them and meets only boundedly many. This proves
\eqref{eq:goldencounter}.

For $\lambda_0<\lambda<\sqrt2-1$ we also have $k<\lambda$ and
$h/\lambda<1-h$ at $a=1+\lambda$. Both inequalities reduce to
$2\lambda^2+2\lambda>1$. Every state in $(h,1-h)$ then has two
interior successors. Every interior state reaches this interval by
repeated division by $\lambda$ on the left and reflection on the
right. Hence all interior slices are uncountable. Nevertheless,
at $\lambda=\lambda_1=\varphi^{-2}$ the dimension in
\eqref{eq:goldencounter} is $1/2>D_{\lambda_1}$, whereas at
$\lambda=1/\sqrt6$ it is strictly between $0$ and $D_\lambda$.
In both examples $a$ is algebraic irrational and belongs to
$\mathcal U_\lambda$. Writing $\beta=1/\lambda$ again, we have $a\beta=\beta+1$,
an exact overlap at level two.

This last identity also explains the role of separation in
Corollary~\ref{cor:centdensity}. The infimum there vanishes, but
zero is isolated in $S_{\lambda,a}$. Indeed, for $p,q\in M_\beta$
pad their words to the same length $n$. Reading from the highest
power down, write $\lambda^{n-1}p=\sum_{j=0}^{n-1}x_j\lambda^j$
and similarly for $q$ with digits $y_j$. Set $x_n=y_n=y_{-1}=0$.
The coefficients of $\lambda^{n-1}(p-aq)$ are
$c_j=x_j-y_j-y_{j-1}$. If the first nonzero coefficient is
negative, the positive tail in units of $\lambda^j$ is at most
$\lambda/(1-\lambda)$. If it is positive, then $y_j=0$, so
$c_{j+1}\ge-1$ if present and the negative tail can cancel at most
$\lambda+2\lambda^2/(1-\lambda)$. Thus for $p-aq\ne0$ we get
\[
 |p-aq|\ge\beta^{n-1}\lambda^j
      \left(1-\lambda-\frac{2\lambda^2}{1-\lambda}\right)
 \ge\lambda\,\frac{1-2\lambda-\lambda^2}{1-\lambda}>0 .
\]
Thus the spectrum fails to be dense even at these irrational slopes.

\end{document}